\documentclass[a4paper, reqno, twoside, 10pt]{amsart}

\usepackage{amsmath,amssymb,amscd,mathtools}
\usepackage{booktabs,mathrsfs,array}
\usepackage{enumitem}
\usepackage[T1]{fontenc}
\usepackage{microtype}
\usepackage{newtxtext,newtxmath}
\usepackage{helvet}
\usepackage{courier}

\usepackage[hidelinks]{hyperref}

\newtheorem{theorem}{Theorem}[section]
\newtheorem{maintheorem}{Theorem}

\newtheorem{lemma}[theorem]{Lemma}
\newtheorem*{lemma*}{Lemma}
\newtheorem{proposition}[theorem]{Proposition}
\newtheorem*{proposition*}{Proposition}
\newtheorem{corollary}[theorem]{Corollary}

\newtheorem*{conjecture*}{Conjecture}

\theoremstyle{definition}

\newtheorem*{definition*}{Definition}

\newtheorem{example}[theorem]{Example}

\numberwithin{equation}{section}

\DeclareMathOperator{\Hom}{Hom}
\DeclareMathOperator{\Ext}{Ext}

\DeclareMathOperator{\coker}{coker}
\DeclareMathOperator{\Spec}{Spec}

\DeclareMathOperator{\length}{length}
\DeclareMathOperator{\Der}{Der}
\DeclareMathOperator{\Res}{Res}
\DeclareMathOperator{\divr}{div}
\DeclareMathOperator{\im}{im}

\DeclareMathOperator{\Sym}{Sym}
\DeclareMathOperator{\Supp}{Supp}
\DeclareMathOperator{\rank}{rank}

\DeclareMathOperator{\Pic}{Pic}
\DeclareMathOperator{\Proj}{Proj}

\hypersetup{pdftitle={Smoothing components, pluricanonical specialization and Kollár's conjecture}, pdfauthor={Heesang Park and Dongsoo Shin}, pdfsubject={Pluricanonical specialization along smoothing arcs and finite generation of canonical algebras}, pdfkeywords={normal surface singularities, smoothing components, Milnor fibers, pluricanonical specialization, canonical algebras}}

\begin{document}
\title[Smoothing components and pluricanonical specialization]{Smoothing components, pluricanonical specialization and Kollár's conjecture}

\author[H. Park]{Heesang Park}

\address{Department of Mathematics, Konkuk University, Seoul, Republic of Korea}

\email{HeesangPark@konkuk.ac.kr}

\author[D. Shin]{Dongsoo Shin}

\address{Department of Mathematics, Chungnam National University, Daejeon, Republic of Korea}

\email{dsshin@cnu.ac.kr}





\begin{abstract}
Let \((V,0)\) be a normal complex surface singularity. We describe the smoothing components of \((V,0)\) by constructing a projective compactification of \((V,0)\) yielding equations for a semi-universal deformation of \((V,0)\) and its discriminant. Using this description, we study pluricanonical specialization along smoothing arcs.

For a one-parameter smoothing \(\pi\colon\mathcal{V} \to \Delta\) on a component \(C\), let \(\delta_m(C)\) be the length of the cokernel of the specialization map \(\rho_m\colon\omega_{\mathcal{V},0}^{[m]} \to \omega_{V,0}^{[m]}\). The normalized epsilon multiplicities \(\varepsilon(\operatorname{im}\rho_m)/m^2\) converge uniformly over all smoothing arcs on \(C\) to \(\lambda_C = \lim_{m \to \infty}\delta_m(C)/\binom{m}{2}\). The canonical algebra of \(\mathcal{V}\) is finitely generated if and only if these multiplicities attain \(\lambda_C\) in some degree. \(K_{\mathcal{V}}\) is \(\mathbb{Q}\)-Cartier precisely when \(\lambda_C = 0\), and \(\pi\) is strongly \(\mathbb{Q}\)-Gorenstein precisely when \(\delta_m(C) \to 0\).

For \(K_V\) of index \(q\), the Viehweg and Wahl conditions studied by Altmann and Kollár are equivalent to the surjectivity of \(\rho_q\) and \(\rho_2\), respectively. Together they imply surjectivity in every degree for \(q \le 4\). For each \(q \ge 5\), we give a counterexample in degree three.

We prove finite generation for all smoothings when the minimal resolution has a single smooth exceptional curve of genus \(g \ge 3\) and self-intersection \(-d\) with \(d \ge 3g+7\). For rational surface singularities, we prove Kollár's conjecture when every node of valency \(t\) and self-intersection \(-d\) satisfies \(d \ge t+3\). A counterexample with a single node \((d,t) = (12,10)\) shows that the bound is sharp. In another with \((d,t) = (21,20)\), finite generation varies within a single smoothing component.
\end{abstract}

\maketitle

\section{Introduction}\label{sec:introduction}

We describe the smoothing components of a normal complex surface singularity \((V,0)\) by constructing a projective compactification that yields equations for a semi-universal deformation and its discriminant. Our study of pluricanonical specialization along smoothing arcs yields numerical criteria for weakly and strongly \(\mathbb{Q}\)-Gorenstein smoothings and for finite generation of the canonical algebra of the total space. The Viehweg and Wahl conditions together characterize strongly \(\mathbb{Q}\)-Gorenstein smoothings when the canonical index of \(V\) is at most four, and this bound is optimal. For rational surface singularities, we prove Kollár's conjecture on finite generation under a sharp numerical condition on the minimal resolution graph. We also construct two counterexamples to the conjecture, one of which shows that finite generation can vary among smoothing arcs on a single smoothing component.

\subsection{Smoothing components}

We embed \((V,0)\) in \((\mathbb{C}^N,0)\) and take a general linear projection to \(\mathbb{C}^3\). The image is a hypersurface with normalization \(V\). Following de Jong~\cite{DJ}, we extend the conductor curve and then the equation to \(\mathbb{P}^3\). Normalization gives a projective compactification \(S\) smooth away from \(0\). For a suitable smooth very ample divisor \(B\) disjoint from \(0\), we prove formal smoothness of \(\operatorname{Def}(S,B) \to \operatorname{Def}(V,0)\) by lifting in the same order and dualizing the conductor ideal (Propositions~\ref{prop:central} and~\ref{prop:lift}).

Restriction to \(3B\) induces isomorphisms on global sections of \(\mathcal{O}_S(nB)\) for \(n = 1,2\). Hence \(S\) and \(3B\) have the same quadratic equations. Let \(M = \mathcal{O}_S(B)|_{3B}\) and let \(w\) be the restriction to \(3B\) of a defining section of \(B\). Suppose that a basis of \(H^0(3B,M)\) beginning with \(w\) lifts to a locally trivial deformation of \((3B,M,w)\). Choose the distinguished section of the deformation as the lift of \(w\). The quadratic relations among the lifts recover the quadrics \(Q_i(a)\) defining the corresponding embedded deformation of \(S\). Here \(a = (a_{ij})\) records the changes in the coefficients of the quadrics, with \(a = 0\) corresponding to \(S\). In these parameters we give equations for a neighborhood \(H\) of \([S]\) in the Hilbert scheme parametrizing embedded deformations of \(S\) (Theorem~\ref{thm:extension} and Propositions~\ref{prop:chart}, \ref{prop:theta-products} and~\ref{prop:recover-H}).

We impose linear equations on \(H\) to eliminate the directions inducing trivial first-order deformations of \((V,0)\). Let \(T\) be the resulting subspace~\eqref{eq:slice}. The discriminant \(\mathfrak{D} \subseteq T\) is the image of the relative singular locus of the family over \(T\).

\begin{maintheorem}[Theorem~\ref{thm:slice} and Corollary~\ref{cor:smoothing}]
\label{main:pair}
The equations \(Q_i(a) = 0\) over \((T,0)\) define a semi-universal deformation of \((V,0)\) at \(0 \in S\). The smoothing components are the irreducible analytic branches of \((T_{\mathrm{red}},0)\) not contained in \(\mathfrak{D}\).
\end{maintheorem}

\subsection{Pluricanonical specialization}\label{sec:intro-invariants}

Fix a smoothing component \(C\) and let \(\Delta\) be a disc with coordinate \(s\). A \emph{smoothing arc} on \(C\) is a holomorphic map \(\gamma\colon(\Delta,0) \to (C,0)\) whose image is not contained in \(\mathfrak{D}\). Pulling back the family of Theorem~\ref{main:pair} along \(\gamma\) gives a projective family \(\mathcal{S} \to \Delta\) with central fiber \(S\). Near \(0 \in S\) this family induces a one-parameter smoothing \(\pi\colon\mathcal{V} \to \Delta\) of \((V,0)\).

For \(m \ge 1\), write \(\omega^{[m]} = (\omega^{\otimes m})^{\vee\vee}\) for the \(m\)-th reflexive power of a dualizing sheaf. Restriction to the punctured central fiber and adjunction using \(ds\) give the pluricanonical specialization map
\[
 \rho_m\colon\omega_{\mathcal{V},0}^{[m]} \to \omega_{V,0}^{[m]}.
\]
Let \(F_C\) be the Milnor fiber of \(\pi\) and \(\mu_C = b_2(F_C)\) its Milnor number. By Riemann--Roch and Noether's formula, the specialization length \(\delta_m(C) := \length(\coker\rho_m)\) depends only on \(C\) and can be expressed in terms of \(\mu_C\) (Theorem~\ref{thm:component-lengths}). We define the component invariant
\[
 \lambda_C := \lim_{m \to \infty}\frac{\delta_m(C)}{\binom{m}{2}}.
\]
The limit exists by~\eqref{eq:both} and Lemma~\ref{lem:c}.

Let \(F_i(x,s) = 0\) be local defining equations of \(\mathcal{V}\) with \(\pi(x,s) = s\). For each \(m\), we recover \(\im\rho_m\) by solving linear equations obtained from minors of the relative Jacobian matrix. By Theorem~\ref{thm:kernel}, it suffices to know the \(F_i(x,s)\) modulo \(s^N\) for \(N = h(\pi)(m-1)+1\). Here \(h(\pi)\) is the least positive integer \(h\) such that \(s^h\) belongs to the relative Jacobian ideal (see~\eqref{eq:jac-order}).

We compare \(\lambda_C\) with the normalized epsilon multiplicities of the specialization images. For fixed \(m\), the epsilon multiplicity of \(\im\rho_m\) is
\[
 \varepsilon(\im\rho_m) = \lim_{j \to \infty}\frac{2}{j^2}\length(\omega_{V,0}^{[jm]}/(\im\rho_m)^j),
\]
where \((\im\rho_m)^j\) denotes the ordinary product inside \(\omega_{V,0}^{[jm]}\) (see~\eqref{eq:epsilon} and the discussion following it).

Let \(\mathcal{B}\) be the relatively very ample divisor on \(\mathcal{S}\) extending \(B\). For \(k\) sufficiently large, choose two general sections from a finite-dimensional space generating \(\omega_{\mathcal{S}/\Delta}^{[m]}(k\mathcal{B})\) near \(S\). We denote by \(D_m(\pi)\) the number of their common zeros on a nearby smooth fiber that specialize to \(0 \in S\), counted with intersection multiplicities. This number depends only on the local smoothing (Theorem~\ref{thm:count}).

\begin{maintheorem}[Corollary~\ref{prop:count} and Proposition~\ref{prop:strong}]\label{main:comparison}
For every \(m \ge 1\),
\begin{equation}\label{eq:general}
 \frac{D_m(\pi)}{m^2} = \frac{\varepsilon(\im\rho_m)}{m^2}-\lambda_C.
\end{equation}
As \(m \to \infty\), the normalized epsilon multiplicities \(\varepsilon(\im\rho_m)/m^2\) converge to \(\lambda_C\) uniformly over all smoothing arcs on \(C\).
\end{maintheorem}

On a suitable resolution \(f\colon Y \to S\), we write \(f^*(\im\rho_m)/\mathrm{torsion} = \mathcal{O}_Y(N_m)\) near \(f^{-1}(0)\), choosing \(N_m\) to agree with \(mK_S\) away from the exceptional locus. We express both \(D_m(\pi)\) and \(\varepsilon(\im\rho_m)\) in terms of the self-intersection of the exceptional \(\mathbb{Q}\)-divisor \(T_m = f_{\mathrm{num}}^*(mK_S)-N_m\), where \(f_{\mathrm{num}}^*\) denotes the numerical pullback (Proposition~\ref{prop:graph}). Subtraction gives~\eqref{eq:general}. Using Riemann--Roch and the negative definiteness of the intersection matrix of the exceptional curves on \(Y\), we obtain a uniform \(O(1/m)\) bound for \(D_m(\pi)/m^2\) (Proposition~\ref{prop:strong}). Together with~\eqref{eq:general}, this proves the uniform convergence of the normalized epsilon multiplicities to \(\lambda_C\).

\subsection{Three criteria}

By Wahl's criterion, as stated in~\cite[Proposition~6.2.5]{Kollar}, the canonical divisor \(K_{\mathcal{V}}\) is \(\mathbb{Q}\)-Cartier if and only if \(c_1(K_{F_C})\) is torsion in \(H^2(F_C,\mathbb{Z})\). Following~\cite[Section~8.3]{ParkShinSpecialization}, we call such a smoothing \emph{weakly \(\mathbb{Q}\)-Gorenstein}. We call \(\pi\) \emph{strongly \(\mathbb{Q}\)-Gorenstein} if \(K_V\) has finite Cartier index and \(\pi\) is the quotient of an equivariant smoothing of the index-one cover of \(V\) with trivial action on the base (see Wahl~\cite[Section~5]{Wahl15}). We do not assume that \(K_V\) is \(\mathbb{Q}\)-Cartier in the following theorem.

\begin{maintheorem}[Theorem~\ref{thm:zero} and Corollary~\ref{cor:strong-qg}]\label{main:zero}\leavevmode
\begin{enumerate}[label=\textup{(\roman*)}]
\item The divisor \(K_{\mathcal{V}}\) is \(\mathbb{Q}\)-Cartier if and only if \(\lambda_C = 0\). In this case \(K_{\mathcal{V}}\) and \(K_V\) have the same finite Cartier index.
\item The smoothing \(\pi\) is strongly \(\mathbb{Q}\)-Gorenstein if and only if
\[
 \lim_{m \to \infty}\delta_m(C) = 0.
\]
\end{enumerate}
\end{maintheorem}

Suppose that \(\lambda_C = 0\). On the minimal resolution \(f\colon X \to V\), choose \(d > 0\) such that \(df_{\mathrm{num}}^*K_V\) is integral. Let \(P\) be the restriction of \(\mathcal{O}_X(df_{\mathrm{num}}^*K_V)\) to a sufficiently thick exceptional cycle \(T\). The vanishing of \(\lambda_C\) gives \(h^0(T,P^n)-h^0(T,\mathcal{O}_T) = \delta_{nd}(C) \ge 0\) for every \(n \ge 1\). Since \(P\) has degree zero on each irreducible component of \(T\), it is torsion by Lemma~\ref{lem:torsion}. A trivialization of a power of \(P\) lifts to a neighborhood of the exceptional fiber, showing that \(K_V\) has finite Cartier index \(q\). Since \(qK_V\) is Cartier, the local Riemann--Roch correction \(c_q(V)\) vanishes. Hence~\eqref{eq:both} gives \(\delta_q(C) = 0\), so a generator of \(\omega_{V,0}^{[q]}\) lifts to \(\mathcal{V}\). By Nakayama's lemma, the lift generates \(\omega_{\mathcal{V},0}^{[q]}\), proving that \(qK_{\mathcal{V}}\) is Cartier.

For \textup{(ii)}, if \(\lambda_C = 0\), the lengths \(\delta_m(C)\) are periodic with period \(q\). They vanish in every degree precisely when the central fiber of the index-one cover of \(\mathcal{V}\) is normal, or equivalently when \(\pi\) is strongly \(\mathbb{Q}\)-Gorenstein. If \(\lambda_C > 0\), the lengths grow quadratically by~\eqref{eq:both} and Lemma~\ref{lem:c}. Thus \(\pi\) is strongly \(\mathbb{Q}\)-Gorenstein if and only if \(\rho_m\) is surjective for every \(m \ge 1\).

The third criterion concerns finite generation of the canonical algebra \(\mathcal{R}(\pi) = \bigoplus_{m \ge 0}\omega_{\mathcal{V},0}^{[m]}\) of the total space. By Theorem~\ref{main:comparison}, the normalized epsilon multiplicities converge to \(\lambda_C\). We ask whether they attain this limit in some degree.

\begin{maintheorem}[Theorem~\ref{thm:fg} and Corollary~\ref{prop:count}]\label{main:fg}
The algebra \(\mathcal{R}(\pi)\) is finitely generated over \(\mathcal{O}_{\mathcal{V},0}\) if and only if \(\varepsilon(\im\rho_m)/m^2 = \lambda_C\) for some \(m \ge 1\), or equivalently \(D_m(\pi) = 0\) for some \(m\). If \(K_V\) has finite index \(q\), one may require \(m \ge 2\) and \(q \mid m\).
\end{maintheorem}

By Theorem~\ref{thm:count}, \(D_m(\pi) = 0\) precisely when the relative \(m\)-canonical graph is small. Its normalization then carries a relatively ample Cartier multiple of the canonical divisor. Conversely, generation of a Veronese subalgebra in degree one excludes exceptional divisors by reflexivity.

\subsection{Comparing the Viehweg and Wahl conditions}

Suppose that \(K_V\) has finite Cartier index \(q\). We apply Theorem~\ref{main:zero} to compare two base change conditions studied by Altmann and Kollár~\cite[Sections~1.2--1.3 in the preprint]{AltmannKollar}. The Viehweg condition requires the natural map \(\omega_{\mathcal{V}/\Delta}^{[q]}|_V \to \omega_V^{[q]}\) to be an isomorphism. The Wahl condition imposes the same requirement on the natural map \(\omega_{\mathcal{V}/\Delta}^{\vee}|_V \to \omega_V^{\vee}\).

Both maps are injective by the depth argument used in~\eqref{eq:local-defect}. The first map is induced by \(\rho_q\) and has cokernel of length \(\delta_q(C)\). By canonical duality~\cite[(8.1) and Lemma~8.2]{ParkShinSpecialization}, the cokernel of the second map has length \(\delta_2(C)\). Thus the Viehweg and Wahl conditions are equivalent to the surjectivity of \(\rho_q\) and \(\rho_2\), respectively. For \(q > 1\), we have \(\delta_q(C) = \binom{q}{2}\lambda_C\) by~\eqref{eq:both}, since \(qK_V\) is Cartier. For \(q = 1\), every smoothing is Gorenstein. Thus the Viehweg condition is equivalent to \(\lambda_C = 0\) for all \(q\). By Theorem~\ref{main:zero}\textup{(i)}, this is precisely the weak \(\mathbb{Q}\)-Gorenstein condition.

For a weakly \(\mathbb{Q}\)-Gorenstein smoothing of index \(q\), the strong condition is equivalent to the vanishing of \(\delta_j(C)\) for \(2 \le j \le \lceil q/2\rceil\) (Corollary~\ref{cor:strong-qg}, cf.~\cite[Proposition~8.5 and Remark~8.6]{ParkShinSpecialization} for \(q > 1\)). None of these vanishings can be omitted, even if the weighted resolution graph and all epsilon multiplicities are known (Proposition~\ref{prop:same-epsilon}).

For \(q \le 2\), the range of additional vanishings is empty and \(\delta_2(C) = \lambda_C\), so each of the two conditions is equivalent to the strong \(\mathbb{Q}\)-Gorenstein condition. For \(q = 3,4\), the only additional vanishing required is \(\delta_2(C) = 0\), so the two conditions together characterize strongly \(\mathbb{Q}\)-Gorenstein smoothings. For every \(q \ge 5\), Proposition~\ref{prop:same-epsilon} with \(k = 3\) gives a smoothing satisfying both conditions. Since \(\delta_3(C) > 0\), this smoothing is not strongly \(\mathbb{Q}\)-Gorenstein. We also show that for each \(q \ge 3\) neither condition implies the other in general (Corollary~\ref{cor:vw}).

\subsection{Finite generation}

We apply Theorem~\ref{main:fg} to obtain numerical conditions on the minimal resolution graph that ensure finite generation of \(\mathcal{R}(\pi)\) for every one-parameter smoothing \(\pi\).

\subsubsection*{A single smooth exceptional curve}

Suppose the exceptional locus of the minimal resolution is a single smooth curve of genus \(g\) and self-intersection \(-d\).

\begin{maintheorem}[Theorem~\ref{thm:single-fg}]\label{main:single}
If \(g = 2\) and \(d \ge 4\), or if \(g \ge 3\) and \(d \ge 3g+7\), then \(\mathcal{R}(\pi)\) is finitely generated for every one-parameter smoothing of \((V,0)\).
\end{maintheorem}

Theorem~\ref{main:zero}\textup{(i)} settles the case \(\lambda_C = 0\). If \(\lambda_C > 0\), the bounds on \(g\) and \(d\) in Theorem~\ref{main:single} give \(D_1(\pi) < \max\{1,g-2\}\). If \(D_1(\pi) > 0\), a vertical surface containing the canonical image of the exceptional curve contributes at least \(\max\{1,g-2\}\), a contradiction (Lemmas~\ref{lem:single-transform}--\ref{lem:single-milnor}).

\subsubsection*{Kollár's conjecture}

Kollár~\cite[Conjecture~6.2.1]{Kollar} conjectured finite generation for every one-parameter smoothing of a rational surface singularity. Known cases include quotient singularities~\cite{KSB1988}, smoothings over the Artin component~\cite{Artin74} (see Kollár~\cite[Section~6.2.16.1]{Kollar}) and rational quadruple points~\cite{Stevens91}. For rational weighted homogeneous surface singularities with \(d \ge t+3\), Jeon and Shin~\cite[Theorem~1.1]{JeonShin23} showed that \(P\)-resolutions parametrize all smoothing components. Under the same inequality at each node, Theorem~\ref{main:node-fg}\textup{(i)} gives finite generation for every smoothing arc.

\begin{maintheorem}[Theorems~\ref{thm:v8-nodes}, \ref{thm:grid} and~\ref{thm:period}]\label{main:node-fg}\leavevmode
\begin{enumerate}[label=\textup{(\roman*)}]
\item The conjecture holds if \(d \ge t+3\) at every node of valency \(t\) and self-intersection \(-d\) in the minimal resolution graph.
\item A homogeneous smoothing of a rational weighted homogeneous surface singularity with a single node \((d,t) = (12,10)\) gives a counterexample.
\item There is also such a counterexample with \((d,t) = (21,20)\).
\end{enumerate}
\end{maintheorem}

When \(mK_V\) is Cartier, write \(\im\rho_m = I_m\omega_{V,0}^{[m]}\), where \(I_m = I_m(\pi)\). Then \(\varepsilon(\im\rho_m) = e(I_m)\). In \textup{(i)}, induction on the number of nodes bounds the pole order of extending \(m\)-canonical forms by \(m\) at each node. Thus \(\overline{I_{jb}} = \overline{I_b^j}\) for some Cartier degree \(b\) and all \(j \ge 1\) (Proposition~\ref{prop:v8-poles}), so \(e(I_b)/b^2 = \lambda_C\) by Theorem~\ref{main:comparison}. In \textup{(ii)}, a valuation gives \(e(I_{2m}) < 4e(I_m)\) for all sufficiently divisible \(m\). This rules out attainment, which would persist in every multiple (Theorem~\ref{thm:fg}).

\subsection{Variation of finite generation on one component}

By Theorem~\ref{main:zero}, the weak and strong \(\mathbb{Q}\)-Gorenstein conditions depend only on the smoothing component \(C\). Finite generation, however, can vary with the smoothing arc. By Theorem~\ref{main:fg}, it suffices to find two smoothing arcs on \(C\) such that the normalized epsilon multiplicities attain \(\lambda_C\) in some degree along one arc and in no degree along the other.

\begin{maintheorem}[Theorem~\ref{thm:period} and Proposition~\ref{prop:ncarcs}]\label{main:nodes}
In the example of Theorem~\ref{main:node-fg}\textup{(iii)}, two arcs in a holomorphic family on one smoothing component \(C\) induce smoothings \(\pi_+\) and \(\pi_-\) with only \(\mathcal{R}(\pi_+)\) finitely generated. In some common Cartier degree \(m \ge 2\), the ideals \(I_m(\pi_+)\) and \(I_m(\pi_-)\) have equal colength and satisfy
\[
 \frac{e(I_m(\pi_+))}{m^2} = \lambda_C = \frac{13521}{5473}
 < \frac{e(I_m(\pi_-))}{m^2}.
\]
\end{maintheorem}

Moving one of twenty lines varies a line bundle on a cycle of rational curves. Finite generation is equivalent to torsion of its class. Analytic versality realizes the family locally on one component.

For the smoothing \(\pi_+\), we study the singularities of the relative Proj of \(\mathcal{R}(\pi_+)\). The same construction gives negative answers to two questions of Kollár~\cite[Section~6.2.2]{Kollar}.

\begin{maintheorem}[Theorem~\ref{thm:twoquestions}]\label{main:proj}
For a suitable \(\pi_+\) in Theorem~\ref{main:nodes}, the relative Proj \(Y\) of its canonical algebra has nonrational singularities along an irreducible exceptional curve \(\Gamma\). At its generic point \(K_Y\) has Cartier index two, so \(Y\) is not Gorenstein there.
\end{maintheorem}

Contracting the cycle together with the two rational curves attached to it gives a nonrational surface singularity. If \(Y\) had rational singularities along \(\Gamma\), this surface singularity would be rational by Boutot's theorem~\cite{Boutot} applied to the local \(\mathbb{C}^*\)-quotient.

In the construction of Theorem~\ref{main:nodes}, we choose the parameter so that the line bundle on the cycle has even order. A bicanonical form trivializes \(\omega_Y^{[2]}\) near the generic point of \(\Gamma\), whereas a local generator of \(\omega_Y\) there would force the line bundle to have odd order (Lemma~\ref{lem:oddperiod}).

\subsection*{Acknowledgements}

Heesang Park was supported by the Basic Science Research Program through the National Research Foundation of Korea (NRF) (RS-2026-25590534). Dongsoo Shin was supported by the Basic Science Research Program through the National Research Foundation of Korea (NRF) (NRF-2023R1A2C1007293). The authors thank the Korea Institute for Advanced Study for its warm hospitality during their appointments as associate members. 

\subsection*{AI disclosure}

We used AI tools, including ChatGPT (OpenAI) and Claude (Anthropic), to assist in developing ideas and checking mathematical arguments, searching for counterexamples to Koll\'ar's conjecture, and drafting and revising the manuscript. We take full responsibility for the contents of the manuscript.

\section{A fixed projective pair and its deformations}
\label{sec:central}

Let \((V,0)\) be a normal complex surface singularity. We construct a projective compactification \(S\) of \((V,0)\) that is smooth away from \(0\) (Proposition~\ref{prop:central}). We choose a smooth very ample divisor \(B\) on \(S\) disjoint from \(0\) and prove that \(\operatorname{Def}(S,B) \to \operatorname{Def}(V,0)\) is formally smooth (Proposition~\ref{prop:lift}).

\subsection{A projective normalization}

We realize \(S\) as the normalization of an integral hypersurface in \(\mathbb{P}^3\) and obtain an ample line bundle \(H_0\) on \(S\) such that \(H^1(S,H_0^j) = 0\) for every \(j \in \mathbb{Z}\) (Proposition~\ref{prop:central}).

\subsubsection*{The projection}

Embed \((V,0)\) in \((\mathbb{C}^N,0)\) and let \(\pi\colon\mathbb{C}^N \to \mathbb{C}^3\) be a general linear projection. Denote by \((Y,0) \subset (\mathbb{C}^3,0)\) the image of \((V,0)\) under \(\pi\). Then \(Y\) is a hypersurface near \(0\) and the restriction \(\pi|_V\colon(V,0) \to (Y,0)\) is finite and generically one-to-one. Since \(V\) is normal, \(\pi|_V\) is the normalization map of \(Y\). Moreover, after shrinking \(Y\) around the origin, every singular point of \(Y \setminus \{0\}\) is an ordinary double crossing. At each such point \(Y\) is defined by \(uv = 0\) in suitable analytic coordinates \(u,v,w\) (see Parameswaran and van Straten~\cite[Section~2, p.~990]{PVS}).

\subsubsection*{A projective extension of the conductor curve}

We extend the conductor curve of the normalization of \(Y\) to a projective curve \(D \subset \mathbb{P}^3\) with a Hilbert--Burch resolution of the form~\eqref{eq:hb-resolution} (Lemma~\ref{lem:projective-conductor}).

Identify \(\mathbb{C}^3\) with an affine chart of \(\mathbb{P}^3\) and denote its origin by \(p\). In affine coordinates \(x_1,x_2,x_3\) centered at \(p\), put \(P = \mathbb{C}\{x_1,x_2,x_3\}\) and let \(\mathfrak{m}\) be its maximal ideal. Let \(f \in P\) be a reduced local equation of \(Y\) at \(p\). Put \(C = P/(f)\) and \(U = \mathcal{O}_{V,0}\). The normalization map identifies \(C\) with a subring of \(U\). Evaluation at \(1\) identifies \(\Hom_C(U,C)\) with the conductor
\[
 J = \{c \in C : cU \subset C\}.
\]
Let \(D_0 \subset Y\) be the closed analytic subspace defined by \(J\).

If \(J = C\), then \(U = C\) and \(D_0 = \varnothing\). In this case set \(D = \varnothing\) and \(I_D = \mathcal{O}_{\mathbb{P}^3}\) and proceed to Lemma~\ref{lem:projective-hypersurface}.

\begin{lemma}\label{lem:projective-conductor}
Suppose \(J \ne C\). There exists a projective curve \(D \subset \mathbb{P}^3\) with the following properties.
\begin{enumerate}[label=\textup{(\roman*)}]
\item An analytic change of coordinates at \(p\) identifies \((D,p)\) with \((D_0,p)\).
\item \(D\) is smooth away from \(p\).
\item The ideal sheaf \(I_D\) admits a Hilbert--Burch resolution of the form~\eqref{eq:hb-resolution} for some integers \(s \ge 2\) and \(b \ge 1\).
\end{enumerate}
\end{lemma}

\begin{proof}
We follow de Jong~\cite[proof of Theorem~2-2]{DJ} and Parameswaran and van Straten~\cite[Section~2, p.~990]{PVS}. We first show that \(D_0\) is a reduced Cohen--Macaulay curve and express its ideal in the ambient ring \(P\) in terms of the maximal minors of a Hilbert--Burch matrix \(M_0\). We prove finite determinacy of \(M_0\) and replace it by a general homogeneous matrix of sufficiently high degree subject to a congruence at \(p\). The maximal minors of this matrix define \(D\).

Since \(U\) is normal of dimension two and finite over \(C\), it is a maximal Cohen--Macaulay \(C\)-module. Its dual \(\Hom_C(U,C)\) is also maximal Cohen--Macaulay since \(C\) is Gorenstein. Thus the exact sequence
\[
 0 \to J \to C \to C/J \to 0
\]
gives \(\operatorname{depth}(C/J) \ge 1\). Since \(C \subset U\) is finite and birational, \(J \ne 0\). Hence \(D_0\) is a Cohen--Macaulay curve. At an ordinary double crossing \(uv = 0\), the conductor is \((u,v)\). It follows that \(D_0\) is generically reduced and therefore reduced. In particular, \(f\) and its first derivatives vanish on \(D_0\).

By the Hilbert--Burch theorem~\cite[p.~944]{Burch68}, the ideal of \(D_0\) in \(P\) admits an \(s \times (s-1)\) presentation matrix \(M_0\) whose maximal minors generate the ideal. Put \(\mathcal{M} = \operatorname{Mat}_{s,s-1}(P)\) and, for \(M \in \mathcal{M}\), define
\[
 T(M) = \operatorname{Mat}_s(P)M + M\operatorname{Mat}_{s-1}(P) + \sum_{i = 1}^3 P\partial_i M.
\]
By the product and chain rules, invertible row and column operations and analytic changes of coordinates carry \(T(M)\) to the corresponding submodule for the transformed matrix.

We claim that \(\mathcal{M}/T(M_0)\) has finite length. Outside \(D_0\), the matrix \(M_0\) has full rank, so \(\operatorname{Mat}_s(P)M_0\) generates \(\mathcal{M}\) locally. At a smooth point of \(D_0\), the rank of \(M_0\) is \(s-2\), since otherwise the differentials of all maximal minors would vanish. Splitting off an identity block of size \(s-2\) leaves a column of two functions generating the ideal of \(D_0\). Their differentials are linearly independent. Thus \(T(M_0) = \mathcal{M}\) locally away from \(p\), proving the claim. In particular, there is an integer \(a \ge 0\) such that
\begin{equation}\label{eq:matrix-bound}
 \mathfrak{m}^a\mathcal{M} \subset T(M_0).
\end{equation}

Since \(\mathfrak{m}^{a+2}\mathcal{M} \subset \mathfrak{m}^2 T(M_0)\), the finite determinacy criterion of da Silva Pereira~\cite[Theorem~3.1]{Pereira17} implies that every matrix congruent to \(M_0\) modulo \(\mathfrak{m}^{a+2}\) is equivalent to \(M_0\) under invertible row and column operations and an analytic change of coordinates. In particular,~\eqref{eq:matrix-bound} holds for every such matrix with the same \(a\).

Choose an integer \(b \ge a+3\) and let \(M\) be a general \(s \times (s-1)\) matrix of homogeneous polynomials of degree \(b\) whose dehomogenization at \(p\) is congruent to \(M_0\) modulo \(\mathfrak{m}^{a+2}\). Let \(D \subset \mathbb{P}^3\) be the subscheme defined by the maximal minors of \(M\). By the finite determinacy of \(M_0\), an analytic change of coordinates at \(p\) identifies \((D,p)\) with \((D_0,p)\). This proves \textup{(i)}.

To prove \textup{(ii)}, we adapt the argument of Schaps~\cite[proof of Theorem~2, pp.~126--127]{Schaps73}. For any \(x \ne p\), choose a linear form \(L_1\) with \(L_1(p) = 0\) and \(L_1(x) \ne 0\). By adding products of \(L_1^{a+2}\) with forms of degree \(b-a-2 \ge 1\) to the entries of \(M\), we can vary their values and first derivatives independently at \(x\) without changing the prescribed congruence at \(p\).

In the space of \(s \times (s-1)\) matrices, the locus of matrices of rank at most \(s-3\) has codimension six when nonempty. The locus of matrices of rank \(s-2\) is smooth of codimension two. At a fixed point mapping to this locus, failure of transversality imposes two further conditions on the first derivatives. Since \(\dim \mathbb{P}^3 = 3\), a general \(M\) avoids the former locus and is transverse to the latter away from \(p\). Thus \(D\) is a projective curve smooth away from \(p\).

Finally, since \(D\) has codimension two in \(\mathbb{P}^3\), the Hilbert--Burch theorem gives the resolution
\begin{equation}\label{eq:hb-resolution}
 0 \to \mathcal{O}_{\mathbb{P}^3}(-sb)^{s-1} \xrightarrow{M}
 \mathcal{O}_{\mathbb{P}^3}(-(s-1)b)^s \to I_D \to 0.
\end{equation}
This proves \textup{(iii)}.
\end{proof}

For \(J \ne C\), retain the notation of the proof of Lemma~\ref{lem:projective-conductor}. Use the change of coordinates in \textup{(i)} to identify \(D_0\) with \(D\) near \(p\) and denote the transformed equation of \(Y\) again by \(f\).

\subsubsection*{A projective extension of the hypersurface}

We choose a homogeneous polynomial \(F\) so that the hypersurface \(X = (F = 0)\) has the same analytic type as \(Y\) at \(p\) and only ordinary double crossings and pinch points along \(D \setminus \{p\}\) (Lemma~\ref{lem:projective-hypersurface}). The normalization of \(X\) gives the projective compactification of \((V,0)\) (Proposition~\ref{prop:central}).

\begin{lemma}\label{lem:projective-hypersurface}
For every sufficiently large integer \(d\), there exists an integral hypersurface \(X \subset \mathbb{P}^3\) of degree \(d\) with the following properties.
\begin{enumerate}[label=\textup{(\roman*)}]
\item An analytic change of coordinates at \(p\) fixing \(D\) pointwise identifies \((X,p)\) with \((Y,p)\).
\item \(X\) is smooth outside \(D \cup \{p\}\).
\item Every point of \(D \setminus \{p\}\) is an ordinary double crossing or a pinch point of \(X\).
\end{enumerate}
\end{lemma}

We require \(F\) and its first derivatives to vanish along \(D\). To preserve the analytic type at \(p\), we impose a congruence on \(F\) (Lemma~\ref{lem:central-determinacy}). For sufficiently large \(d\), a general \(F\) satisfying both conditions defines a hypersurface as in Lemma~\ref{lem:projective-hypersurface}.

Let
\[
 \mathcal{Q} = \ker\left(I_D \xrightarrow{d} \Omega^1_{\mathbb{P}^3}|_D\right)
\]
be the primitive ideal of \(D\) in the sense of Pellikaan~\cite[Definition~1.1 and Remark~1.4]{Pellikaan88}. Since \(D\) is smooth away from \(p\), we have \(\mathcal{Q} = I_D^2\) on \(\mathbb{P}^3 \setminus \{p\}\). At \(p\) we take analytic stalks. Put \(I = I_{D,p}\) and
\[
 T_D(f) = Pf+\sum_{i = 1}^3 I\partial_i f.
\]
If \(D = \varnothing\), then \(\mathcal{Q} = \mathcal{O}_{\mathbb{P}^3}\), \(I = P\) and \(T_D(f) = (f,\partial_1 f,\partial_2 f,\partial_3 f)\).

Since \(f\) and its first derivatives vanish along \(D\), we have \(f \in \mathcal{Q}_p\) and \(T_D(f) \subset \mathcal{Q}_p\). On a neighborhood of \(p\), the ideal sheaf with stalk \(T_D(f)\) at \(p\) is generated by \(u^2,uv,v^2\) at an ordinary double crossing \(uv = 0\) and is the unit ideal outside \(D \cup \{p\}\). Thus \(\mathcal{Q}_p/T_D(f)\) has finite length, so there is an integer \(k \ge 0\) such that
\begin{equation}\label{eq:contact-bound}
 \mathfrak{m}^k\mathcal{Q}_p \subset T_D(f) \subset \mathcal{Q}_p.
\end{equation}

\begin{lemma}\label{lem:central-determinacy}
If \(h \in \mathfrak{m}^{k+2}\mathcal{Q}_p\), there exist an analytic change of coordinates \(\varphi\) at \(p\) fixing \(D\) pointwise and a unit \(u \in P\) such that
\[
 (f+h)\circ\varphi = uf.
\]
Moreover, \(T_D(f+h) = T_D(f)\).
\end{lemma}

\begin{proof}
We adapt the argument of Pellikaan~\cite[proof of Theorem~6.5(b)]{Pellikaan88} and Parameswaran and van Straten~\cite[Theorem~2.1]{PVS} to coordinate changes fixing \(D\) pointwise.

Put \(f_t = f+th\) for \(0 \le t \le 1\). Since \(\partial_i\mathcal{Q}_p \subset I\) and \(I^2 \subset \mathcal{Q}_p\), we have
\[
 I\partial_i h \subset \mathfrak{m}^{k+1}\mathcal{Q}_p
 \subset \mathfrak{m}T_D(f).
\]
Let \(g_1,\ldots,g_r\) be generators of \(I\). The two lists of generators \(f_t,g_j\partial_i f_t\) and \(f,g_j\partial_i f\) are related by a matrix congruent to the identity modulo \(\mathfrak{m}\). This matrix is invertible in a neighborhood of \(p\) for all \(0 \le t \le 1\). Hence
\[
 T_D(f_t) = T_D(f),\quad h \in \mathfrak{m}^2 T_D(f_t).
\]
We may therefore write
\[
 \frac{\partial f_t}{\partial t} = c_t f_t+\xi_t(f_t),\quad
 \xi_t = \sum_{i = 1}^3 v_{i,t}\frac{\partial}{\partial x_i},
\]
where \(c_t\) and \(v_{i,t}\) depend analytically on \(x,t\) and \(v_{i,t} \in \mathfrak{m}^2 I\).

Let \(\varphi_t\) be the flow of the time-dependent vector field \(-\xi_t\) with \(\varphi_0 = \mathrm{id}\). After shrinking the neighborhood of \(p\), the flow exists for \(0 \le t \le 1\) and fixes \(D\) pointwise. Since
\[
 \frac{d}{dt}(f_t\circ\varphi_t)
 = (c_t\circ\varphi_t)(f_t\circ\varphi_t),
\]
we obtain \(f_1\circ\varphi_1 = uf\) for some unit \(u \in P\).
\end{proof}

\begin{proof}[Proof of Lemma~\ref{lem:projective-hypersurface}]
Following de Jong~\cite[proof of Theorem~2-2]{DJ}, we prescribe the class of \(f\) modulo \(\mathfrak{m}^{k+2}\mathcal{Q}_p\). Let \(\mathcal{I}_p\) be the ideal sheaf of \(p\) in \(\mathbb{P}^3\). For sufficiently large \(d\), the sheaf \(\mathcal{I}_p^{k+2}\mathcal{Q}(d-1)\) is globally generated and
\begin{equation}\label{eq:conductor-vanishing}
 H^1(\mathbb{P}^3,\mathcal{I}_p^{k+2}\mathcal{Q}(d)) = 0.
\end{equation}
Since analytification preserves the quotient of finite length \(\mathcal{Q}_p/\mathfrak{m}^{k+2}\mathcal{Q}_p\), the restriction map
\[
 H^0(\mathbb{P}^3,\mathcal{Q}(d)) \to
 \mathcal{Q}_p/\mathfrak{m}^{k+2}\mathcal{Q}_p
\]
is surjective, where we use the fixed affine chart at \(p\) to trivialize \(\mathcal{O}_{\mathbb{P}^3}(d)\). Thus the sections \(F \in H^0(\mathbb{P}^3,\mathcal{Q}(d))\) satisfying
\[
 F-f \in \mathfrak{m}^{k+2}\mathcal{Q}_p
\]
form a nonempty affine space. By Lemma~\ref{lem:central-determinacy}, every such \(F\) satisfies \textup{(i)}.

The classes of the nonzero sections in this affine space are dense in the linear system they span. This linear system contains all products of sections of \(\mathcal{I}_p^{k+2}\mathcal{Q}(d-1)\) with linear forms. Hence it has no fixed divisor and separates points and tangent vectors outside \(D \cup \{p\}\). By Bertini's theorem, a general member \(X = (F = 0)\) is integral and smooth outside \(D \cup \{p\}\). This proves \textup{(ii)}.

If \(D = \varnothing\), there is nothing further to prove. Suppose \(D \ne \varnothing\). At each \(x \in D \setminus \{p\}\), choose local analytic coordinates \(u,v,t\) with \(I_D = (u,v)\). Since \(\mathcal{Q} = I_D^2\) near \(x\), we may write
\[
 F \equiv a(t)u^2+2b(t)uv+c(t)v^2 \pmod{I_D^3}.
\]
The products considered above allow us to prescribe independently the values and first derivatives of \(a,b,c\) at \(x\), since the sections of \(\mathcal{I}_p^{k+2}\mathcal{Q}(d-1)\) generate \(I_D^2/I_D^3\) locally.

At a fixed point of \(D \setminus \{p\}\), the vanishing of the quadratic form imposes three independent conditions. At a point where the quadratic form has rank one, the equations \(ac-b^2 = 0\) and \((ac-b^2)' = 0\) have linearly independent differentials in the six variables \(a,b,c,a',b',c'\), where the prime denotes differentiation with respect to \(t\). Since \(D\) is a curve, for a general \(F\) the quadratic form is everywhere nonzero on \(D \setminus \{p\}\) and its discriminant has only simple zeros.

At a point where the quadratic form has rank two, the Morse lemma with parameters gives an ordinary double crossing. At a simple zero of the discriminant, completing the square in suitable analytic coordinates gives
\[
 F = u^2+v^2h(v,t),\quad h(0,0) = 0,\quad
 \frac{\partial h}{\partial t}(0,0) \ne 0.
\]
Taking \(-h(v,t)\) as the new coordinate \(t\), we obtain the pinch point \(u^2 = v^2t\). This proves \textup{(iii)}.
\end{proof}

\begin{proposition}\label{prop:central}
For every normal complex surface singularity \((V,0)\), there exists a normal projective surface \(S\), smooth away from a point denoted by \(0\), such that \((S,0) \simeq (V,0)\) analytically. We may take \(S\) to be the normalization of an integral hypersurface \(X \subset \mathbb{P}^3\), with normalization map \(\nu\colon S \to X\). Moreover, \(0\) is the unique point of \(S\) over \(p\), and the ample line bundle \(H_0 = \nu^*\mathcal{O}_X(1)\) satisfies
\[
 H^1(S,H_0^j) = 0
\]
for every \(j \in \mathbb{Z}\).
\end{proposition}

\begin{proof}
Let \(X\) be the hypersurface constructed in Lemma~\ref{lem:projective-hypersurface} and let \(\nu\colon S \to X\) be its normalization. Since normalization commutes with analytification, \textup{(i)} identifies the normalization of \((X,p)\) with \((V,0)\). Thus exactly one point of \(S\) lies over \(p\), and at this point we have \((S,0) \simeq (V,0)\) analytically.

The normalization of an ordinary double crossing is smooth and its conductor is \((u,v)\). The normalization of a pinch point \(u^2 = v^2t\) is given by
\[
 (v,z) \mapsto (vz,v,z^2).
\]
The local ring of the pinch point consists of the functions on the normalization whose restrictions to \(v = 0\) are even in \(z\). Hence its conductor is also \((u,v)\). It follows from \textup{(ii)} and \textup{(iii)} that \(S\) is smooth away from \(0\) and that the conductor of \(\nu\) is \(J_X = I_D/(F)\). If \(D = \varnothing\), then \(X\) is normal and \(J_X = \mathcal{O}_X\).

By~\eqref{eq:hb-resolution}, we have \(H^1(\mathbb{P}^3,I_D(j)) = 0\) for every \(j \in \mathbb{Z}\). The same vanishing holds for \(D = \varnothing\) since \(I_D = \mathcal{O}_{\mathbb{P}^3}\). The exact sequence
\[
 0 \to \mathcal{O}_{\mathbb{P}^3}(-d) \xrightarrow{F} I_D \to J_X \to 0
\]
therefore gives \(H^1(X,J_X(j)) = 0\) for every \(j \in \mathbb{Z}\).

By finite duality and adjunction, \(\nu_*\omega_S = J_X(d-4)\) as in Parameswaran and van Straten~\cite[proof of Theorem~1.1]{PVS}. Thus Serre duality and the projection formula give
\[
 H^1(S,H_0^j)^\vee
 \simeq H^1(S,\omega_S\otimes H_0^{-j})
 \simeq H^1(X,J_X(d-4-j))
 = 0. \qedhere
\]
\end{proof}

\subsection{The conductor in a deformation}\label{sec:relative-conductor}

We show that a finite lifting of the composite \(S \xrightarrow{\nu} X \hookrightarrow \mathbb{P}^3\) determines deformations of \(X\) and \(D\) satisfying~\eqref{eq:relative-conductor} (Lemma~\ref{lem:relative-conductor}\textup{(i)}). Dualizing the conductor ideal recovers the lifted surface (Lemma~\ref{lem:relative-conductor}\textup{(ii)}).

De Jong and van Straten~\cite[Theorem~(1.3)]{DS} identify local deformations of the normalization map with admissible deformations of the image and conductor. We use their admissibility condition~\cite[p.~185, after Definition~1.13]{DSNonisolated} and ring condition~\cite[Proposition~(1.8)]{DS} globally.

Let \(A\) be a local Artin \(\mathbb{C}\)-algebra with residue field \(\mathbb{C}\). For a degree-\(d\) equation \(F_A\) lifting \(F\), put \(X_A = (F_A = 0)\) and \(C_A = \mathcal{O}_{X_A}\). We call a pair \((D_A,F_A)\) admissible if \(D_A\) is a flat embedded lifting of \(D\) and
\begin{equation}\label{eq:relative-conductor}
 (F_A,d_{\mathbb{P}^3_A/A}F_A)|_{D_A} = (0,0).
\end{equation}
Write \(J_A = \mathcal{I}_{D_A/X_A}\) and \((-)^* = \mathcal{H}\mathrm{om}_{C_A}(-,C_A)\).

\begin{lemma}[Relative conductor]\label{lem:relative-conductor}\leavevmode
\begin{enumerate}[label=\textup{(\roman*)}]
\item For a finite lifting \(\nu_A\colon S_A \to \mathbb{P}^3_A\) of \(\nu\) with \(S_A\) flat over \(A\), the zeroth Fitting ideal of \((\nu_A)_*\mathcal{O}_{S_A}\) defines a relative hypersurface \(X_A = (F_A = 0)\). Let \(D_A\) be the subscheme of \(X_A\) defined by the conductor of \(\mathcal{O}_{X_A} \subset (\nu_A)_*\mathcal{O}_{S_A}\). Then \((D_A,F_A)\) is admissible.
\item Conversely, for an admissible pair the inclusion \(J_A \hookrightarrow C_A\) induces
\begin{equation}\label{eq:relative-dual-algebra}
 \mathcal{E}\mathrm{nd}_{C_A}(J_A) = J_A^*.
\end{equation}
This is a commutative \(A\)-flat algebra whose formation commutes with base change between local Artin \(\mathbb{C}\)-algebras. In \textup{(i)}, \(\operatorname{Spec}_{X_A}J_A^*\) recovers \(S_A\) functorially for isomorphisms of finite liftings.
\end{enumerate}
Both assertions hold locally at \(p\).
\end{lemma}

\begin{proof}
Let \(T\) be an \(A\)-flat coherent \(C_A\)-module with maximal Cohen--Macaulay central fiber. Locally, its central fiber admits a free resolution of length one with a square presentation matrix on \(\mathbb{P}^3\). Lift the generators to \(T\). Since \(T\) is flat over \(A\), the module of relations commutes with reduction. Lifting a basis of the relations thus gives a free resolution of \(T\) of the same form. The transpose of the lifted matrix presents \(T^* = \mathcal{E}\mathrm{xt}^1_{\mathbb{P}^3_A}(T,\mathcal{O}_{\mathbb{P}^3_A}(-X_A))\). Since the transpose is injective on the central fiber, \(T^*\) is flat over \(A\) and its formation commutes with base change. Dualizing twice gives \(T \simeq T^{**}\) by biduality on the Gorenstein central fiber (see de Jong and van Straten~\cite[Propositions~(1.7)(iv) and~(A.11)(ii)]{DS}).

Let \(Z\) consist of \(p\) and the pinch points. Write \(\mathfrak{m}_A\) for the maximal ideal of \(A\). For an \(A\)-flat sheaf, each graded piece of the \(\mathfrak{m}_A\)-adic filtration is a direct sum of copies of the central fiber. If the central fiber has no nonzero subsheaf supported on \(Z\), the same holds for the sheaf. It therefore suffices to check identities in such sheaves away from \(Z\).

\textup{(i)} Let \(U_A = (\nu_A)_*\mathcal{O}_{S_A}\). The central fiber of \(U_A\) is Cohen--Macaulay and has generic length one on \(X\). For the local construction of the image by a determinant, see de Jong and van Straten~\cite[proof of Theorem~(1.16)(iii)]{DS}. Thus the determinant of a square presentation matrix of the central fiber is \(F\) up to a unit~\cite[Proposition~3.2]{MondPellikaan89}. The lifted determinant annihilates \(U_A\) and defines a relative Cartier divisor \(X_A\) of degree \(d\), since \(\Pic(\mathbb{P}^3_A) = \Pic(\mathbb{P}^3)\). For a quotient \(A \twoheadrightarrow \bar{A}\), we may multiply \(F_A\) by a unit of \(A\) so that its reduction is any prescribed degree-\(d\) equation of \(X_A \times_{\Spec A}\Spec \bar{A}\) lifting \(F\).

The unit map \(C_A \to U_A\) and evaluation at \(1\) from \(U_A^*\) to \(C_A\) are injective with flat cokernels over \(A\) by the fiberwise flatness criterion. Let \(J_A\) be the image of evaluation and \(\mathcal{O}_{D_A} = C_A/J_A\). The central fibers of \(U_A\) and \(\mathcal{O}_{D_A}\) are Cohen--Macaulay on their respective supports. At closed points of these supports their stalks have dimensions two and one, respectively.

At an ordinary double crossing the idempotents separating the branches lift to \(U_A\). The restrictions of \(\nu_A\) to the two lifted branches are closed immersions into \(\mathbb{P}^3_A\) by Nakayama's lemma, with equations \(u,v\) forming part of a relative coordinate system. Thus \(F_A = uv\) up to a unit and \(J_A = (u,v)\). It follows that~\eqref{eq:relative-conductor} and the identity \(\lambda(a) = \lambda(1)a\) for \(\lambda \in U_A^*\), \(a \in U_A\) hold away from \(Z\), hence everywhere. Thus \(J_A\) is the conductor, since every conductor element acts by multiplication into \(C_A\).

\textup{(ii)} For an admissible pair, \(J_A\) is flat over \(A\) with maximal Cohen--Macaulay central fiber. Along \(D \setminus Z\) take relative coordinates with \(D_A = (u = v = 0)\). By~\eqref{eq:relative-conductor}, \(F_A \in (u,v)^2\) and the discriminant of its quadratic part in \(u,v\) is a unit, so diagonalization and extraction of square roots give \(F_A = uv\) in new coordinates. The identities \(\operatorname{ann}(u) = (v)\) and \(\operatorname{ann}(v) = (u)\) show that every functional on \(J_A\) acts by multiplication on each of the summands \((u)\) and \((v)\). Thus its composite with \(C_A \to \mathcal{O}_{D_A}\) vanishes, as do commutators in \(\mathcal{E}\mathrm{nd}_{C_A}(J_A)\), first off \(Z\) and then everywhere. This gives~\eqref{eq:relative-dual-algebra}.

In \textup{(i)}, biduality identifies \(U_A\) with \(J_A^*\) by \(a \mapsto (\lambda(1) \mapsto \lambda(a))\). This identification is functorial and respects products off \(Z\), hence everywhere. The proof applies also locally at \(p\).
\end{proof}

\subsection{Prescribing the local lifting}\label{sec:lift}

We lift the conductor curve \(D\) and the hypersurface equation \(F\) compatibly with a prescribed deformation of \((V,0)\). We recover the surface by dualizing the conductor ideal (Lemma~\ref{lem:relative-conductor}\textup{(ii)}) and lift the divisor \(B\) to obtain a deformation of the pair inducing the prescribed local deformation (Proposition~\ref{prop:lift}).

Choose \(\ell\) sufficiently large and divisible so that \(L = H_0^\ell\) embeds \(S\) in codimension at least three. By Inamdar~\cite[Theorem~1.6]{Inamdar}, we may also assume that \(L\) satisfies property \(N_3\). Thus \(L\) is normally generated, the homogeneous ideal of \(S\) is generated by quadrics, and the first two syzygy modules of the ideal are generated by linear relations. Choose a smooth \(B \in |L|\) disjoint from \(0\). Since \(H^1(S,L) = 0\), a basis of \(H^0(S,L)\) lifts to any deformation \((S_A,B_A)\) of \((S,B)\) over a local Artin \(\mathbb{C}\)-algebra \(A\). By Nakayama's lemma the lifted sections give a closed immersion \(S_A \hookrightarrow \mathbb{P}_A^{h^0(S,L)-1}\). We use Serre's comparison theorems~\cite[Section~3, Theorems~1--3]{SerreGAGA} for coherent sheaves on this projective space.

Let \(A' \to A\) be a small extension with kernel \(K\) annihilated by \(\mathfrak{m}_{A'}\). Fix a deformation \((S_A,B_A)\) of \((S,B)\) over \(A\), a deformation \(V_{A'}\) of \((V,0)\) over \(A'\), and an isomorphism \(\alpha\colon V_{A'} \otimes_{A'} A \to (S_A,0)\) inducing the given identification on the special fiber.

\begin{proposition}\label{prop:lift}
The pair \((S_A,B_A)\) has a lifting \((S_{A'},B_{A'})\) with an isomorphism \(V_{A'} \to (S_{A'},0)\) lifting \(\alpha\). In particular \(\operatorname{Def}(S,B) \to \operatorname{Def}(V,0)\) is formally smooth.
\end{proposition}

\begin{proof}
The bundle \(\mathcal{O}_{S_A}(B_A)\) has an \(\ell\)-th root \(H_A\) lifting \(H_0\), since the transition functions admit unique roots lifting those of \(H_0\) in compatible frames. Since \(H^1(S,H_0) = 0\), the four sections defining \(\nu\) lift to sections of \(H_A\). The resulting map \(\nu_A\) is finite by properness and finiteness on the central fiber. Lift the pullbacks of the affine coordinates \(x_1,x_2,x_3\) under \(\nu_A\circ\alpha\) to functions on \(V_{A'}\). These functions define a finite local map to \((\mathbb{P}^3_{A'},p)\). Lemma~\ref{lem:relative-conductor}\textup{(i)} gives a global admissible pair \((D_A,F_A)\) and a local lifting \((D',F')\) at \(p\).

Suppose first that \(D \ne \varnothing\). Lift~\eqref{eq:hb-resolution} to a presentation \(M_A\) of \(I_{D_A}\) by Ellingsrud~\cite[Proposition~1(iii), pp.~424--425]{Ellingsrud75}. Then lift \(M_A\) locally at \(p\) to a presentation \(M'\) of \(I_{D'}\) as in Schaps~\cite[Theorem~1]{Schaps73}. In both steps flatness of the curve and its ideal makes the kernels commute with reduction, so we can lift generators and then a basis of relations locally. Globally the lifts exist by \(H^1(\mathbb{P}^3,I_D((s-1)b)) = 0\) and \(H^1(\mathbb{P}^3,\mathcal{O}) = 0\), since the central syzygy sheaf twisted by \(sb\) is trivial. A regular sequence of length two in \(I_D\) lifts, so the Hilbert--Burch theorem identifies the ideals \(I_{D_A}\) and \(I_{D'}\) with the ideals of maximal minors of \(M_A\) and \(M'\), respectively.

Lift \(M_A\) to a homogeneous matrix \(\widetilde{M}\) over \(A'\). In the affine chart at \(p\), we use the same notation for the dehomogenized matrices. The difference \(M'-\widetilde{M}\) belongs to \(K \otimes_{\mathbb{C}}\mathcal{M}\). By~\eqref{eq:matrix-bound} for \(M\) and the inequality \(a < b\), we can write this difference as the sum of a polynomial matrix of degree at most \(b\) with coefficients in \(K\) and a matrix of the form
\[
 R_1 M + M R_2 + \sum_i h_i\partial_i M
\]
where the entries of \(R_1,R_2\) and the functions \(h_i\) lie in \(K \otimes_{\mathbb{C}} P\). Homogenize the polynomial matrix to degree \(b\) and add it to \(\widetilde{M}\). The maximal minors of the resulting matrix define a flat lifting \(D_{A'}\) by fiberwise exactness of the Hilbert--Burch complex.

Since \(\mathfrak{m}_{A'}K = 0\), multiplication on the left by \(1+R_1\), multiplication on the right by \(1+R_2\) and the substitution \(x_i \mapsto x_i+h_i\) account for the remaining difference exactly. Transport the local map and \(F'\) by the corresponding change of coordinates so that the ideal of \(D'\) agrees with that of \(D_{A'}\) at \(p\). If \(D = \varnothing\), set \(D_{A'} = \varnothing\).

In either case, lift \(F_A\) locally subject to~\eqref{eq:relative-conductor}. At \(p\) take \(F'\). Along \(D \setminus \{p\}\), write \(F_A\) locally as a sum of products of elements of \(I_{D_A}\) and lift the factors to \(I_{D_{A'}}\). The local liftings differ by sections of \(K \otimes_{\mathbb{C}}\mathcal{Q}(d)\), since \(K\mathcal{O}_{D_{A'}} = K \otimes_{\mathbb{C}}\mathcal{O}_D\) by flatness. Prescribing \(F'\) modulo \(K \otimes_{\mathbb{C}}\mathfrak{m}^{k+2}\mathcal{Q}_p\) thus gives a torsor under \(K \otimes_{\mathbb{C}}\mathcal{I}_p^{k+2}\mathcal{Q}(d)\). It has a global section \(F_{A'}\) by~\eqref{eq:conductor-vanishing} and Serre's comparison theorem.

By Lemma~\ref{lem:central-determinacy},~\eqref{eq:contact-bound} holds for \(F\), so \(F'-F_{A'} = cF+\sum_i v_i\partial_i F\) with \(c \in K \otimes_{\mathbb{C}} P\) and \(v_i \in K \otimes_{\mathbb{C}} I\). Thus \(F' = (1+c)F_{A'}(x+v)\). The substitution reduces to the identity over \(A\) and preserves \(D_{A'}\) since \(K \otimes_{\mathbb{C}} I \subset I_{D_{A'},p}\) by flatness.

Lemma~\ref{lem:relative-conductor}\textup{(ii)} gives a flat projective lifting \(S_{A'}\) of \(S_A\) whose local identification with \(V_{A'}\) lifts \(\alpha\) by functoriality. The pullback of \(\mathcal{O}_{\mathbb{P}^3_{A'}}(\ell)\) lifts \(\mathcal{O}_{S_A}(B_A)\). Since \(H^1(S,L) = 0\), the section defining \(B_A\) lifts and defines \(B_{A'}\).
\end{proof}

\section{Equations for the semi-universal deformation and its smoothing components}
\label{sec:extension}

We recover the quadrics defining a deformation of \(S\) from products of lifted sections of \(\mathcal{O}_S(B)|_{3B}\) on a deformation of \(3B\) (Propositions~\ref{prop:theta-products} and~\ref{prop:recover-H}). We obtain a semi-universal deformation of \((V,0)\) by restricting the universal family on the Hilbert scheme to a transverse slice (Theorem~\ref{thm:slice}). Its discriminant determines the smoothing components (Corollary~\ref{cor:smoothing}). These results give Theorem~\ref{main:pair}.

\subsection{Extension from \texorpdfstring{\(3B\)}{3B} and the Hilbert scheme}

We determine when a locally trivial deformation of \(3B\) with its polarization and distinguished section extends to a deformation of \((S,B)\) (Theorem~\ref{thm:extension}). We then describe the Hilbert scheme near \([S]\) in terms of the defining quadrics (Proposition~\ref{prop:chart}).

For the pair of Proposition~\ref{prop:lift}, put \(Y = 3B\), \(M = L|_Y\) and \(W = H^0(Y,M)\). Denote the defining section of \(B\) and its restriction to \(Y\) by \(w\). For each \(n \ge 0\) we have the exact sequence
\begin{equation}\label{eq:extension-restriction}
0 \to L^{n-3} \xrightarrow{w^3} L^n \to M^n \to 0.
\end{equation}
Since \(H^1(S,L^j) = 0\) for every \(j \in \mathbb{Z}\) by Proposition~\ref{prop:central}, restriction is surjective on global sections. It is an isomorphism for \(n = 1,2\). Put \(P = \Sym W\), \(P_A = P \otimes_{\mathbb{C}} A\) and let \(I\) be the homogeneous ideal of \(S \subset \mathbb{P}(W^*)\). By property \(N_3\), the minimal graded free resolution of \(P/I\) begins with
\begin{equation}\label{eq:extension-resolution}
 P(-4)^{b_3} \xrightarrow{d_3} P(-3)^{b_2} \xrightarrow{d_2} P(-2)^{b_1} \xrightarrow{d_1} P \to P/I \to 0.
\end{equation}
Hence the section ring of \((Y,M)\) is \(P/(I,w^3)\) and \(K_0 = I_2\) is the kernel of the multiplication map \(\mu\colon \Sym^2 W \to H^0(Y,M^2)\). Following Wahl~\cite[proof of Theorem~7.1]{Wahl97}, we lift quadrics and their linear syzygies. We use \(d_3\) to eliminate possible multiples of \(w^3\) in the lifted relations.

A locally trivial deformation \((Y_A,M_A,w_A)\) of \((Y,M,w)\) has local coordinates \(u,z\) over \(A\) with \(z^3 = 0\) and a frame \(e\) with \(w_A = ze\). Restricting a deformation of \((S,B)\) to \(3B_A\) gives such a triple.

\begin{theorem}\label{thm:extension}
A locally trivial deformation \((Y_A,M_A,w_A)\) over a local Artin \(\mathbb{C}\)-algebra \(A\) extends to a deformation of \((S,B)\) if and only if \(H^0(Y_A,M_A) \to W\) is surjective. When this map is surjective, choose lifts of a basis of \(W\) with \(w_A\) as the first lifted section. The quadratic relations among the lifted sections define the unique embedded deformation of \(S\) in these coordinates extending \((Y_A,M_A,w_A)\).
\end{theorem}

\begin{lemma}\label{lem:extension-flat}
Let \(D\) be a matrix over a local Noetherian \(\mathbb{C}\)-algebra \(A\) with residue field \(\mathbb{C}\), and write \(I_j(D)\) for the ideal generated by its \(j \times j\) minors. If \(D(0)\) has rank \(r\), then \(\ker D \to \ker D(0)\) is onto if and only if \(I_{r+1}(D) = 0\). In this case the kernel and cokernel are free and commute with base change.

In particular, if a row \(Q\) of quadrics lifts \(d_1\) and all linear syzygies lift, every graded piece of \(P_A/(Q)\) is free over \(A\).
\end{lemma}

\begin{proof}
Elimination reduces \(D\) to an identity block of size \(r\) and a block vanishing at \(0\). The entries of the latter generate \(I_{r+1}(D)\), and a basis of \(\ker D(0)\) lifts exactly when this block is zero. For the last assertion, the columns of \(d_2\) generate all syzygies of \(d_1\). If these columns lift, every homogeneous syzygy lifts by taking polynomial combinations. Applying the criterion to \(Q\) in each degree shows that the corresponding graded piece of \(P_A/(Q)\) is free over \(A\).
\end{proof}

\begin{proof}[Proof of Theorem~\ref{thm:extension}]
Necessity follows from \(H^1(S,L) = 0\). Conversely, choose lifts as in the statement. In every degree \(n\), monomials giving a basis of \(H^0(Y,M^n)\) lift to an \(A\)-basis of \(H^0(Y_A,M_A^n)\), compatibly with base change between local Artin \(\mathbb{C}\)-algebras. Indeed, for a small extension \(A \twoheadrightarrow \bar{A}\) with kernel \(J\), the kernel of \(H^0(Y_A,M_A^n) \to H^0(Y_{\bar{A}},M_{\bar{A}}^n)\) is \(J \otimes_{\mathbb{C}} H^0(Y,M^n)\), so the assertion follows by induction on the length of \(A\).

The lifted basis embeds \(Y_A\) by properness, finiteness on the closed fiber and Nakayama's lemma. Let \(w\) be the coordinate corresponding to \(w_A\). Since each graded piece of the section ring is free over \(A\), the homogeneous ideal of \(Y_A\) commutes with reduction. We can therefore lift \(d_1\) to a row \(Q\) of quadrics in this ideal. Since \(w_A^3 = 0\), the quadrics in \(Q\) together with \(w^3\) generate the ideal by Nakayama's lemma in each degree.

Write \(P_{A,n}\) for the degree-\(n\) part of \(P_A\) and let \(Z_n\) be the kernel of
\[
 P_{A,n-2}^{b_1} \oplus P_{A,n-3} \to P_{A,n},\quad (v,h) \mapsto Qv+w^3h.
\]
Then \(Z_n\) is free over \(A\) and its formation commutes with reduction. On the central fiber, a relation satisfies \(w^3h \in I\), so \(h \in I\) since \(w\) is regular on \(P/I\). For \(n = 3,4\), this gives \(h = 0\) because \(I_0 = I_1 = 0\). Lift the columns of \(d_2\) to a basis of \(Z_3\) with upper block \(D\) and last row \(c\). Thus \(QD+w^3c = 0\).

By~\eqref{eq:extension-resolution}, the multiplication map \(P_{A,1} \otimes_A Z_3 \to Z_4\) is surjective on the central fiber, hence surjective by Nakayama's lemma. Since \(Z_4\) is free, the kernel of this map commutes with reduction. We can therefore lift the columns of \(d_3\) to elements of this kernel. They form a matrix \(E\) of linear forms satisfying \(DE = 0\) and \(cE = 0\).

Since \(\operatorname{ht} I \ge 3\), \(\Ext_P^2(P/I,P) = 0\). In degree \(-3\) the dual of~\eqref{eq:extension-resolution} thus gives an injection \(d_3^*\colon P_0^{b_2} \to P_1^{b_3}\) since \(P_{-1} = 0\). Right multiplication by \(E\) gives a map \(A^{b_2} \to P_{A,1}^{b_3}\) whose reduction is \(d_3^*\). It is therefore split injective, so \(cE = 0\) implies \(c = 0\).

Thus all linear syzygies lift and \(S_A = \Proj(P_A/(Q))\) is flat by Lemma~\ref{lem:extension-flat}. The relative Cartier divisor \(B_A = (w = 0)\) satisfies \(3B_A = Y_A\) with the prescribed polarization and section.

For any embedded extension,~\eqref{eq:extension-restriction} still induces isomorphisms in degrees one and two since \(H^0\) and \(H^1\) vanish for \(L^{-1},L^{-2}\) over successive small extensions. Thus the entries of \(Q\) form a basis of the quadrics vanishing on the embedded deformation of \(S\) and generate its ideal sheaf by Nakayama's lemma.
\end{proof}

Put \(N = \dim W-1\). Choose a basis \(x_0 = w,x_1,\ldots,x_N\) of \(W\) and extend a basis \(Q_i^0\) of \(K_0\) to a basis of \(P_2\) by adjoining quadrics \(C_j\). On the chart of \(\operatorname{Gr}(\dim K_0,P_2)\) parametrizing subspaces complementary to the span of the \(C_j\), write \(Q_i(a) = Q_i^0+\sum_j a_{ij}C_j\). Let \(M_3(a)\) have columns \(x_l Q_i(a)\) in the monomial basis of \(P_3\). For \(\rho = \rank M_3(0)\), define \((H,0)\) by
\begin{equation}\label{eq:chart}
 I_{\rho+1}(M_3(a)) = 0.
\end{equation}

\begin{proposition}\label{prop:chart}
Near \([S]\), the Hilbert scheme of \(\mathbb{P}(W^*)\) is analytically isomorphic to \((H,0)\). The quadrics \(Q_i(a)\) cut out its universal family, on which \(w = 0\) defines a smooth relative divisor.
\end{proposition}

\begin{proof}
By Lemma~\ref{lem:extension-flat}, condition~\eqref{eq:chart} implies that the linear syzygies lift and that the family is flat over every Artin quotient of \(\mathcal{O}_{H,0}\). The local criterion for flatness, openness and properness give flatness after shrinking \(H\). The divisor of \(w\) is relatively Cartier and smooth by the fiberwise criteria.

Conversely, let \(p\colon\mathcal{U} \to \mathcal{H}\) be the universal family over the Hilbert scheme of \(\mathbb{P}(W^*)\) near \([S]\). For \(j = 2,3\), the restriction maps \(P_j \otimes_{\mathbb{C}} \mathcal{O}_{\mathcal{H}} \to p_*\mathcal{O}_{\mathcal{U}}(j)\) are surjective and their targets are locally free by normal generation, the vanishing of \(H^1(S,L^j)\) and the theorem on cohomology and base change. The degree-two kernel determines \(a\). Its products with linear forms generate the degree-three kernel by Nakayama's lemma, giving~\eqref{eq:chart}. The quadrics generate the ideal sheaf since they do on the special fiber. Thus the constructions are inverse, including over nonreduced bases.
\end{proof}

\subsection{Sections on deformations of \texorpdfstring{\(3B\)}{3B} and their products}\label{sec:theta}

Let \(\pi\colon\mathcal{Y} \to (\Lambda,0)\) be a proper analytic family of locally trivial deformations of \((Y,M,w)\), with line bundle \(\mathcal{M}\) and section \(w_\Lambda\). We determine the locus in \(\Lambda\) over which a basis of \(W\) lifts. On this locus, evaluating products of the lifted sections on a finite flat divisor recovers the quadrics \(Q_i(a)\) (Proposition~\ref{prop:theta-products}).

For the universal family over \(H\), we take the coefficients of the ambient coordinates on the divisor as variables. The rank condition on the evaluation matrix together with~\eqref{eq:chart} gives equations for \(H\) in these variables (Proposition~\ref{prop:recover-H}).

For a base change \(E \to \Lambda\), write \(w_E\) for the pullback of \(w_\Lambda\).

Adapting Kempf's determinantal description of cohomology~\cite[Section~4, Theorem~1]{Kempf71}, we choose distinct \(p_i \in B\) with local parameters \(u_i,z\) on \(S\) such that \(B = (z = 0)\). Let \(Z\) be the divisor on \(Y\) cut out near each \(p_i\) by \(u_i = u_i(p_i)\). For sufficiently many points,
\begin{equation}\label{eq:theta-vanishing}
 H^1(Y,M(Z)) = 0,\quad H^0(Y,M^2(-Z)) = 0.
\end{equation}
Indeed, the filtration of \(\mathcal{O}_Y\) by powers of the ideal of \(B\) has graded pieces \(N_{B/S}^{-r}\), \(0 \le r \le 2\), and \(Z|_B = \sum_i p_i\). After tensoring by \(M(Z)\) or \(M^2(-Z)\), the required vanishings on the graded pieces follow from their degrees on \(B\). Lift the local equations of \(Z\) to obtain a finite flat relative divisor \(\mathcal{Z}\). The principal parts map
\[
D\colon \pi_*\mathcal{M}(\mathcal{Z}) \to \pi_*(\mathcal{M}(\mathcal{Z})|_{\mathcal{Z}})
\]
has locally free source and target whose formation commutes with base change by~\eqref{eq:theta-vanishing}, and \(\ker D(0) = W\).

\begin{proposition}\label{prop:theta-products}
Put \(r = \rank D(0)\) and define \(E \subset (\Lambda,0)\) by
\begin{equation}\label{eq:theta-minors}
 I_{r+1}(D) = 0.
\end{equation}
A pointed analytic map to \((\Lambda,0)\) factors through \(E\) if and only if the pulled-back triple extends to a deformation of \((S,B)\) with the prescribed identification on the central fiber.

Choose a basis of \(\ker(D|_E)\) lifting the fixed basis of \(W\) and beginning with \(w_E\). In this basis, consider the map that evaluates a quadric on the lifted sections and restricts the result to \(\mathcal{Z}_E\). Its kernel has a basis \(Q_i(a)\) for a holomorphic map \(a\colon(E,0) \to (H,0)\).
\end{proposition}

\begin{proof}
By Lemma~\ref{lem:extension-flat} and~\eqref{eq:theta-minors}, a basis of \(W\) lifts precisely over maps factoring through \(E\), and \(\ker(D|_E) = (\pi_E)_*\mathcal{M}_E\) is locally free and commutes with base change. Any analytic extension lifts such a basis since \(H^1(S,L) = 0\).

Put \(q = h^0(Y,M^2)\). For each Artin quotient \(A\) of \(\mathcal{O}_{E,0}\), the proof of Theorem~\ref{thm:extension} shows that products of the lifted sections span the free \(A\)-module \(H^0(Y_A,M_A^2)\) of rank \(q\). Evaluation on \(\mathcal{Z}_A\) is split injective by~\eqref{eq:theta-vanishing}. By the Krull intersection theorem, the minors of order \(q+1\) of the composite of multiplication and evaluation vanish on \(E\). By Lemma~\ref{lem:extension-flat} its kernel has a basis \(Q_i(a)\) in the chosen chart.

Over each Artin quotient these are the quadratic relations among the lifted sections. Hence \(a\) satisfies~\eqref{eq:chart} and the \(Q_i(a)\) vanish on \(\mathcal{Y}_E\) over that quotient by Theorem~\ref{thm:extension} and Proposition~\ref{prop:chart}. Both assertions hold over \(E\) by the Krull intersection theorem along the central fiber and properness.

Let \(\mathcal{S}_E\) be the pullback by \(a\) of the universal surface of Proposition~\ref{prop:chart}, and let \(B_E\) be its hyperplane section \(w = 0\). By properness and Nakayama's lemma, the chosen sections embed \(\mathcal{Y}_E\) in \(\mathcal{S}_E\) after shrinking \(E\). Since \(w_E^3 = 0\), the image lies in \(3B_E\). The image and \(3B_E\) coincide on the central fiber, so flatness of \(\mathcal{Y}_E\) and Nakayama's lemma give \(\mathcal{Y}_E = 3B_E\).
\end{proof}

On the universal surface \(\mathcal{S}_H\) of Proposition~\ref{prop:chart} put \(B_H = (w = 0)\). We recover \(H\) by writing equations in the coefficients of the ambient coordinates restricted to a finite flat divisor on \(3B_H\). At each \(p_i\) choose affine coordinates \((u_i,z,y_1,\ldots,y_{N-2})\) with \(z = w/x\) for a linear form \(x\) nonzero at \(p_i\) and \(u_i,z\) local parameters on \(S\). Let \(\mathcal{Z}_H\) be the divisor on \(3B_H\) cut out near each \(p_i\) by \(u_i = u_i(p_i)\). Its central fiber restricts to \(\sum_i p_i\) on \(B\), so the same filtration argument gives~\eqref{eq:theta-vanishing}.

Regard the coefficients \(y_{ijr}\) in
\[
 y_j = \sum_{r = 0}^2 y_{ijr}z^r \pmod{z^3},\quad 1 \le j \le N-2,
\]
as variables near their central values on \(\mathcal{Z}_H\). Substitute these expressions and \(u_i = u_i(p_i)\) into the quadratic monomials divided by \(x^2\). Their coefficients of \(1,z,z^2\) give three rows of an evaluation matrix at each \(p_i\). For \(q = h^0(Y,M^2)\), the vanishing of the minors of order \(q+1\) gives a basis \(Q_i(a)\) of the kernel by Lemma~\ref{lem:extension-flat}.

\begin{proposition}\label{prop:recover-H}
Near the central values of \(y = (y_{ijr})\), the map \(y \mapsto a\) identifies the analytic space defined by the minors of order \(q+1\) of the evaluation matrix and~\eqref{eq:chart} with \((H,0)\).
\end{proposition}

\begin{proof}
We construct the inverse of \(y \mapsto a\). At each \(p_i\), choose \(N-2\) of the quadrics \(Q_\alpha(a)\) whose differentials at \(a = 0\) are linearly independent at \(p_i\). By flatness and Nakayama's lemma they generate the ideal of the universal family near \(p_i\). Since \(u_i,z\) are local parameters on \(S\), the Jacobian matrix of these equations with respect to \(y_1,\ldots,y_{N-2}\) is invertible there. Solve for the \(y_j\) as functions of \(u_i,z,a\), set \(u_i = u_i(p_i)\) and reduce modulo \(z^3\). The resulting coefficients \(y_{ijr}\) depend holomorphically on \(a\). By Proposition~\ref{prop:theta-products}, evaluation at these coefficients recovers the full space of quadratic relations and hence \(a\).

Conversely, let \(R\) be the local ring of the space defined by the minors and~\eqref{eq:chart} at the central values of \(y\). The polynomials \(\sum_{r = 0}^2 y_{ijr}z^r\) satisfy the recovered quadrics in \(R[z]/(z^3)\). The implicit function theorem determines their constant terms uniquely near \(p_i\). Comparing the coefficients of \(z\) and then of \(z^2\) gives two successive linear systems with the same invertible Jacobian matrix. Thus the construction recovers the original coefficients over \(R\).
\end{proof}

\subsection{The base of a semi-universal deformation and its discriminant}\label{sec:slice}

By Proposition~\ref{prop:lift}, every deformation of \((V,0)\) over a local Artin \(\mathbb{C}\)-algebra lifts to a deformation of the pair \((S,B)\). To obtain a semi-universal deformation of \((V,0)\), we cut out a subspace of \(H\) transverse to the kernel of the local Kodaira--Spencer map (Theorem~\ref{thm:slice}). We identify the discriminant with the image of the relative singular locus and determine the smoothing components and smoothing arcs (Corollary~\ref{cor:smoothing}).

Let \(I' \subset P' = \mathcal{O}_{\mathbb{P}(W^*),0}\) be the local ideal of \(S\) and \(R = P'/I'\). The Kodaira--Spencer map \(\kappa\colon T_0H \to T^1_{V,0}\) takes values in the cokernel of \(\Der_{\mathbb{C}}(P',R) \to \Hom_R(I'/I'^2,R)\). For \(\dot{a} \in T_0H\), write the first-order variation of the multiplication map \(\mu\colon\Sym^2 W \to H^0(Y,M^2)\) as \(\mu+\epsilon\dot{\mu}\), where \(\epsilon^2 = 0\). If \(Q+\epsilon q\) is a relation lifting \(Q \in K_0\), then \(\mu(q) = -\dot{\mu}(Q)\). Under~\eqref{eq:extension-restriction}, \(\dot{\mu}(Q) \in H^0(Y,M^2)\) corresponds to \(-q|_S \in H^0(S,L^2)\). Since \(0 \notin B\), we may divide by \(w^2\) near \(0\). Thus
\begin{equation}\label{eq:ks}
 \kappa(\dot{a}) = \left[\frac{Q}{w^2} \mapsto \frac{\dot{\mu}(Q)}{w^2}\right],
 \quad \frac{Q_i^0}{w^2} \mapsto -\sum_j \dot{a}_{ij}\frac{C_j}{w^2}.
\end{equation}
The lifted syzygies give the conormal relations. Changes of basis in \(H^0(Y,M^2)\) contribute zero on \(K_0\), and infinitesimal changes in \(W\) induce ambient derivations. Restriction from \(H\) to local deformations is formally smooth by Proposition~\ref{prop:lift}. Indeed, since \(H^1(S,L) = 0\), the prescribed basis lifts to the deformation of the pair with the section defining the lifted divisor as its first member. Thus the embedded deformation lifts and \(\kappa\) is onto.

Put \(c = \dim\ker\kappa\) and choose linear forms \(\ell_1,\ldots,\ell_c\) in \(a_{ij}\) restricting to a basis of \((\ker\kappa)^*\). Define \((T,0)\) by
\begin{equation}\label{eq:slice}
 I_{\rho+1}(M_3(a)) = 0,\quad \ell_1(a) = \cdots = \ell_c(a) = 0.
\end{equation}

\begin{theorem}\label{thm:slice}
The quadrics \(Q_i(a)\) over \((T,0)\) give a semi-universal deformation of \((V,0)\) at \(0 \in S\), and \((H,0) \simeq (T,0) \times (\mathbb{C}^c,0)\) analytically.
\end{theorem}

\begin{proof}
By Grauert~\cite{Grauert}, \((V,0)\) admits a semi-universal deformation. Let \((U,0)\) be its base. The local deformation over \(H\) is formally versal by the lifting property, hence versal by Flenner~\cite[Satz~5.2]{Flenner81}. By Greuel~\cite[Proposition~1.17 in the preprint]{Greuel2020}, we may identify \((H,0)\) with \((U,0) \times (\mathbb{C}^c,0)\) so that the local family over \(H\) is the pullback of the semi-universal family over \(U\) by the first projection. The tangent space to the second factor is \(\ker\kappa\). Thus the Jacobian matrix of the \(\ell_i\) with respect to the coordinates on the second factor is invertible at the origin. Applying the implicit function theorem in an ambient smooth product shows that the first projection identifies \((T,0)\) with \((U,0)\).
\end{proof}

Let \(\mathcal{S}_T \to T\) denote the restriction of \(\mathcal{S}_H \to H\) to \(T\) and let \(\Sigma \subset \mathcal{S}_T\) be defined by \(\operatorname{Fitt}_2\Omega^1_{\mathcal{S}_T/T}\). The central fiber of \(\Sigma \to T\) is supported at \(0\), so after shrinking \(T\) the projection \(p\colon\Sigma \to T\) is finite by properness. Put \(\mathfrak{D} = V(\operatorname{ann}p_*\mathcal{O}_\Sigma)\).

\begin{corollary}\label{cor:smoothing}
The smoothing components are the irreducible analytic branches of \((T_{\mathrm{red}},0)\) not contained in \(\mathfrak{D}\). An analytic arc \(\gamma\colon(\Delta,0) \to (T,0)\) induces a smoothing of \((V,0)\) if and only if its image is not contained in \(\mathfrak{D}\).
\end{corollary}

\begin{proof}
Properness confines \(\Sigma\) to any prescribed neighborhood of \(0 \in S\) after shrinking \(T\). Its image \(\mathfrak{D}\) is therefore the local discriminant. This proves both assertions and, with Theorem~\ref{thm:slice}, Theorem~\ref{main:pair}.
\end{proof}

By the Euler identities, on each affine chart the relative Jacobian rank condition can be read from the homogeneous Jacobian matrix of the \(Q_i(a)\) with respect to the projective coordinates. Thus adjoining its minors of order \(N-2\) to the quadrics gives equations for \(\Sigma\). Saturating the resulting ideal by the irrelevant ideal and eliminating the projective coordinates gives \(\ker(\mathcal{O}_T \to p_*\mathcal{O}_\Sigma) = \operatorname{ann}p_*\mathcal{O}_\Sigma\).

For each irreducible component through the origin of the reduced algebraic set defined by~\eqref{eq:slice}, the points over the origin on its normalization correspond to its analytic branches, since normalization is finite and commutes with analytification. The product decomposition in Theorem~\ref{thm:slice} identifies these branches with those obtained by the same computation on \(H\).

\section{Pluricanonical specialization on a smoothing component}\label{sec:component-invariants}

Let \(C\) be a smoothing component of a normal complex surface singularity \((V,0)\), and put \(d_C = \dim C\). Fix a closed Milnor ball and shrink \(C\) so that the fibers meet the boundary of the ball transversely. Since \(C\) is irreducible, \(C \setminus \mathfrak{D}\) is connected. The Milnor fibers over this set form a differentiable fiber bundle and hence are diffeomorphic~\cite[Section~4.2, p.~93]{Catanese08}. Write \(F_C\) for one such fiber and \(\mu_C = b_2(F_C)\).

\subsection{Specialization lengths and the Milnor number}

We compute the specialization lengths by comparing Euler characteristics on the fibers of a projective extension of the smoothing (Theorem~\ref{thm:component-lengths}).

By Theorem~\ref{main:pair}, every smoothing of \((V,0)\) is induced, up to an isomorphism restricting to the identity on \(V\), by an arc whose image lies in a smoothing component and is not contained in \(\mathfrak{D}\). By analytic curve selection, each smoothing component contains such an arc. Fix one such arc \(\gamma\colon(\Delta,0) \to (C,0)\) and let \(\pi\colon(\mathcal{V},0) \to (\Delta,0)\) be the induced smoothing. Choose a coordinate \(s\) on \(\Delta\) and put \(A = \mathcal{O}_{\mathcal{V},0}\) and \(R = A/(s)\).

\begin{definition*}
For \(m \ge 1\), let \(\rho_m\) be the \emph{specialization map} obtained by restriction to the punctured central fiber and adjunction using \(ds\). Following Park and Shin~\cite[Section~8.1, (8.1)]{ParkShinSpecialization}, we define the \emph{specialization length} \(\delta_m(\pi)\) to be the length of its cokernel. Thus
\begin{equation}\label{eq:component-length-definition}
 \rho_m\colon\omega_A^{[m]} \to \omega_R^{[m]}, \quad
 \delta_m(\pi) = \operatorname{length}_R\operatorname{coker}\rho_m.
\end{equation}
The cokernel is supported at \(0\), so its length is finite.
\end{definition*}

Let \(S\) be the fixed projective compactification of \((V,0)\). Write \(\chi_m = \chi(S,\omega_S^{[m]})\) for \(m \ge 0\), with \(\omega_S^{[0]} = \mathcal{O}_S\), and \(e(S)\) for the topological Euler characteristic of \(S\). Using Looijenga's Riemann--Roch argument~\cite[Theorem~3.3]{Looijenga86}, we extend the calculation of Park and Shin~\cite[proof of Theorem~8.3, (8.6)]{ParkShinSpecialization} from rational surface singularities to smoothable normal surface singularities.

\begin{theorem}\label{thm:component-lengths}
For every \(m \ge 1\), the length \(\delta_m(\pi)\) depends only on \(C\). Denoting it by \(\delta_m(C)\), we have
\begin{align}
 \delta_m(C)&= \chi_m-\chi_0-\binom{m}{2}(12\chi_0-e(S)-\mu_C),
       \label{eq:component-all-lengths}\\
 \mu_C&= \delta_2(C)+13\chi_0-\chi_2-e(S). \label{eq:component-milnor}
\end{align}
\end{theorem}

\begin{proof}
Pull back \(\mathcal{S}_T \to T\) along \(\gamma\) to obtain a projective extension \(\mathcal{S} \to \Delta\) of \(\pi\). Since \(s\) is regular and \(S\) is Cohen--Macaulay, \(\mathcal{S}\) is Cohen--Macaulay and, being smooth off \(0\), normal. Put \(\mathcal{F}_m = \omega_{\mathcal{S}/\Delta}^{[m]}\). Since \(\mathcal{F}_m\) is reflexive, it is torsion-free and has depth at least two at \(0\). Thus it is flat over \(\Delta\) and \(\mathcal{F}_m/s\mathcal{F}_m\) has positive depth at \(0\). The restriction map \(\mathcal{F}_m/s\mathcal{F}_m \to \omega_S^{[m]}\) is an isomorphism on \(S\setminus\{0\}\), so we have an exact sequence
\begin{equation}\label{eq:local-defect}
 0 \to \mathcal{F}_m/s\mathcal{F}_m \to \omega_S^{[m]} \to \coker\rho_m \to 0.
\end{equation}
Here the cokernel is viewed as a sheaf supported at \(0\). By~\eqref{eq:component-length-definition}, constancy of the Euler characteristics of \(\mathcal{F}_m\) and \(\mathcal{O}_{\mathcal{S}}\) on the fibers of \(\mathcal{S} \to \Delta\), and Riemann--Roch on a smooth fiber \(S_s\),
\[
 \delta_m(\pi) = \chi_m-\chi(S_s,\omega_{S_s}^{\otimes m})
 = \chi_m-\chi_0-\binom{m}{2} K_{S_s}^2.
\]
Since the interior of \(F_C\) is Stein, each component meets the connected link \(\partial F_C\). Thus \(F_C\) is connected. By Andreotti and Frankel~\cite[Section~2]{AndreottiFrankel59} and Greuel and Steenbrink~\cite[Theorem~2]{GreuelSteenbrink}, \(b_i(F_C) = 0\) for \(i > 2\) and \(b_1(F_C) = 0\), respectively. Local triviality outside the Milnor ball and contractibility of the central fiber inside it~\cite[Theorem~2.10]{MilnorSingular} give \(e(S_s) = e(S)+\mu_C\). Hence \(K_{S_s}^2 = 12\chi_0-e(S)-\mu_C\) by Noether's formula, proving~\eqref{eq:component-all-lengths} and~\eqref{eq:component-milnor}.
\end{proof}

We separate the contribution of the smoothing component from the local Riemann--Roch correction. In~\eqref{eq:local-defect} write \(\mathcal{J}_m = \mathcal{F}_m/s\mathcal{F}_m \subseteq \omega_S^{[m]}\). Its stalk \(\mathcal{J}_{m,0}\) is \(\im\rho_m\). The preceding calculation gives
\begin{equation}\label{eq:chi}
 \chi(S,\mathcal{J}_m) = \chi_0+\binom{m}{2}K_{S_s}^2,\quad
 \delta_m(C) = \chi_m-\chi(S,\mathcal{J}_m).
\end{equation}

Let \(f_0\colon X \to S\) be the minimal resolution, \(E\) its reduced exceptional divisor and \(p_g = \length R^1 f_{0*}\mathcal{O}_X\). We use Mumford's numerical pullback for Weil divisors~\cite{Mumford61}. For a singular point \(0\), we have
\begin{equation}\label{eq:constants}
\begin{aligned}
 P_0 &= f_{0,\mathrm{num}}^*K_S,\quad Z = K_X-P_0,\quad K_S^2 = P_0^2,\quad \sigma = -Z^2,\\
 H_C &= K_{S_s}^2-K_X^2 = 12p_g+e(E)-1-\mu_C,\\
 \lambda_C &= K_S^2-K_{S_s}^2 = \sigma-H_C.
\end{aligned}
\end{equation}
Indeed, \(e(X) = e(S)+e(E)-1\), \(\chi(X,\mathcal{O}_X) = \chi_0-p_g\) and \(K_X^2 = K_S^2+Z^2\). Subtracting Noether's formulas for \(X\) and \(S_s\) gives the assertion. Each further point blowup over \(0\) increases both \(-Z^2\) and \(K_{S_s}^2-K_X^2\) by one. Thus \(K_{S_s}^2-K_X^2\) is smallest on the minimal resolution. If \(0\) is smooth, \(H_C = \sigma = \lambda_C = 0\).

Define \(c_m(V) = \chi_m-\chi_0-\binom{m}{2}K_S^2\). By~\eqref{eq:chi},
\begin{equation}\label{eq:both}
 \delta_m(C) = \binom{m}{2}\lambda_C+c_m(V).
\end{equation}
For rational surface singularities of canonical index greater than one, formula~\eqref{eq:both} agrees in positive degrees with~\cite[Corollary~8.4, (8.7)]{ParkShinSpecialization}. By Lemma~\ref{lem:c}, the local correction \(c_m(V)\) is bounded independently of \(m\). Dividing~\eqref{eq:both} by \(\binom{m}{2}\) and letting \(m\) tend to infinity gives \(\lim_{m \to \infty}\delta_m(C)/\binom{m}{2} = K_S^2-K_{S_s}^2 = \lambda_C\). If \(mK_V\) is Cartier, \(mK_S\) is Cartier everywhere. Leray and the projection formula give
\[
\begin{aligned}
 \chi(X,\mathcal{O}_X(mP_0)) &= \chi_m-p_g,\\
 \chi(X,\mathcal{O}_X) &= \chi_0-p_g.
\end{aligned}
\]
The two copies of \(p_g\) cancel. Riemann--Roch on \(X\) and \(P_0\cdot Z = 0\) give \(c_m(V) = 0\).

\subsection{Specialization lengths and dimensions of smoothing components}\label{sec:dimensions}

We compare the specialization lengths on two smoothing components using both their Milnor numbers and their dimensions, as in~\eqref{eq:component-length-comparison}. For rational surface singularities with canonical divisor of Cartier index greater than one, this comparison is due to Park and Shin~\cite[Corollary~9.1 and (9.2)]{ParkShinSpecialization}.

For any two smoothing components \(C,C'\) and every \(m \ge 1\), we have
\begin{equation}\label{eq:component-length-comparison}
 \delta_m(C)-\delta_m(C') = \binom{m}{2}(\mu_C-\mu_{C'}) = \binom{m}{2}\frac{d_C-d_{C'}}{2}.
\end{equation}
Subtracting~\eqref{eq:component-all-lengths} for \(C\) and \(C'\) gives the first equality. The second equality is immediate if \(C = C'\). If \(C \ne C'\), then \(V\) is singular at \(0\), since otherwise \(T^1_{V,0} = 0\) and the semi-universal base is a point. Fix a minimal good resolution of \((V,0)\). For a smoothing induced by an arc on \(C\), the formulas of Greuel and Looijenga~\cite[(2.6)]{GreuelLooijenga} and Wahl~\cite[Theorem~3.13]{Wahl81} express \(1+\mu_C\) and \(d_C\) in terms of resolution invariants and the length of the cokernel of anticanonical specialization. This length occurs with coefficients one and two, respectively (see~\cite[Definition~2.30 and Theorems~2.31--2.32 in the preprint]{Greuel2020}). All remaining terms depend only on the resolution. Hence \(2\mu_C-d_C = 2\mu_{C'}-d_{C'}\).

Thus for each \(m \ge 2\) the minimum of \(\delta_m(C)\) is attained precisely on the components of smallest dimension. These components have the same lengths in every degree, since \(\delta_1(C) = 0\) by adjunction. In Section~\ref{sec:strong-qg} we use this comparison to identify the components inducing strongly \(\mathbb{Q}\)-Gorenstein smoothings when such smoothings exist.

\section{Pluricanonical specialization along a smoothing arc}\label{sec:modules}

Let \(\gamma\colon(\Delta,0) \to (C,0)\) be a smoothing arc and let \(\pi\) be the induced smoothing. The colength of \(\im\rho_m\) depends only on \(C\) by Theorem~\ref{thm:component-lengths}. We recover \(\im\rho_m \subseteq \omega_R^{[m]}\) from the local defining equations of \(\mathcal{V}\) modulo \(s^N\), where \(s\) is a coordinate on \(\Delta\) and \(N = h(\pi)(m-1)+1\) (Theorem~\ref{thm:kernel}). We define \(h(\pi)\) in~\eqref{eq:jac-order}.

\subsection{Linear equations from the minors of the relative Jacobian matrix}

We express pluricanonical forms on the complement of \(0\) in the infinitesimal neighborhood of \(V\) defined by \(s^N = 0\) in \(\mathcal{V}\) as solutions of linear equations over \(A/(s^N)\) (Proposition~\ref{prop:jac-kernel}).

With \(s\) a coordinate on \(\Delta\), let \(F = (F_1,\ldots,F_l)^{\mathsf{T}}\) be the column obtained by dehomogenizing the quadrics \(Q_i(\gamma(s))\) of Proposition~\ref{prop:chart} on \(w \ne 0\) in affine coordinates centered at \(0 \in S\). Put
\[
 P = \mathbb{C}\{s,x_1,\ldots,x_n\}, \quad I = (F_1,\ldots,F_l), \quad A = P/I, \quad R = A/(s).
\]
Write \(\mathfrak{m}\) for the maximal ideal of \(A\). Let \(D_xF = (\partial F_i/\partial x_j)_{i,j}\) be the relative Jacobian matrix and put \(c = n-2\). The relative analytic conormal map \(I/I^2 \to A^n\) sends the class of \(F_i\) to the \(i\)-th row of \(D_xF\) and has cokernel \(\Omega^1_{A/\mathbb{C}\{s\}}\). Thus \(J = \operatorname{Fitt}_2\Omega^1_{A/\mathbb{C}\{s\}}\) is generated by the \(c\)-minors of \(D_xF\). By smoothness away from \(0\) and the analytic Nullstellensatz, \(J\) is either the unit ideal or \(\mathfrak{m}\)-primary, so it contains a positive power of \(s\). We may therefore define
\begin{equation}\label{eq:jac-order}
 h = h(\pi) = \min\{i \ge 1 \mid s^i \in J\}.
\end{equation}
One can test \(s^i \in J\) modulo \(s^{i+1}\), since \(1-su\) is a unit for \(u \in A\). Thus \(h\) is determined by the coefficients of \(F\) modulo \(s^{h+1}\).

For \(m,N \ge 1\) put \(A_N = A/(s^N)\) and \(M_m = \omega_A^{[m]}\). Let \(v_i\) be the columns of \(\bigwedge^c D_xF\), whose rows are indexed by \(c\)-element subsets of the equations. Let \(u\) be a vector over \(A_N\) indexed by ordered \(m\)-tuples of these rows. For each \(b = v_i^{\otimes m}\) and each pair \(p,q\) of such tuples, impose the equation
\begin{equation}\label{eq:linear}
 b_p u_q-b_q u_p = 0.
\end{equation}
Put \(P_m = (\bigwedge^c(I/I^2))^{\otimes m}\) and \(M_{m,N} = \Hom_{A_N}(P_m\otimes_A A_N,A_N)\).

\begin{proposition}\label{prop:jac-kernel}
Let \(U = \Spec A\setminus\{\mathfrak{m}\}\), \(U_N = U\cap\Spec A_N\). Fixing \(ds\) and \(dx_1\wedge\cdots\wedge dx_n\) gives
\[
 M_m = \Hom_A(P_m,A),\quad M_{m,N} = H^0(U_N,\widetilde{M}_m|_{U_N}),\quad M_{m,1} = \omega_R^{[m]}.
\]
Evaluate each element of \(M_{m,N}\) on tensor products of \(m\) wedges of \(c\) equation classes in \(I/I^2\). The resulting coordinate vectors identify \(M_{m,N}\) with the solution module of~\eqref{eq:linear}. The restriction map \(M_{m,N} \to M_{m,1}\) reduces each coordinate modulo \(s\).
\end{proposition}

\begin{proof}
On \(U\) the relative conormal sequence splits locally. The determinant isomorphism and the chosen volume forms identify \(\widetilde{M}_m\) with the dual of \(\widetilde{P}_m\). Since \(I\cap s^N P = s^N I\), the conormal module commutes with reduction modulo \(s^N\). The displayed identifications follow by extension across the closed point. Indeed, \(A\) and \(A_N\) are Cohen--Macaulay of dimensions three and two, respectively, and a free presentation shows that dual modules over either ring have depth at least two.

On a principal open subset of \(U_N\) where a fixed entry of \(v_i\) is invertible, evaluation identifies the dual of the conormal determinant with the line generated by \(v_i\). Thus every \(v_j^{\otimes m}\) is a multiple of \(v_i^{\otimes m}\). Since \(v_i^{\otimes m}\) has a unit coordinate, the solutions of~\eqref{eq:linear} on this open set are precisely the multiples of \(v_i^{\otimes m}\). These open sets cover \(U_N\). Taking global sections and using \(H^0(U_N,\mathcal{O}_{U_N}) = A_N\) gives the assertion. Restriction to \(U_1\) reduces the coordinates modulo \(s\).
\end{proof}

\subsection{Restriction to an infinitesimal neighborhood of the central fiber}

We bound the power of \(s\) needed to recover \(\im\rho_m\) by finding an ideal that annihilates \(H^2_{\mathfrak{m}}(M_m)\) (Lemma~\ref{lem:jac-annihilation} and Theorem~\ref{thm:kernel}).

\begin{lemma}\label{lem:jac-annihilation}
For every \(m \ge 1\) one has \(J^{m-1}H^2_{\mathfrak{m}}(M_m) = 0\).
\end{lemma}

\begin{proof}
Each \(c\)-minor of \(D_xF\) is \(\sigma(p)\), where \(p \in P_1\) is a wedge of equation classes and \(\sigma \in M_1\) is a coordinate of the \(c\)-th exterior power of the conormal map. Consider a product \(\prod_{i = 1}^{m-1}\sigma_i(p_i)\) of such minors. Evaluation at \(p_1,\ldots,p_{m-1}\) in the first \(m-1\) tensor factors gives a map \(M_m \to M_1\). Compose with the homomorphism \(M_1 \to M_m\) given by \(\tau \mapsto \sigma_1\otimes\cdots\otimes\sigma_{m-1}\otimes\tau\). On \(U\) the composite is multiplication by the given product since \(P_1\) is locally free of rank one there. This holds on \(\Spec A\) since \(M_m\) is torsion-free.

As \(M_1 = \omega_A\) is maximal Cohen--Macaulay of dimension three, \(H^2_{\mathfrak{m}}(M_1) = 0\). Thus each product annihilates \(H^2_{\mathfrak{m}}(M_m)\), and these products generate \(J^{m-1}\).
\end{proof}

\begin{theorem}\label{thm:kernel}
For \(m \ge 1\) and \(N \ge h(m-1)+1\), the solutions of~\eqref{eq:linear} reduce modulo \(s\) precisely to the image of \(\rho_m\), that is,
\begin{equation}\label{eq:finite-specialization}
 \im\rho_m = \im(M_{m,N} \to M_{m,1}) \subseteq \omega_R^{[m]}.
\end{equation}
\end{theorem}

\begin{proof}[Proof of Theorem~\ref{thm:kernel}]
Set \(Q = H^2_{\mathfrak{m}}(M_m) = H^1(U,\widetilde{M}_m)\). The cohomology sequence on \(U\) for multiplication by \(s^N\) and Proposition~\ref{prop:jac-kernel} give
\[
 0 \to M_m/s^N M_m \to M_{m,N} \to Q[s^N] \to 0.
\]
Here \(Q[s^N] = \ker(s^N\colon Q \to Q)\). For \(N = 1\), the sequence identifies \(Q[s]\) with \(\coker\rho_m\)~\cite[Lemma~8.1]{ParkShinSpecialization}. Compare multiplication by \(s^N\) with multiplication by \(s\) using multiplication by \(s^{N-1}\) on the source and the identity on the target. By naturality of the connecting homomorphism, reduction \(M_{m,N} \to M_{m,1}\) induces multiplication by \(s^{N-1}\) from \(Q[s^N]\) to \(Q[s]\).

Since \(s^h \in J\) and \(N-1 \ge h(m-1)\), we have \(s^{N-1} \in J^{m-1}\), so this last map is zero by Lemma~\ref{lem:jac-annihilation}. By exactness for \(N = 1\), the image of \(M_{m,N} \to M_{m,1}\) lies in \(\im\rho_m\). The reverse inclusion holds since \(\rho_m\) factors through \(M_{m,N}\). This proves~\eqref{eq:finite-specialization}.
\end{proof}

For \(r \ge h(\pi)(m-1)\), put \(\Delta_r = \Spec(\mathbb{C}[s]/(s^{r+1}))\). The restriction of \(\gamma\) to \(\Delta_r\) determines the equations \(F_i\) modulo \(s^{r+1}\) and hence the coefficients of~\eqref{eq:linear} over \(A_{r+1}\). By Theorem~\ref{thm:kernel} with \(N = r+1\), the reductions of the solutions modulo \(s\) give \(\im\rho_m\).

By the case \(N = 1\) of the proof of Theorem~\ref{thm:kernel} and Lemma~\ref{lem:jac-annihilation}, \(J^{m-1}\) annihilates \(\coker\rho_m\). Hence \((JR)^{m-1}\omega_R^{[m]} \subseteq \im\rho_m\).

Let \(p\colon\Sigma \to T\) be the restriction of the projective family to its relative singular locus, as in Section~\ref{sec:slice}. On the chart \(w \ne 0\), the relative Jacobian matrix of the dehomogenized quadrics specializes along \(\gamma\) to \(D_xF\). The \(c\)-minors of \(D_xF\) therefore define the pullback of \(\Sigma\) near \(0\), with ideal \(J\). Thus the discriminant ideal \(\mathfrak{d} = \ker(\mathcal{O}_T \to p_*\mathcal{O}_\Sigma)\) satisfies \((\gamma^*\mathfrak{d})A \subseteq J\), giving \(h \le \operatorname{ord}_s(\gamma^*\mathfrak{d})\) when \(0 \in V\) is singular.

\subsection{Specialization ideals}

When \(mK_V\) is Cartier, we compute generators of the ideal corresponding to \(\im\rho_m\) by solving~\eqref{eq:linear} and reducing the solutions modulo \(s\) (Theorem~\ref{thm:kernel}).

\begin{definition*}
Suppose \(K_V\) has finite Cartier index \(q\). Choose a generator \(e_q\) of \(\omega_R^{[q]}\). For each positive multiple \(m\) of \(q\), define the \emph{specialization ideal} \(I_m = I_m(\pi) \subseteq R\) by
\begin{equation}\label{eq:ideal-degrees}
 \mathcal{J}_{m,0} = \im\rho_m = I_m e_m,\quad e_m = e_q^{m/q}.
\end{equation}
Replacing \(e_q\) by another generator multiplies \(e_m\) by a unit of \(R\), so \(I_m\) is independent of the choice of \(e_q\). Its colength is \(\ell_m = \length_R(R/I_m) = \delta_m(C)\).
\end{definition*}

Suppose \(K_V\) has finite Cartier index \(q\) dividing \(m\), and put \(N = h(m-1)+1\). Reduce the coefficients of \(F\) modulo \(s^N\) and solve~\eqref{eq:linear} over \(\mathbb{C}[s,x_1,\ldots,x_n]/(F_1,\ldots,F_l,s^N)\). Localization at the origin and flat extension to the analytic local ring give the solution module over \(A_N\), so the reductions of its generators modulo \(s\) generate \(\im\rho_m\).

Compute the kernel \(M_{m,1}\) of~\eqref{eq:linear} separately over \(R\). By Proposition~\ref{prop:jac-kernel} and \(q \mid m\), this module is free of rank one. Choose a basis \(e\) and an index \(r\) with \(e_r \ne 0\). Each reduced generator \(u\) obtained above lies in \(Re\), so \(u_r/e_r \in R\) even if \(e_r\) is a nonunit. These quotients generate \(I_m\) by~\eqref{eq:ideal-degrees}.

For arbitrary \(m \ge 1\), Theorem~\ref{thm:kernel} computes \(\delta_m(\pi)\) as the length of \(M_{m,1}/\im(M_{m,N} \to M_{m,1})\) for \(N \ge h(m-1)+1\), whether or not \(mK_V\) is Cartier. In particular, \(N = h+1\) suffices to compute \(\delta_2(\pi)\) and hence \(\mu_C\) by~\eqref{eq:component-milnor}.

If \(K_V\) has known Cartier index \(q > 1\), then \(N = h(\pi)(q-1)+1\) suffices to test whether \(\pi\) is strongly \(\mathbb{Q}\)-Gorenstein. Indeed, this value of \(N\) determines \(\delta_j(\pi)\) for \(2 \le j \le q\), and their simultaneous vanishing is equivalent to the strong condition by~\cite[Proposition~8.5]{ParkShinSpecialization}. For \(q = 1\) every smoothing is Gorenstein. We give a criterion without assuming finite index in Section~\ref{sec:strong-qg}.

\section{Multiplicities, \texorpdfstring{\(\mathbb{Q}\)}{Q}-Cartierness and finite generation}\label{sec:fg}

We express \(D_m(\pi)\) and \(\varepsilon(\im\rho_m)\) as intersection numbers and compare them to prove Theorem~\ref{main:comparison}. The graph of the relative \(m\)-canonical system relates the vanishing of \(D_m(\pi)\) to finite generation (Theorem~\ref{main:fg}). For Theorem~\ref{main:zero}\textup{(i)}, we deduce from \(\lambda_C = 0\) that \(K_V\) has finite index \(q\). We then lift a generator of \(\omega_{V,0}^{[q]}\) to the total space. For \textup{(ii)}, we compare the central fiber of the index-one cover of the total space with the index-one cover of \(V\). When \(r\) is the canonical index, we show that none of the conditions \(\delta_j(C) = 0\) in Corollary~\ref{cor:strong-qg}\textup{(iii)} can be omitted. We apply this result to compare the Viehweg and Wahl conditions.

Let \(\pi\colon(\mathcal{V},0) \to (\Delta,0)\) be a smoothing of a normal surface singularity \((V,0)\), and fix a coordinate \(s\) on \(\Delta\). When the Cartier index of \(K_V\) is finite, denote it by \(q\). Put \(A = \mathcal{O}_{\mathcal{V},0}\), \(R = A/(s)\), \(M_i = \omega_A^{[i]}\) for \(i \ge 0\), and \(\mathcal{R}(\pi) = \bigoplus_{i \ge 0} M_i\). Write \(\mathfrak{m}_A\) and \(\mathfrak{m}_R\) for the maximal ideals of \(A\) and \(R\), respectively. We use \(ds\) to identify relative and absolute pluricanonical forms.

\subsection{Specialization in arbitrary degrees}\label{sec:epsilon-degrees}

Fix a smoothing arc \(\gamma\) inducing \(\pi\) and a smoothing component \(C\) containing its image. Pulling back the projective family of Theorem~\ref{main:pair} along \(\gamma\) gives a projective extension \(p\colon\mathcal{S} \to \Delta\) with a relatively very ample divisor \(\mathcal{B}\) extending \(B\). Write \(S\) for the central fiber and \(S_s\) for the smooth fibers, \(s \ne 0\). After shrinking \(\Delta\), the morphism \(p\) is smooth on \(U = \mathcal{S}\setminus\{0\}\). Put \(\mathcal{F}_m = \omega_{\mathcal{S}/\Delta}^{[m]}\) for \(m \ge 1\).

By~\eqref{eq:local-defect}, restriction identifies \(M_m/sM_m\) with \(\mathcal{J}_{m,0} \subseteq \omega_R^{[m]}\). Choose a rational generator of \(\omega_R\) to view these images as compatible fractional ideals. All products below are ordinary products, so \(\mathcal{J}_{m,0}^j \subseteq \mathcal{J}_{jm,0} \subseteq \omega_R^{[jm]}\). Define
\begin{equation}\label{eq:epsilon}
 \varepsilon(\mathcal{J}_{m,0}) = \lim_{j \to \infty}
 \frac{2}{j^2}\length_R(\omega_R^{[jm]}/\mathcal{J}_{m,0}^j).
\end{equation}
Proposition~\ref{prop:graph} below gives an intersection formula for this limit. Clearing denominators realizes \(\mathcal{J}_{m,0}\) as an ideal of \(R\). Since \(R\) is a normal surface ring and \(\mathcal{J}_{m,0}\) is invertible off the closed point, saturation of its ordinary powers at that point agrees with taking the double dual. The resulting quotient is the one in~\eqref{eq:epsilon}. This is the epsilon multiplicity in the sense of Ulrich and Validashti~\cite{UV}, also described for fractional ideals by Fulger~\cite[Definition~1.30 and Remarks 1.31, 1.33]{Fulger}. For the existence of the limit for a fixed ideal in the present excellent local ring, see~\cite[Corollary 6.3]{Cutkosky13}. When \(mK_V\) is Cartier, choosing a local generator gives \(\varepsilon(\mathcal{J}_{m,0}) = e(I_m)\), where we assign multiplicity zero to the unit ideal.

Suppose for the moment that \(q\) is finite. For each positive multiple \(m\) of \(q\), let \(I_m = I_m(\pi)\) be as in~\eqref{eq:ideal-degrees}. Equation~\eqref{eq:both} gives
\begin{equation}\label{eq:component-rational-colength}
 \ell_m = \length_R(R/I_m) = \binom{m}{2}(K_S^2-K_{S_s}^2) = \binom{m}{2}\lambda_C.
\end{equation}
In particular, \(\lambda_C \ge 0\). If \(q = 1\), the central fiber and hence the total space are Gorenstein, all \(I_m = R\) and \(\lambda_C = 0\).

To see why the normalized multiplicities converge to \(\lambda_C\), put \(\mathfrak{a}_0 = R\) and \(\mathfrak{a}_k = I_{qk}\) for \(k \ge 1\). The compatibility of specialization with products gives \(\mathfrak{a}_i\mathfrak{a}_j \subseteq \mathfrak{a}_{i+j}\). If \(\lambda_C = 0\), then \(\mathfrak{a}_k = R\) for every \(k\) and the assertion is immediate. Suppose that \(\lambda_C > 0\). Then \(q \ge 2\) and each \(\mathfrak{a}_k\) with \(k \ge 1\) has finite positive colength, so these ideals form a graded family of \(\mathfrak{m}_R\)-primary ideals.

Since \(R\) is an excellent normal two-dimensional complex analytic local domain, it is analytically unramified and equicharacteristic with residue field \(\mathbb{C}\). Cutkosky's volume formula~\cite[Remark~6.2 and Theorem~6.5]{Cutkosky13} and~\eqref{eq:component-rational-colength} give
\[
 \lim_{k \to \infty}\frac{e(\mathfrak{a}_k)}{k^2}
 = \lim_{k \to \infty}\frac{2\length_R(R/\mathfrak{a}_k)}{k^2}
 = \lim_{k \to \infty}\frac{2\binom{qk}{2}}{k^2}\lambda_C
 = q^2\lambda_C .
\]
Thus the volume of the family indexed by \(k\) is \(q^2\lambda_C\). Normalizing by the square of the pluricanonical degree \(m = qk\) gives \(e(I_m)/m^2 \to \lambda_C\). The proof in Section~\ref{sec:local-smallness} gives a uniform bound on the error in every degree, even when the Cartier index is infinite.

We record the numerical formula for a rational singularity. Here \(q\) is finite by Lipman~\cite[Proposition~17.1]{Lipman69}. Let \(f\colon Y \to S\) be any good resolution with \(N_{\mathrm{exc}}(f)\) exceptional curves, all over \(0\), and in the next formula write \(Z = K_Y-f^*K_S\). If \(N_{\mathrm{exc}}(f) > 0\), the reduced exceptional divisor is a tree of \(N_{\mathrm{exc}}(f)\) smooth rational curves and has Euler characteristic \(2N_{\mathrm{exc}}(f)-(N_{\mathrm{exc}}(f)-1) = N_{\mathrm{exc}}(f)+1\). Replacing the point \(0\) by this divisor gives \(e(Y) = e(S)+N_{\mathrm{exc}}(f)\). The same equality holds for \(N_{\mathrm{exc}}(f) = 0\), when \(f\) is an isomorphism. Since \(K_Y^2 = K_S^2+Z^2\) and \(e(S_s) = e(S)+\mu_C\), Noether's formula gives \(K_S^2-K_{S_s}^2 = \mu_C-N_{\mathrm{exc}}(f)-Z^2\). For \(q \mid m\) and \(m \ge 2\) this recovers Park and Shin's formula~\cite[Theorem~8.3]{ParkShinSpecialization}
\begin{equation}\label{eq:component-rational-milnor}
 \mu_C = N_{\mathrm{exc}}(f)+Z^2+\frac{\operatorname{length}_R(R/I_m(\pi))}{\binom{m}{2}}.
\end{equation}
When \(K_{\mathcal{V}}\) is \(\mathbb{Q}\)-Cartier, taking \(m\) sufficiently divisible gives \(I_m = R\) and recovers Looijenga's formula \(\mu_C = N_{\mathrm{exc}}(f)+Z^2\)~\cite[Section~4.1(c)]{Looijenga86}.

\subsection{Common zeros and the graph of the pluricanonical system}\label{sec:common-zeros}

We express \(D_m(\pi)\) as a sum of intersection numbers on the graph of the pluricanonical system (Theorem~\ref{thm:count}). The canonical algebra of the total space is finitely generated if and only if \(D_m(\pi) = 0\) for some \(m \ge 1\) (Theorem~\ref{thm:fg}).

\begin{definition*}
Following Rossi~\cite[proof of Theorem~3.5]{Rossi68}, let \(\mathcal{X}_m\) be the reduced closure in \(\mathbb{P}_{\mathcal{S}}(\mathcal{F}_m)\) of the section defined by the identity quotient over \(U\). Denote the projection by \(h_m\colon \mathcal{X}_m \to \mathcal{S}\) and the tautological line bundle by \(\mathcal{L}_m\).

For \(k\) sufficiently large, choose a finite-dimensional space \(U_{m,k}\) of sections generating \(\mathcal{F}_m(k\mathcal{B})\) near \(S\). For two general sections \(\sigma_1,\sigma_2 \in U_{m,k}\), let \(D_m = D_m(\pi)\) be the number of their common zeros on \(S_s\) specializing to \(0 \in S\), counted with intersection multiplicities.
\end{definition*}

The open graph is dense in its reduced closure and is smooth over the disc. No local irreducible component of the closure lies in \(s = 0\). Thus \(s\) is a nonzerodivisor and \(\mathcal{X}_m\) is flat over \(\Delta\). Write \(\mathcal{X}_{m,s}\) for the fiber of \(p\circ h_m\) over \(s \in \Delta\). The central fiber \(\mathcal{X}_{m,0}\) is the Cartier divisor defined by \(s\), with associated cycle \([W_m]+\sum_\alpha c_\alpha[E_\alpha]\), where \(W_m\) is the strict transform of \(S\) and the \(E_\alpha\) are the two-dimensional irreducible components of \(h_m^{-1}(0)\). The coefficient of \(W_m\) is one since \(h_m\) is an isomorphism away from \(0\).

\begin{theorem}\label{thm:count}
For every \(m \ge 1\),
\begin{equation}\label{eq:vertical}
 D_m = \sum_\alpha c_\alpha (\mathcal{L}_m^2\cdot E_\alpha).
\end{equation}
\(D_m(\pi)\) depends only on the local smoothing and vanishes exactly when \(\dim h_m^{-1}(0) \le 1\).
\end{theorem}

\begin{proof}
The tautological quotient shows that \(U_{m,k}\) generates \(\mathcal{L}_{m,k} = \mathcal{L}_m\otimes h_m^*\mathcal{O}_{\mathcal{S}}(k\mathcal{B})\) near \(\mathcal{X}_{m,0}\). Since \(\dim (W_m\cap h_m^{-1}(0)) \le 1\), a general pair has no common zero there and only finitely many on \(\mathcal{X}_{m,0}\). Indeed, simultaneous vanishing at any fixed point imposes two independent conditions on the pair. By properness the common zero scheme is finite over a smaller disc.

At each common zero on \(W_m\) the graph is smooth and \(\sigma_1,\sigma_2,s\) form a regular sequence. Thus the common zero scheme is flat over the disc there. Exactly \((\mathcal{L}_{m,k}^2\cdot W_m)\) zeros, counted with multiplicities, specialize away from \(h_m^{-1}(0)\). Hence
\[
 D_m = (\mathcal{L}_{m,k}^2\cdot \mathcal{X}_{m,s})-(\mathcal{L}_{m,k}^2\cdot W_m).
\]
By flatness of \(\mathcal{X}_m\) we may replace \(\mathcal{X}_{m,s}\) by \(\mathcal{X}_{m,0}\) in this formula. On each \(E_\alpha\), the bundle \(\mathcal{L}_{m,k}\) restricts to the ample bundle \(\mathcal{L}_m|_{E_\alpha}\). This proves~\eqref{eq:vertical} and the vanishing criterion. The graph, its central fiber and \(\mathcal{L}_m\) near \(h_m^{-1}(0)\) depend only on the local smoothing.
\end{proof}

Choose a rational generator of \(\omega_A\) and use its powers to identify the \(M_i\) with fractional ideals. Let \(G_m = \bigoplus_{j \ge 0} M_m^j u^j\) be the Rees algebra formed using ordinary products, where \(u\) is an indeterminate. By Oneto and Zatini~\cite[Theorem~3.1]{OnetoZatini91}, the graph over \(\Spec A\) is the blowup \(X_m = \operatorname{Proj}_A G_m\) of \(M_m\). Write \(L_m = \mathcal{O}_{X_m}(1)\) and \(X_{m,0} = X_m\times_{\Spec A}\Spec R\).

To compare \(X_m\) with \(\mathcal{X}_m\), clear the denominators of the fractional ideal \(M_m\) and choose generators \(f_i\) of the resulting ideal in \(A\). On the \(i\)-th affine chart with coordinates \(t_j\), \(j \ne i\), the graph over \(f_i \ne 0\) is given by \(t_j = f_j/f_i\). Its closure is defined by the saturation of \((f_i t_j-f_j)_{j \ne i}\) with respect to \(f_i\). At a closed point over \(0\), the natural map from the algebraic to the analytic ambient local ring is flat since the two rings have the same completion. Saturation therefore commutes with passage to the analytic chart. In particular, over each \(A/\mathfrak{m}_A^r\) the graphs and their tautological line bundles agree under analytification. We use \(E_\alpha\) also for the corresponding components of the closed fiber of \(X_m \to \Spec A\).

A birational morphism is \emph{small} if its exceptional locus has codimension at least two. Thus \(h_m\) is small exactly when \(D_m = 0\).

Finite generation is equivalent to the existence of a projective small modification \(Y \to \mathcal{V}\) with \(Y\) normal and \(K_Y\) relatively ample and \(\mathbb{Q}\)-Cartier (see Kawamata~\cite[(3.1)]{Kawamata88}). We allow the identity in addition to the case of a one-dimensional fiber considered by de Jong~\cite[Proposition~2(2a)]{deJong2004}. For one-parameter smoothings induced by deformations of decorated plane curves, M\"ohring~\cite[Theorem~5.7.25]{Mohring} characterizes finite generation of the canonical algebra by equimultiplicity of some symbolic power of the deformed conductor of the plane curve.

\begin{theorem}\label{thm:fg}
The algebra \(\mathcal{R}(\pi)\) is finitely generated over \(A\) if and only if \(D_m = 0\) for some \(m \ge 1\). For each such \(m\), the normalization of \(\mathcal{X}_m\) over a neighborhood of \(0 \in \mathcal{V}\) is the relative Proj of the canonical algebra of \(\mathcal{V}\). The induced morphism to \(\mathcal{V}\) is small, and the canonical divisor of the normalization is relatively ample and \(\mathbb{Q}\)-Cartier. Moreover, \(D_{jm} = 0\) for all \(j \ge 1\).
\end{theorem}

\begin{proof}
Suppose \(D_m = 0\). Let \(Z\) be the normalization of \(X_m\), \(f\colon Z \to \Spec A\) the induced morphism and \(P\) the pullback of \(L_m\). Normalization is finite by excellence, so \(P\) is \(f\)-ample and \(f\) is small by the comparison of closed fibers. Since \(P\) agrees with \(\omega_Z^{[m]}\) off \(f^{-1}(0)\), reflexivity gives \(P = \omega_Z^{[m]}\) and, for \(k \ge 0\) and \(0 \le i < m\),
\[
 M_{km+i} = H^0(Z,\omega_Z^{[i]} \otimes P^k).
\]
These identifications respect products. Since \(P\) is \(f\)-ample, its section ring is finitely generated over \(A\). For each \(0 \le i < m\), the direct sum \(\bigoplus_{k \ge 0} M_{km+i}\) is a finite graded module over this ring. Their direct sum is \(\mathcal{R}(\pi)\), which is therefore finitely generated over \(A\).

On the normalization \(Y\) of \(\mathcal{X}_m\), smallness likewise identifies the pullback of \(\mathcal{L}_m\) with \(\omega_Y^{[m]}\) over a neighborhood of \(0 \in \mathcal{V}\). For any normal small modification \(Y \to \mathcal{V}\) with \(bK_Y\) Cartier and relatively ample for some \(b > 0\), the same argument proves finite generation and identifies the relative section algebra of \(bK_Y\) with the \(b\)-th Veronese subalgebra of the canonical algebra. Taking relative Proj recovers \(Y\).

The sections in \(M_m\) generate \(P\), so their \(j\)-fold products generate \(P^j\). Evaluation by \(M_{jm} = H^0(Z,P^j)\) therefore gives a proper morphism \(Z \to X_{jm}\), surjective since its image is the closure of the graph over the punctured spectrum. The closed fiber of \(X_{jm} \to \Spec A\) is the image of \(f^{-1}(0)\), so \(\dim h_{jm}^{-1}(0) \le 1\). Theorem~\ref{thm:count} gives \(D_{jm} = 0\).

Conversely, suppose \(\mathcal{R}(\pi)\) is finitely generated. Choose \(b > 0\) such that the \(b\)-th Veronese subalgebra is generated in degree one. Then \(M_{kb} = M_b^k\) for every \(k \ge 1\). We adapt de Jong's argument for symbolic algebras~\cite[proof of Proposition~6]{deJong2004}.

Let \(Z\) be the normalization of \(X_b\) and \(P\) the pullback of \(L_b\) to \(Z\). If a prime divisor \(E\) lay over the closed point, then \(\mathcal{Q} = \mathcal{O}_Z(E)/\mathcal{O}_Z\) would have nonzero generic stalk along \(E\). For large \(k\), \(P^k\otimes\mathcal{Q}\) is globally generated and \(H^1(Z,P^k) = 0\). A section nonzero at that stalk thus lifts to a section of \(P^k(E)\) with a pole along \(E\). Its restriction to the punctured spectrum extends to \(M_{kb}\) by reflexivity of \(M_{kb}\) on \(\Spec A\). Every element of \(M_{kb} = M_b^k\) extends regularly as a section of \(P^k\), a contradiction. Thus \(Z \to \Spec A\) is small, so the closed fiber of \(X_b\) has dimension at most one by finiteness of the normalization. Hence \(D_b = 0\) by Theorem~\ref{thm:count}.
\end{proof}

\subsection{The comparison of multiplicities and colengths}\label{sec:local-smallness}

We return to an arbitrary normal surface singularity and the notation of~\eqref{eq:constants}. We first compute on a resolution of \(S\), independently of the count of common zeros.

Let \(\mathcal{J} \subseteq \omega_S^{[m]}\) be a coherent subsheaf equal to \(\omega_S^{[m]}\) off \(0\). Take a resolution \(f = f_0 g\colon Y \to S\) on which the pullback modulo torsion is invertible. This is obtained by resolving the closure of the graph of the quotient over \(S\setminus\{0\}\). Write
\[
 \mathcal{N} = f^*\mathcal{J}/\mathrm{torsion} = \mathcal{O}_Y(N),\quad
 P = g^*P_0,\quad T = mP-N,\quad F = K_Y-g^*K_X .
\]
We choose divisors compatibly over \(S\setminus\{0\}\), so \(T\) is an exceptional rational cycle. The numerical pullback is characterized by \(P\cdot E_i = 0\) for every exceptional curve \(E_i\). It is compatible with further blowups and preserves effectivity, by negative definiteness and the nonnegative off-diagonal entries of the intersection matrix. Since \(\mathcal{N}\) is generated over \(S\), \(T\cdot E_i \le 0\) for every \(i\). Also \(F\) is effective and exceptional. In particular \(F\cdot T \le 0\).

\begin{lemma}\label{lem:RR}
Put \(a = \length(f_*\mathcal{N}/\mathcal{J})\), \(b = \length R^1 f_*\mathcal{N}\) and \(\beta = p_g-b+a\). Then \(b \le p_g\), \(\beta \ge 0\), and
\begin{equation}\label{eq:leray}
 \chi(S,\mathcal{J})-\chi(S,\mathcal{O}_S)
 = \binom{m}{2}K_S^2+\frac{T^2+K_Y\cdot T}{2}-\beta .
\end{equation}
\end{lemma}

\begin{proof}
Locally over \(0\), choose a section of \(\mathcal{N}\) nonzero at the generic point of each exceptional curve. Such a section exists by relative generation and the infinitude of the residue field. Its zero divisor contains no exceptional curve and is finite over the base by properness. In the exact sequence given by this section, the cokernel of \(\mathcal{O}_Y \to \mathcal{N}\) has zero first higher direct image. Thus \(R^1 f_*\mathcal{O}_Y \to R^1 f_*\mathcal{N}\) is surjective. The length of the source is \(p_g\), unchanged by point blowups. The map \(\mathcal{J} \to f_*\mathcal{N}\) is injective by torsion-freeness. Now \(\chi(S,\mathcal{J}) = \chi(Y,\mathcal{N})+b-a\). Apply smooth Riemann--Roch, using \(P\cdot T = 0\) and \(P\cdot K_Y = P^2\).
\end{proof}

\begin{lemma}\label{lem:c}
The local correction \(c_m(V)\) is bounded independently of \(m\) and satisfies \(c_m(V) \le \sigma/8\).
\end{lemma}

\begin{proof}
Use Lemma~\ref{lem:RR} for \(\mathcal{J} = \omega_S^{[m]}\). Then \(f_*\mathcal{N} = \mathcal{J}\), since any section upstairs restricts on the punctured surface to a section of this reflexive sheaf. In particular,~\eqref{eq:leray} expresses \(c_m(V)\) in local terms. Completing the square and using negative definiteness gives
\[
 c_m(V) \le \frac{T^2+g^*Z\cdot T}{2}
 = \frac{(T+g^*Z/2)^2}{2}-\frac{Z^2}{8}
 \le -\frac{Z^2}{8}.
\]
For the other direction work on the fixed resolution \(X\). Put \(U_m = \lfloor mP_0\rfloor\) and \(B_m = mP_0-U_m\). Numerical pullback preserves effectivity, so \(f_{0*}\mathcal{O}_X(U_m) = \omega_S^{[m]}\). Indeed a rational function with \(\divr(u)+mK_S \ge 0\) satisfies \(\divr(u)+mP_0 \ge 0\) upstairs, and one may round down. The converse follows off the exceptional divisor. Leray and Riemann--Roch give
\[
 c_m(V) = \frac{B_m^2+K_X\cdot B_m}{2}-p_g+
 \length R^1 f_{0*}\mathcal{O}_X(U_m).
\]
The cycles \(B_m\) take only finitely many values. This proves the lower bound. In rank one, boundedness also follows from Langer~\cite[Theorems~0.2 and~0.3 in the preprint]{LanI}.
\end{proof}

We now take \(\mathcal{J} = \mathcal{J}_m\). Write \(\mathcal{N}_m = \mathcal{O}_Y(N_m)\) for its invertible transform and \(T_m,\beta_m\) for the corresponding cycle and correction. All squares are unchanged on passing to a higher resolution by pullback. If \(mK_V\) is Cartier, then \(I_m\mathcal{O}_Y = \mathcal{O}_Y(-T_m)\) near the exceptional fiber. In this case \(a = \length_R(\overline{I_m}/I_m)\) by the valuative criterion, while \(b\) is the length of \(R^1 f_*\mathcal{O}_Y(-T_m)\) at the origin. Thus the local terms agree with Kato's Riemann--Roch formula for the integral closure, together with the contribution of \(\overline{I_m}/I_m\) (see~\cite[Theorem~2.2]{ORWY}).

For a fixed fractional ideal, the first formula below is the surface case of the local volume formula of Wahl~\cite[Theorem~1.6]{Wahl}, as explained by Fulger~\cite[Example~1.4, Corollary 1.8 and Remarks 1.33 and 1.37]{Fulger}. Indeed the tautological bundle pulls back to \(\mathcal{N}_m\), whose relative numerical class is represented by the relatively nef exceptional cycle \(-T_m\). We include the Euler characteristic computation to compare this number with the count on the smoothing.

\begin{proposition}\label{prop:graph}
For every \(m \ge 1\),
\begin{equation}\label{eq:square}
 \varepsilon(\mathcal{J}_{m,0}) = -T_m^2,\quad D_m = -T_m^2-m^2\lambda_C.
\end{equation}
\end{proposition}

\begin{proof}
The computation on \(S\) uses only the projective surface and coherent sheaves on it. By GAGA~\cite{SerreGAGA} we may carry it out algebraically, including the maps defining ordinary products and the quotients of finite length. Since \(\mathcal{F}_m/s\mathcal{F}_m = \mathcal{J}_m\), the strict transform \(W_m\) in the central fiber of the graph is the closure of the identity quotient over the punctured surface in \(\mathbb{P}_S(\mathcal{J}_m)\). Its tautological line bundle pulls back to \(\mathcal{N}_m = \mathcal{O}_Y(N_m)\) on \(Y\). Locally, after embedding the rank-one sheaf into the field of rational functions, this is the graph obtained from its ordinary Rees algebra. Indeed this algebra is the image of the symmetric algebra in a polynomial ring over that field, which gives precisely the scheme-theoretic closure. Consequently \(W_m = \Proj_S\bigoplus_{j \ge 0}\mathcal{J}_m^j\). For large \(j\), the degree-\(j\) pieces are the direct images of \(\mathcal{O}_{W_m}(j)\), by the comparison theorem for a standard graded algebra~\cite[Tag~0AG7]{Stacks}, and the higher direct images vanish by relative Serre vanishing. Thus
\[
 \chi(S,\mathcal{J}_m^j) = \chi(W_m,\mathcal{O}_{W_m}(j))
 = \frac{j^2}{2}N_m^2+O(j).
\]
For the last equality, compare with \(Y\). The cokernel of the structure sheaf inclusion and the higher direct images for \(Y \to W_m\) are supported in dimension at most one, so twisting contributes at most linearly to the difference of Euler characteristics. By Lemma~\ref{lem:c}, \(\chi(S,\omega_S^{[jm]}) = j^2m^2K_S^2/2+O(j)\) for fixed \(m\). Subtracting the two Euler characteristics computes the length in~\eqref{eq:epsilon} and gives \(\varepsilon(\mathcal{J}_{m,0}) = m^2K_S^2-N_m^2 = -T_m^2\).

We compute \(D_m\) directly on the graph. The number of common zeros specializing away from \(0\) is the self-intersection of the twisted tautological bundle on \(W_m\), as in the proof of Theorem~\ref{thm:count}. Computing this intersection on \(Y\) gives
\[
\begin{aligned}
 D_m &= (mK_{S_s}+kB_s)^2-(N_m+kf^*B)^2\\
     &= m^2K_{S_s}^2-N_m^2 = -T_m^2-m^2\lambda_C.
\end{aligned}
\]
Here \(B_s = \mathcal{B}|_{S_s}\). The terms involving \(k\) cancel by constancy of \(B_s^2\) and adjunction on \(B_s\).
\end{proof}

The next formula expresses the contribution of the vertical components in terms of products of extending forms. Rangachev~\cite[Theorem~4.1(ii), Proposition~4.6 and Remark~4.11]{Rangachev} expresses the change in restricted local volume as an intersection number on the vertical components. Here we can compute the difference on the central surface.

\begin{corollary}\label{prop:count}
For every \(m \ge 1\),
\begin{equation}\label{eq:local-limit}
 D_m = \lim_{j \to \infty}\frac{2}{j^2}
 \length_R(\mathcal{J}_{jm,0}/\mathcal{J}_{m,0}^j)
 = \varepsilon(\mathcal{J}_{m,0})-m^2\lambda_C.
\end{equation}
For \(m \ge 2\) with \(mK_V\) Cartier,
\begin{equation}\label{eq:single}
 \frac{D_m}{m^2} = \lim_{j \to \infty}\frac{2}{(jm)^2}\length_R(I_{jm}/I_m^j)
 = \frac{e(I_m)}{m^2}-\frac{\ell_m}{\binom{m}{2}}.
\end{equation}
If \(K_V\) has finite Cartier index \(q\), then \(\mathcal{R}(\pi)\) is finitely generated over \(A\) if and only if \(D_m = 0\) for some \(m \ge 2\) divisible by \(q\).
\end{corollary}

\begin{proof}
Ordinary multiplication of extending forms gives \(\mathcal{J}_{m,0}^j\subseteq\mathcal{J}_{jm,0}\). Therefore
\[
 \length_R(\mathcal{J}_{jm,0}/\mathcal{J}_{m,0}^j)
 =\length_R(\omega_R^{[jm]}/\mathcal{J}_{m,0}^j)-\delta_{jm}(C).
\]
Multiply by \(2/j^2\) and let \(j\) tend to infinity. By~\eqref{eq:epsilon} the first term on the right tends after normalization to \(\varepsilon(\mathcal{J}_{m,0})\). By~\eqref{eq:both} and Lemma~\ref{lem:c} the second tends to \(m^2\lambda_C\). Their difference is \(D_m\) by Proposition~\ref{prop:graph}. Formula~\eqref{eq:single} follows from~\eqref{eq:component-rational-colength}. For the last assertion use Theorem~\ref{thm:fg} and pass to a common multiple of the degree of vanishing and the index.
\end{proof}

\subsubsection*{Uniform estimates in every degree}

\begin{proposition}\label{prop:strong}
For every \(m \ge 1\), we have
\begin{equation}\label{eq:exact}
 (2m-1)D_m-(T_m+mg^*Z)^2-2mF\cdot T_m+4m\beta_m = m^2H_C .
\end{equation}
Each of the four summands on the left is nonnegative.
\end{proposition}

\begin{proof}
Set \(u_m = -T_m^2\). Apply~\eqref{eq:leray} to \(\mathcal{J}_m\) and compare with~\eqref{eq:chi}. This gives
\begin{equation}\label{eq:rr-linear}
 u_m = m(m-1)\lambda_C+K_Y\cdot T_m-2\beta_m .
\end{equation}
Since \(K_Y\cdot T_m = (g^*Z+F)\cdot T_m\), we have
\[
 2mK_Y\cdot T_m = (T_m+mg^*Z)^2+u_m-m^2Z^2+2mF\cdot T_m .
\]
Substitute this identity into \(2m\) times~\eqref{eq:rr-linear}. Since \(u_m = D_m+m^2\lambda_C\) by Proposition~\ref{prop:graph} and \(\lambda_C = -Z^2-H_C\) by~\eqref{eq:constants}, we obtain~\eqref{eq:exact}. Theorem~\ref{thm:count} gives \(D_m \ge 0\). The remaining terms are nonnegative by negative definiteness of the exceptional intersection form, \(F\cdot T_m \le 0\) and Lemma~\ref{lem:RR}, respectively.
\end{proof}

\begin{proof}[Proof of Theorems~\ref{main:comparison} and~\ref{main:fg}]
By~\eqref{eq:both} and Lemma~\ref{lem:c}, the normalized colengths \(\delta_k(C)/\binom{k}{2}\) converge to \(K_S^2-K_{S_s}^2 = \lambda_C\). Corollary~\ref{prop:count} gives~\eqref{eq:general}. By Proposition~\ref{prop:strong},
\[
 0 \le \frac{D_m(\pi)}{m^2} \le \frac{H_C}{2m-1}.
\]
Since \(H_C\) is independent of the arc, the normalized epsilon multiplicities converge uniformly to \(\lambda_C\). In particular, \(\lambda_C \ge 0\).

For \(m \ge 2\) with \(mK_V\) Cartier, equations~\eqref{eq:single} and~\eqref{eq:component-rational-colength} give
\begin{equation}\label{eq:finite}
 \frac{D_m(\pi)}{m^2} = \frac{e(I_m(\pi))}{m^2}-\frac{\delta_m(C)}{\binom{m}{2}},
 \quad \frac{\delta_m(C)}{\binom{m}{2}} = \lambda_C.
\end{equation}

By Theorem~\ref{thm:fg}, finite generation is equivalent to \(D_m(\pi) = 0\) for some \(m \ge 1\). By~\eqref{eq:general} this is precisely attainment of the limit. The finite-index assertion follows from Corollary~\ref{prop:count}.
\end{proof}

\subsection{Vanishing of the component invariant}\label{sec:zero}

For a flat projective family over a regular curve, Kollár's numerical criterion~\cite[Theorem~11.6]{Kol} assumes that the line bundle on the open set extends to a line bundle on each fiber. See also~\cite[Theorem~5.7]{KolBook}. Applying such a criterion to a multiple of the canonical divisor would require finite index on the central fiber. We deduce this finiteness from the vanishing of \(\lambda_C\).

We first give a criterion for a line bundle on a possibly nonreduced exceptional cycle to be torsion.

\begin{lemma}\label{lem:torsion}
Let \(T\) be a connected projective curve over \(\mathbb{C}\), possibly nonreduced. Let \(P\) be a line bundle on \(T\) of degree zero on every irreducible component of \(T_{\mathrm{red}}\). If \(h^0(T,P^n) \ge h^0(T,\mathcal{O}_T)\) for every \(n > 0\), then \(P\) is torsion.
\end{lemma}

\begin{proof}
By Cheng, Ji, Larson and Olander~\cite[Definition~4.1 and Lemma~4.2]{CJLO}, numerically trivial line bundles on a projective scheme over an infinite field are bounded. Thus there exist a scheme \(U\) of finite type over \(\mathbb{C}\), a line bundle \(\mathcal{M}\) on \(T \times U\) and points \(t_n \in U\) with \(\mathcal{M}_{t_n} \simeq P^n\) for every \(n > 0\). Since \(U\) is Noetherian, the descending sequence of closed sets \(\overline{\{t_n \mid n \ge j\}}\) stabilizes. For some \(j\) the point \(t_j\) therefore belongs to the closure of \(\{t_n \mid n > j\}\).

Fix a closed point \(p \in T\) with ideal sheaf \(\mathcal{I}_p\). Tensor \(\mathcal{M}\) with the pullback of \(P^{-j}\otimes\mathcal{I}_p\) from \(T\). The resulting sheaf is flat over \(U\). Its fiber at \(t_j\) is \(\mathcal{I}_p\), and \(h^0(T,\mathcal{I}_p) = h^0(T,\mathcal{O}_T)-1\) by evaluation of constants at \(p\). By upper semicontinuity there is some \(n > j\) with
\[
 h^0(T,P^{n-j}\otimes\mathcal{I}_p)
 \le h^0(T,\mathcal{O}_T)-1 < h^0(T,P^{n-j}).
\]
Thus \(P^{n-j}\) has a section nonzero at \(p\). On an integral projective curve, a nonzero section of a line bundle of degree zero vanishes nowhere. Starting with a component through \(p\) and using connectedness, we see that the section vanishes nowhere on \(T_{\mathrm{red}}\). By Nakayama's lemma it trivializes \(P^{n-j}\) on \(T\).
\end{proof}

\begin{theorem}\label{thm:zero}
We have \(\lambda_C = 0\) if and only if \(K_{\mathcal{V}}\) is \(\mathbb{Q}\)-Cartier. If \(\lambda_C = 0\), then \(K_{\mathcal{V}}\) and \(K_V\) have the same finite Cartier index \(q\) and, for every \(m \ge 1\),
\[
 D_m = 0 \Longleftrightarrow q \mid m,\quad
 D_{m+q} = D_m,\quad \delta_{m+q}(C) = \delta_m(C).
\]
\end{theorem}

\begin{proof}[Proof of Theorem~\ref{thm:zero} and Theorem~\ref{main:zero}\textup{(i)}]
At a smooth point the assertion holds with \(q = 1\), so assume that \(0\) is singular. Suppose that \(\lambda_C = 0\). On the minimal resolution \(f_0\colon X \to S\), choose \(d > 0\) clearing the denominators of the coefficients of \(P_0 = f_{0,\mathrm{num}}^*K_S\). Put \(L = \mathcal{O}_X(dP_0)\). This choice requires no Cartier multiple of \(K_S\). Take an effective integral exceptional cycle \(W\) with \(-W\) relatively ample. Indeed, the exceptional intersection matrix is negative definite with nonnegative off-diagonal entries. Solving \(W\cdot E_i = -1\) for every exceptional curve \(E_i\) gives a rational cycle with positive coefficients, and we may clear denominators.

There is an integer \(k > 0\) such that, for \(T = kW\),
\begin{equation}\label{eq:fixedcycle}
 R^1 f_{0*}(L^n(-T)) = 0\quad\text{for all } n \ge 0 .
\end{equation}
As in the proof of Lemma~2.4 of Cutkosky, Herzog and Reguera~\cite{CHR04}, write \(W\) as a sum of irreducible curves, allowing repetitions, and filter \(W\) by the successive partial sums. At a step from \(W'\) to \(W'+E_i\), the kernel of restriction from \(W'+E_i\) to \(W'\) for \(L^n(-rW)\) is \(L^n(-rW-W')|_{E_i}\). Its degree is \(-rW\cdot E_i-W'\cdot E_i\), independently of \(n\), since \(L\cdot E_i = 0\). Choose \(k\) so that for every step and every \(r \ge k\) this degree exceeds \(2p_a(E_i)-2\). Each kernel then has vanishing \(H^1\) by duality. Thus \(H^1(W,L^n(-rW)|_W) = 0\) for every \(n \ge 0\) and \(r \ge k\). The exact sequences
\[
 0 \to L^n(-(r+1)W) \to L^n(-rW) \to L^n(-rW)|_W \to 0
\]
give surjections on the first higher direct images of the first two terms. For each fixed \(n\), relative Serre vanishing for large \(r\) and descending induction down to \(r = k\) give~\eqref{eq:fixedcycle}.

Put \(P = L|_T\). Since the fibers of \(f_0\) have dimension at most one, \(R^2 f_{0*}(L^n(-T)) = 0\). Hence~\eqref{eq:fixedcycle} gives \(\length R^1 f_{0*}L^n = h^1(T,P^n)\), including \(n = 0\). As \(ndP_0\) is integral, the fixed resolution calculation in the proof of Lemma~\ref{lem:c} gives, for all \(n > 0\),
\[
\begin{aligned}
 0 \le \delta_{nd}(C) &= c_{nd}(V)\\
 &= h^1(T,P^n)-h^1(T,\mathcal{O}_T)\\
 &= h^0(T,P^n)-h^0(T,\mathcal{O}_T).
\end{aligned}
\]
The first equality follows from~\eqref{eq:both}. For the last equality, filter \(T\) as above. Tensoring by \(P^n\) preserves the Euler characteristic of each successive quotient by Riemann--Roch on the corresponding component. Since \(S\) is normal, the exceptional fiber is connected. By Lemma~\ref{lem:torsion}, \(P^n\) is trivial for some \(n > 0\). A trivializing section lifts to a section of \(L^n\) over a neighborhood of the exceptional fiber by~\eqref{eq:fixedcycle}. The image of its zero set under \(f_0\) is closed and avoids \(0\), so after shrinking the base the lift has no zeros. Since \(f_{0*}L^n = \omega_S^{[nd]}\), we conclude that \(K_V\) has finite index \(q\).

We now apply the local analytic analogue of Kollár's criterion~\cite[Lemma~11.2]{Kol}. For rational surface singularities of canonical index greater than one, Park and Shin~\cite[Proposition~8.8]{ParkShinSpecialization} used the same lifting argument to prove the equivalent criterion in terms of the Milnor number and to compare the indices. Since \(qK_V\) is Cartier, \(c_q(V) = 0\), and~\eqref{eq:both} gives \(\delta_q(C) = 0\), including when \(q = 1\). Consequently, by~\eqref{eq:local-defect}, \(M_q/sM_q \simeq \mathcal{J}_{q,0} = \omega_R^{[q]}\) is free of rank one. A lift of a generator generates \(M_q\) by Nakayama's lemma. Since \(M_q\) is torsion-free of rank one, \(M_q \simeq A\).

Conversely, if \(M_b\) is free of rank one for some \(b > 0\), then \(\mathcal{J}_{b,0}\) is free and agrees with \(\omega_R^{[b]}\) off the closed point. Reflexivity gives equality everywhere. Thus \(bK_V\) is Cartier and \(\varepsilon(\mathcal{J}_{b,0}) = 0\). By~\eqref{eq:general}, both \(\lambda_C\) and \(D_b\) vanish. The two divisibility statements give equality of the indices, in agreement with Lee and Nakayama~\cite[Proposition~7.11(iii)]{LN} in the algebraic setting.

Finally assume that \(\lambda_C = 0\) and \(D_m = 0\). By~\eqref{eq:square} and negative definiteness, \(T_m = 0\). On a resolution where the pullback of \(\mathcal{J}_m\) modulo torsion is invertible, this line bundle has degree zero on each exceptional curve. By relative generation a general local section from \(\mathcal{J}_{m,0}\) is nonzero on each exceptional curve and hence vanishes nowhere on the exceptional fiber. It trivializes the bundle near that fiber. The direct image is then free of rank one near \(0\) by normality of \(S\). As \(\mathcal{J}_{m,0}\) contains the generator, it too is free of rank one. Thus \(q \mid m\). The converse follows since \(M_m\) is free for every multiple of \(q\). Multiplication by a generator of \(M_q\) identifies \(M_m\) with \(M_{m+q}\) and induces multiplication by a generator of \(\omega_R^{[q]}\) under specialization. This preserves the cokernel length and identifies all the quotients of ordinary powers in the definition of epsilon multiplicity. The asserted periodicity follows from~\eqref{eq:general}.
\end{proof}

\subsection{Strongly \texorpdfstring{\(\mathbb{Q}\)}{Q}-Gorenstein smoothings}\label{sec:strong-qg}

For a normal surface singularity of canonical index \(q > 1\), Park and Shin~\cite[Proposition~8.5]{ParkShinSpecialization} give a local analytic form of the base change criterion of Lee and Nakayama~\cite[Lemma~7.3 and Proposition~7.11(i)]{LN}. By duality, the smoothing is strongly \(\mathbb{Q}\)-Gorenstein if and only if \(\delta_q(C) = 0\) and \(\delta_j(C) = 0\) for \(2 \le j \le \lceil q/2\rceil\) (see~\cite[Remark~8.6]{ParkShinSpecialization}). Theorem~\ref{thm:zero} allows us to drop the assumption that \(K_V\) has finite index.

\begin{corollary}\label{cor:strong-qg}
The following conditions are equivalent.
\begin{enumerate}[label=\textup{(\roman*)}]
\item The smoothing \(\pi\) is strongly \(\mathbb{Q}\)-Gorenstein.
\item We have \(\lim_{m \to \infty}\delta_m(C) = 0\).
\item There exists an integer \(r \ge 1\) such that
\[
 \varepsilon(\im\rho_r) = 0,\quad
 \delta_j(C) = 0 \quad \text{for } 2 \le j \le \lceil r/2\rceil.
\]
\end{enumerate}
\end{corollary}

\begin{proof}[Proof of Corollary~\ref{cor:strong-qg} and Theorem~\ref{main:zero}\textup{(ii)}]
Each condition implies \(\lambda_C = 0\). Indeed, a strongly \(\mathbb{Q}\)-Gorenstein smoothing is weakly \(\mathbb{Q}\)-Gorenstein by~\cite[Proposition~8.5]{ParkShinSpecialization} when the index exceeds one, and a smoothing of a Gorenstein singularity is Gorenstein. Thus \textup{(i)} implies \(\lambda_C = 0\) by Theorem~\ref{thm:zero}. If \(\lambda_C > 0\), then \(\delta_m(C)\) grows quadratically by~\eqref{eq:both} and Lemma~\ref{lem:c}, and \(\varepsilon(\im\rho_r) \ge r^2\lambda_C > 0\) for every \(r \ge 1\) by Corollary~\ref{prop:count}.

Suppose that \(\lambda_C = 0\) and let \(q\) be the common index in Theorem~\ref{thm:zero}. Choose a trivialization of \(M_q\) and the induced trivialization of \(\omega_R^{[q]}\). The index-one covers of \(\mathcal{V}\) and \(V\) have local algebras
\[
 A^\sharp = \bigoplus_{j = 0}^{q-1}M_j,\quad
 R^\sharp = \bigoplus_{j = 0}^{q-1}\omega_R^{[j]},
\]
respectively. Put \(\rho_0\colon A \to R\) equal to the quotient map and \(\delta_0(C) = 0\). Summing~\eqref{eq:local-defect} at \(0\) gives the exact sequence of \(R\)-modules
\begin{equation}\label{eq:cover-specialization}
 0 \to A^\sharp/sA^\sharp \to R^\sharp \to \bigoplus_{j = 0}^{q-1}\coker\rho_j \to 0.
\end{equation}
The inclusion respects multiplication by compatibility on the punctured central fiber and torsion-freeness of \(R^\sharp\) over \(R\). It is finite and an isomorphism off \(0\). Thus \(R^\sharp\) is the normalization of \(A^\sharp/sA^\sharp\), and~\eqref{eq:both} gives
\[
 \length_R(R^\sharp/(A^\sharp/sA^\sharp)) = \sum_{j = 0}^{q-1}\delta_j(C) = \sum_{j = 0}^{q-1}c_j(V).
\]
For the corresponding decomposition into eigenspaces in the rational case, see~\cite[Proposition~8.10]{ParkShinSpecialization}.

Since \(\delta_q(C) = 0\) and \(\delta_1(C) = 0\), Proposition~8.5 of~\cite{ParkShinSpecialization} identifies \textup{(i)} with the vanishing of the sum for \(q > 1\). For \(q = 1\) the covers are trivial and the same assertion holds. The lengths are nonnegative and \(q\)-periodic by Theorem~\ref{thm:zero}, so the sum vanishes precisely when \textup{(ii)} holds.

By canonical duality and periodicity, \(\delta_j(C) = \delta_{q+1-j}(C)\) for \(2 \le j < q\)~\cite[Lemma~8.2 and Remark~8.6]{ParkShinSpecialization}. Hence it suffices to test \(2 \le j \le \lceil q/2\rceil\). By Corollary~\ref{prop:count} and Theorem~\ref{thm:zero}, \(\varepsilon(\im\rho_r) = D_r(\pi)\) vanishes precisely when \(q \mid r\). Thus \textup{(i)} gives \textup{(iii)} with \(r = q\), and the range in \textup{(iii)} contains the required range whenever \(q \mid r\).
\end{proof}

In Corollary~\ref{cor:strong-qg}\textup{(iii)} one may equivalently require \(\lambda_C = D_r(\pi) = 0\) and \(c_j(V) = 0\) for \(2 \le j \le \lceil r/2\rceil\), by~\eqref{eq:general} and~\eqref{eq:both}. In particular, when \(\lambda_C = 0\) the least \(r \ge 1\) with \(D_r(\pi) = 0\) is \(q\). For \(r = q\), the range of additional vanishings is empty when \(q \le 2\).

Suppose that \((V,0)\) admits a strongly \(\mathbb{Q}\)-Gorenstein smoothing on \(C_0\). Then \(\delta_m(C_0) = 0\) for every \(m \ge 1\), so~\eqref{eq:both} gives \(c_m(V) = 0\) for all \(m\). Consequently every weakly \(\mathbb{Q}\)-Gorenstein smoothing of \(V\) is strong. Moreover, by~\eqref{eq:component-length-comparison},
\[
 \delta_m(C) = \binom{m}{2}\frac{d_C-d_{C_0}}{2}.
\]
Thus \(C_0\) has smallest dimension among the smoothing components, and the strongly \(\mathbb{Q}\)-Gorenstein smoothings are precisely those induced by arcs on components of smallest dimension. For a non-Gorenstein singularity the minimality of \(d_{C_0}\) also follows from Wahl~\cite[Proposition~2.2 and Lemma~5.1]{Wahl15}. For rational non-Gorenstein singularities these conclusions are due to Park and Shin~\cite[Corollaries~9.3 and~9.4]{ParkShinSpecialization}.

\subsection{The Viehweg and Wahl conditions for smoothings}\label{sec:same-epsilon}

We show that none of the conditions \(\delta_j(C) = 0\) in Corollary~\ref{cor:strong-qg}\textup{(iii)} with \(r = q\) can be omitted. For one-parameter smoothings, we then compare the deformation conditions studied by Altmann and Kollár~\cite[Sections~1.2--1.3 in the preprint]{AltmannKollar}.

\begin{proposition}\label{prop:same-epsilon}
Fix \(q \ge 3\) and \(2 \le k \le \lceil q/2\rceil\). There are two analytically distinct normal surface singularities \((V_i,0)\) of index \(q\) with the same weighted resolution graph and weakly \(\mathbb{Q}\)-Gorenstein smoothings \(\pi_i\) on components \(C_i\), for \(i = 0,1\). Writing \(\rho_m^{(i)}\) for the specialization map of \(\pi_i\), we have \(D_m(\pi_0) = D_m(\pi_1)\) and \(\varepsilon(\im\rho_m^{(0)}) = \varepsilon(\im\rho_m^{(1)})\) for every \(m \ge 1\). The smoothing \(\pi_0\) is strong. For \(2 \le j \le \lceil q/2\rceil\) we have \(\delta_j(C_1) > 0\) if and only if \(j = k\).
\end{proposition}

\begin{proof}
We adapt Wahl's cone construction~\cite[Appendix, Proposition~12 in the preprint]{CataneseWahl}. Let \(X_0\) be a smooth sextic in \(\mathbb{P}^5\) with \(B_0 = \mathcal{O}_{X_0}(2)\), and \(X_1\) the product of two smooth quartic surfaces in \(\mathbb{P}^3\) with \(B_1 = \mathcal{O}_{X_1}(1,1)\). Write \(X = X_i\) and \(B = B_i\). In both cases \(K_X = 0\) and \(B^4 = 96\), whereas \(h^2(X,\mathcal{O}_X) = 2i\). By the Künneth formula, Kodaira vanishing and duality, \(H^j(X,nB) = 0\) for \(1 \le j \le 3\) unless \((j,n) = (2,0)\).

Put \(a = q-k\), \(b = k-1\). Let \(S\) be the smooth intersection of general members of \(|aB|\) and \(|bB|\), and put \(L = B|_S\). Then \(K_S = (q-1)L\), \(L^2 = 96ab\) and
\[
 h^1(S,nL) = 2i([n = a]+[n = b]),
\]
where brackets denote indicators. Indeed, the Koszul resolution twisted by \(nB\) identifies \(H^1(S,nL)\) with the middle cohomology of the complex
\[
 H^2(X,(n-a-b)B) \to H^2(X,(n-a)B) \oplus H^2(X,(n-b)B) \to H^2(X,nB).
\]
The middle term vanishes unless \(n = a\) or \(n = b\). In either case the outer terms vanish since \(a,b > 0\). If \(a = b\), both summands contribute.

Choose a general section \(s\) of \(qL\) with smooth connected zero curve \(H\), and set \(L_H = L|_H\). Write \(R(Y,A) = \bigoplus_{n \ge 0}H^0(Y,nA)\). We use the affine form of Pinkham's construction by hyperplane sections~\cite[(7.6)(iii)]{Pinkham74}. The function \(s\) on \(\Spec R(S,qL)\) defines a flat map to \(\mathbb{A}^1\) since \(R(S,qL)\) is torsion-free over \(\mathbb{C}[s]\). Its nonzero fibers are isomorphic to \(S \setminus H\). Since \(H^1(S,nqL) = 0\) for all \(n \in \mathbb{Z}\), restriction gives \(R(S,qL)/(s) \simeq R(H,qL_H)\). Restricting the family to a neighborhood of the vertex of this normal central fiber gives \(\pi_i\).

On the punctured total cone the canonical bundle is pulled back from \(K_S = (q-1)L\), and \(qL\) pulls back trivially. Thus \(qK_{\mathcal{V}}\) is Cartier, so \(\pi_i\) is weakly \(\mathbb{Q}\)-Gorenstein. By adjunction off the vertex and reflexivity, \(qK_{V_i}\) is Cartier as well. The total space of \(\mathcal{O}_H(-qL_H)\) resolves the central cone. Its only exceptional curve is the zero section \(E\), with
\[
 E^2 = -q^2 L^2,\quad 2g(E)-2 = q(2q-1)L^2.
\]
Thus the weighted resolution graphs agree. By adjunction the discrepancy of \(E\) is \(-1-(2q-1)/q\), whose denominator is \(q\). Hence each \(V_i\) has index \(q\).

We compute with graded modules on the affine cones. Passage to the analytic local rings at the vertices preserves the lengths and multiplicities in question. For \(m \ge 1\) the graded specialization map is the direct sum of the restriction maps
\[
 H^0(S,\ell L) \to H^0(H,\ell L_H),\quad \ell \equiv -m \pmod{q}.
\]
Indeed, using \(du/u\) in a fiber coordinate \(u\) on the punctured cone gives source degrees \(\ell = m(q-1)+nq\) for \(n \in \mathbb{Z}\). Locally \(s = uf\), where \(f\) defines \(H\). On the punctured central cone the conormal class of \(ds\) is \(u df\), so adjunction changes the fiber exponent from \(n\) to \(n-m\). Since \(K_H = (2q-1)L_H\), the target degree is \(m(2q-1)+(n-m)q = \ell\). Reflexivity extends this description across the vertices.

By the restriction sequence for \(H\), the cokernel in degree \(\ell\) is the kernel of multiplication by \(s\) from \(H^1(S,(\ell-q)L)\) to \(H^1(S,\ell L)\). The source vanishes unless \(\ell = q+a\) or \(\ell = q+b\), and the target vanishes in both degrees. Thus
\[
 \delta_m(C_i) = 2i([m \equiv k]+[m \equiv 1-k]),
\]
where the congruences are modulo \(q\). The two residue classes coincide when \(2k = q+1\). The smoothing \(\pi_0\) is strong by Corollary~\ref{cor:strong-qg}. In the range \(2 \le j \le \lceil q/2\rceil\), the only positive length for \(\pi_1\) is \(\delta_k(C_1)\). Since \(\lambda_{C_0} = \lambda_{C_1} = 0\), we have \(c_k(V_0) \ne c_k(V_1)\) by~\eqref{eq:both}. Hence the singularities are analytically distinct.

Let \(v\) be the least nonnegative residue of \(-m\) modulo \(q\). In the graded description, both \(\im\rho_m^{(i)}\) and \(\omega_{V_i,0}^{[m]}\) contain all sections of degree \(v\) and none of lower degree. For either module \(P\), multiplication of sections identifies the ordinary product \(P^q\) with an ideal of \(R(H,qL_H)\). Its lowest degree in this ring is \(v\) since the product of \(q\) sections of \(vL_H\) has degree \(qv\) with respect to \(L_H\). The products of \(q\) sections of \(vL_H\) have no common zero on \(H\) since \(L_H\) is very ample. Thus the pullback ideal is \(\mathcal{O}(-vE)\).

For \(v > 0\) the cycle \(vE\) represents \(\overline{P^q}\). Since integral closure preserves multiplicity, \(e(P^q) = e(\overline{P^q}) = -v^2E^2\) by~\cite[Proposition~2.6, part~(2) and the final formula]{ORWY}. Taking multiples of \(q\) in~\eqref{eq:epsilon} gives
\[
 \varepsilon(P) = \frac{e(P^q)}{q^2} = 96abv^2.
\]
If \(v = 0\), then \(P^q\) is the unit ideal and \(\varepsilon(P) = 0\). Finally \(D_m(\pi_i) = \varepsilon(\im\rho_m^{(i)})\) by Corollary~\ref{prop:count} since \(\lambda_{C_i} = 0\).
\end{proof}

For \(K_V\) of finite index \(q\), the Viehweg and Wahl conditions \(\mathrm{V}\) and \(\mathrm{W}\) require base change for the reflexive canonical powers in degrees \(q\) and \(-1\), respectively. Write \(\mathrm{VW}\) for their conjunction and \(\mathrm{qG}\) for the strong condition. In our setting \(\mathrm{qG}\) is equivalent to base change in every degree by Theorem~\ref{thm:zero} and the proof of Corollary~\ref{cor:strong-qg}. By~\eqref{eq:both} and canonical duality~\cite[(8.1) and Lemma~8.2]{ParkShinSpecialization},
\[
 \mathrm{V} \iff \lambda_C = 0,\quad
 \mathrm{W} \iff \delta_2(C) = \lambda_C+c_2(V) = 0.
\]
Indeed, \(\mathrm{V}\) amounts to \(\delta_q(C) = \binom{q}{2}\lambda_C = 0\) since \(c_q(V) = 0\). For \(q = 1\) any smoothing is Gorenstein. For \(\mathrm{W}\), duality identifies the length of the anticanonical specialization cokernel with \(\delta_2(C)\).

\begin{corollary}\label{cor:vw}
Among one-parameter smoothings of normal complex surface singularities of fixed index \(q\), each of the implications
\[
 \mathrm{V} \Rightarrow \mathrm{qG},\quad
 \mathrm{V} \Rightarrow \mathrm{W},\quad
 \mathrm{W} \Rightarrow \mathrm{V}
\]
holds universally if and only if \(q \le 2\). The implication \(\mathrm{VW} \Rightarrow \mathrm{qG}\) holds universally if and only if \(q \le 4\).
\end{corollary}

\begin{proof}
For \(q \le 2\) we have \(c_2(V) = 0\), and Corollary~\ref{cor:strong-qg} requires no further vanishing. For \(q = 3,4\) the only additional test under \(\mathrm{V}\) is \(\delta_2(C) = 0\). Proposition~\ref{prop:same-epsilon} with \(k = 2\) disproves the first two implications for \(q \ge 3\), and \(k = 3\) disproves \(\mathrm{VW} \Rightarrow \mathrm{qG}\) for \(q \ge 5\).

To see that \(\mathrm{W}\) need not imply \(\mathrm{V}\), let \(p = q-1\), \(N = p^2-1\) with \(q \ge 3\). The cyclic quotient \(\frac{1}{N}(1,-p)\) has index \(N/\gcd(N,p-1) = q\). Its invariant ring is generated by \(x^N,x^p y,xy^p,y^N\), since consecutive exponent vectors have determinant \(N\) and hence span the invariant lattice. Thus it embeds in \(\mathbb{C}^4\), so it is smoothable and every smoothing satisfies \(\mathrm{W}\) by Wahl~\cite[(3.14.4)]{Wahl81} (see also~\cite[pp.~318--319]{Wahl15}). As the quotient is log canonical, \(\mathrm{V}\) would imply \(\mathrm{qG}\) by~\cite[Theorem~1 in the preprint]{AltmannKollar}. This is impossible since a cyclic quotient of index \(q > 1\) admitting such a smoothing has order divisible by \(q^2\)~\cite[Proposition~3.10]{KSB1988}, whereas \(N = q(q-2)\).
\end{proof}

\section{A single smooth exceptional curve}\label{sec:single-curve}

Suppose the exceptional locus of the minimal resolution \(f_0\colon X \to S\) consists of one smooth curve \(E\) of genus \(g \ge 2\). Put \(d = -E^2\) and assume throughout this section that \(d > 2g-2\). We do not assume that \(K_V\) has finite index. By adjunction, \(\mathcal{J}_{1,0} = \omega_R\) for every smoothing arc. We compute the two terms in~\eqref{eq:general} in degree one.

\begin{lemma}\label{lem:single-transform}
We have \(p_g = g\) and \(f_0^*\omega_S/\mathrm{torsion} = \omega_X(E)\). The linear system induced on \(E\) is the complete canonical system. For every smoothing arc on \(C\),
\begin{equation}\label{eq:single-curve}
 \varepsilon(\omega_R) = \frac{(2g-2)^2}{d},\quad
 D_1 = \frac{(2g-2)^2}{d}-\lambda_C = 6g+5-d-\mu_C.
\end{equation}
\end{lemma}

\begin{proof}
The powers of \(\mathcal{O}_X(-E)\) and of \(\mathfrak{m}_{S,0}\mathcal{O}_X\) are cofinal near \(E\) since their radicals agree. For \(j \ge 1\) we have \(H^1(E,\mathcal{O}_E(-jE)) = 0\) since \(jd > 2g-2\). Hence restriction from \((j+1)E\) to \(jE\) induces an isomorphism on the first cohomology of the structure sheaf. The theorem on formal functions~\cite[Tag~02OC]{Stacks} gives \(p_g = h^1(E,\mathcal{O}_E) = g\). Similarly \(R^1 f_{0*}\omega_X = 0\), since the successive quotients \(\omega_X(-jE)|_E = \omega_E(-(j+1)E)\) have vanishing first cohomology for \(j \ge 0\).

Every local section of \(\omega_S\) pulls back to a meromorphic form on \(X\) with possible poles only on \(E\). Indeed \(f_{0*}\omega_X \subseteq \omega_S\) has quotient of finite length, so multiplication by a nonzero function makes the pullback regular. For \(j \ge 1\) the quotient of \(\omega_X((j+1)E)\) by \(\omega_X(jE)\) is \(\omega_E(jE)\), of negative degree. Thus the pole order is at most one and \(f_{0*}\omega_X(E) = \omega_S\). By the vanishing just proved, the residue map to \(H^0(E,\omega_E)\) is surjective on the stalk at \(0\). Since \(\omega_E\) is generated by its sections, the evaluation map onto \(\omega_X(E)\) is surjective along \(E\). This proves both assertions about the transform.

In the notation of~\eqref{eq:constants} and Proposition~\ref{prop:graph}, adjunction gives
\[
 Z = -\frac{d+2g-2}{d}E,\quad T_1 = -(Z+E) = \frac{2g-2}{d}E.
\]
Thus \(-T_1^2 = (2g-2)^2/d\). Since \(e(E) = 2-2g\), we have \(H_C = 10g+1-\mu_C\). Substituting \(\lambda_C = -Z^2-H_C\) in~\eqref{eq:square} gives~\eqref{eq:single-curve}.
\end{proof}

\begin{lemma}\label{lem:single-gap}
If \(D_1 > 0\), then \(D_1 \ge \max\{1,g-2\}\).
\end{lemma}

\begin{proof}
Choose generators of \(\omega_A\). They embed the local graph \(X_1\) of Section~\ref{sec:common-zeros} in a projective space over \(\Spec A\). By adjunction \(\omega_A/s\omega_A=\omega_R\). Thus the closure in \(X_1\) of the section over the punctured central surface is the graph of \(\omega_R\). This is the main component of the fiber over \(s=0\). The comparison of algebraic and analytic graphs in Section~\ref{sec:common-zeros} applies also to this closure.

The resolution of the central surface maps properly onto this main component by Lemma~\ref{lem:single-transform}. Over the closed point its image is the canonical image of \(E\). Indeed, the chosen generators restrict to a spanning set of \(H^0(E,\omega_E)\) since functions from \(R\) restrict to constants on \(E\). Thus the reduced closed fiber of the main component is an irreducible curve spanning a \(\mathbb{P}^{g-1}\), including when \(E\) is hyperelliptic.

Let \(Y\) be the normalization of \(X_1\). It is finite over \(X_1\) by excellence, and its closed fiber over \(\Spec A\) is connected by Stein factorization~\cite[Tag~0AY8]{Stacks}. The support of the divisor of \(s\) on \(Y\) is the union of the strict transform \(W'\) of the central surface and the vertical prime divisors. The latter exist by Theorem~\ref{thm:count} and finiteness of the normalization. Since \(W'\) meets the closed fiber by properness, connectedness implies that it meets the union of the vertical divisors.

If this intersection were zero-dimensional, at a closed point \(y\) of intersection the punctured spectrum of \(\mathcal{O}_{Y,y}/(s)\) would be disconnected. The local ring \(\mathcal{O}_{Y,y}\) has dimension three by the dimension formula, since \(A\) is universally catenary, \(Y\) is birational over \(\Spec A\) and the residue field at \(y\) is \(\mathbb{C}\). Its completion is a domain by excellence and normality. The connectedness theorem in~\cite[Tag~0ECR]{Stacks} applies to the completion, since the cohomological dimension of the principal ideal \((s)\) is at most one. The punctured spectrum of its quotient by \(s\) is connected and maps onto the original punctured spectrum by faithful flatness. This is a contradiction.

Consequently an intersection curve maps by the finite normalization onto the canonical image of \(E\). Some vertical surface \(B'\) in \(X_1\) contains that image. Write \(\mathbb{P}^a\) for the span of \(B'\), so \(a \ge g-1\). Then \(\deg B' \ge a-1\). Indeed a general hyperplane section is integral by Bertini and spans \(\mathbb{P}^{a-1}\) by the hyperplane restriction sequence. On its normalization the pullback of the hyperplane bundle has at least \(a\) sections and degree \(\deg B'\), so \(a\le\deg B'+1\). The assertion follows since the degree of \(B'\) contributes with positive multiplicity to~\eqref{eq:vertical}.
\end{proof}

\begin{lemma}\label{lem:single-milnor}
We have \(\mu_C \ge 2g\). If \(\lambda_C > 0\), then \(\mu_C \ge 2g+1\).
\end{lemma}

\begin{proof}
Use rational coefficients. Write \(F = F_C\) and let \(N\) be the inverse image in \(X\) of the part of \(S\) inside a closed Milnor ball. The quotient \(N/E\) is homeomorphic to this contractible part of \(S\). Hence \(E \subset N\) induces isomorphisms on homology. The map \(H_2(N) \to H_2(N,\partial N)\) is given by the matrix \((-d)\) and \(H_1(N,\partial N) = 0\) by duality. It follows that \(b_1(\partial F) = b_1(\partial N) = 2g\). By Greuel and Steenbrink~\cite[Theorem~2]{GreuelSteenbrink}, \(H_1(F) = 0\). The sequence
\[
 H_2(F) \to H_2(F,\partial F) \to H_1(\partial F) \to 0
\]
and Poincaré--Lefschetz duality give rank \(\mu_C-2g\) for the intersection form on \(H_2(F)\).

We construct a class in \(H_2(F)\) with square \(-\lambda_C\). Identify the exterior \(U\) of \(N\) in \(X\) with the exterior of \(F\) in \(S_s\) by differentiable triviality outside the Milnor ball. The classes of \(P_0\) and \(K_{S_s}\) agree on \(U\) by the relative tangent bundle there. Since \(P_0\cdot E = 0\), the class of \(P_0\) restricts to zero on \(N\). Lift it to \(H^2(X,N)\) and transport the lift by excision through \(H^2(U,\partial U)\) to \(H^2(S_s,F)\). Write \(\eta\) for its absolute image. The relative cup product gives \(\eta^2 = P_0^2\). As \(K_{S_s}-\eta\) restricts to zero on \(U\), it comes from a class in \(H^2(S_s,U) \simeq H^2(F,\partial F)\). Its product with \(\eta\) is zero since the relative classes have representatives supported in opposite interiors. Thus the corresponding class in \(H_2(F)\) has square
\[
 (K_{S_s}-\eta)^2 = K_{S_s}^2-P_0^2 = -\lambda_C.
\]
If \(\lambda_C > 0\), the form has positive rank.
\end{proof}

\begin{theorem}\label{thm:single-fg}
Suppose the exceptional locus of the minimal resolution of a normal complex surface singularity is a single smooth curve of genus \(g \ge 2\) and self-intersection \(-d\). If \(g = 2\) and \(d \ge 4\), or if \(g \ge 3\) and \(d \ge 3g+7\), then the canonical algebra of the total space of every one-parameter smoothing is finitely generated.
\end{theorem}

\begin{proof}[Proof of Theorems~\ref{thm:single-fg} and~\ref{main:single}]
Fix a smoothing arc on \(C\). If \(\lambda_C = 0\), the assertion follows from Theorem~\ref{thm:zero}. Suppose \(\lambda_C > 0\). For \(g = 2\), formula~\eqref{eq:single-curve} gives \(0 \le D_1 < 4/d \le 1\). For \(g \ge 3\), Lemma~\ref{lem:single-milnor} gives
\[
 D_1 = 6g+5-d-\mu_C \le 4g+4-d \le g-3.
\]
Thus \(D_1 = 0\) in both cases by Lemma~\ref{lem:single-gap}. Now apply Theorem~\ref{thm:fg}.
\end{proof}

\begin{example}\label{ex:single}
We give examples in every genus and describe the role of degree one. Let \(U\) be \(\mathbb{P}^1 \times \mathbb{P}^1\) or \(\mathbb{P}^2\) and let \(B \in |H|\) be a smooth curve for one of the very ample divisors \(H\) below. Following Pinkham~\cite[(7.6)(iii)]{Pinkham74}, we use the section defining \(B\) as the smoothing parameter on the affine cone over \((U,H)\). The section ring is generated in degree one by multiplication of monomials. Since \(H^1(U,\mathcal{O}_U(nH)) = 0\) for all integers \(n\), its quotient by the section is the full section ring of \((B,\mathcal{O}_B(H))\). The nonzero fibers are isomorphic to \(U\setminus B\). Blowing up the vertex of the central cone gives the total space of \(\mathcal{O}_B(-H)\), with \(d = H^2\).

For a curve of type \((2,g+1)\) on the quadric, \(d = 4g+4\). Thus Theorem~\ref{thm:single-fg} applies to every smoothing of this cone.

For type \((3,j)\) with \(j \ge 4\) we have \(g = 2(j-1)\) and \(d = 6j = 3g+6\). For the indicated smoothing the weight \(k\) part of the reflexive \(m\)-canonical module of the total cone is \(H^0(U,\mathcal{O}_U(mK_U+kH))\), as is seen on the punctured cone by using the logarithmic differential in the fiber direction. For \(m = 1,3\) the first nonzero weights are \(1,2\), respectively. The corresponding systems have types \((1,j-2)\) and \((0,2j-6)\). They are generated by global sections, and multiplication by monomials gives all higher weights. Thus the vertex blowup of the total cone maps to the graph of the respective module, with tautological bundle restricting to the indicated system on the exceptional surface \(U\). The surface occurs with multiplicity one in the divisor of the parameter. By the projection formula and~\eqref{eq:vertical},
\[
 D_1 = 2(j-2) = g-2,\quad D_3 = 0.
\]
Thus the lower bound in Lemma~\ref{lem:single-gap} is attained one step below \(3g+7\), although the canonical algebra of this smoothing is finitely generated.

Finally, for smooth plane curves of degrees \(4\) and \(5\) we have \((g,d) = (3,16)\) and \((6,25)\), respectively. In both cases \(d = 3g+7\). The total cone is a scalar cyclic quotient of \(\mathbb{C}^3\), so \(\lambda_C = 0\) by Theorem~\ref{thm:zero}. Formula~\eqref{eq:single-curve} gives \(D_1 = 1\) and \(4\), respectively. Thus finite generation in Theorem~\ref{thm:single-fg} need not imply \(D_1 = 0\).
\end{example}

\section{Finite generation under a numerical condition at the nodes}
\label{sec:v8-nodes}

Under a numerical condition at the nodes, we prove that the normalized multiplicity of the specialization ideal attains its limit on every smoothing arc. By Proposition~\ref{prop:v8-poles} it suffices to bound the poles of the extending pluricanonical forms. We argue by induction on the number of nodes. If the construction of Proposition~\ref{prop:small} applies at some node, the resulting small modification reduces the problem to singularities with fewer nodes. Otherwise, a pencil of plane curves gives the pole bound at each node separately (Proposition~\ref{pencil}).

Let \(\Gamma\) be the minimal resolution graph of a rational surface singularity \((V,o)\). For each vertex \(v\), let \(E_v\) be the corresponding exceptional curve and \(t_v\) the valency of \(v\). Put \(d_v = -E_v^2\). The nodes are the vertices with \(t_v \ge 3\).

\begin{theorem}\label{thm:v8-nodes}
Suppose \(d_v \ge t_v+3\) at every node of \(\Gamma\). For every one-parameter smoothing \(\pi\) on a component \(C\), there is a multiple \(b = b(\pi) \ge 2\) of the Cartier index of \(K_V\) such that for all \(j \ge 1\),
\begin{equation}\label{eq:node-attainment}
 \frac{e(I_{jb}(\pi))}{(jb)^2} = \frac{\delta_{jb}(C)}{\binom{jb}{2}} = \lambda_C .
\end{equation}
Consequently \(D_{jb}(\pi) = 0\) for every \(j \ge 1\), and the local canonical algebra of the total space of \(\pi\) is finitely generated.
\end{theorem}

Fix a one-parameter smoothing \(\pi\colon(\mathcal{V},o) \to (\Delta,0)\) and a coordinate \(s\) on \(\Delta\). Let \(q\) be the Cartier index of \(K_V\). We may assume that \(V\) is singular. The exceptional divisor of the minimal resolution is then a tree of smooth rational curves meeting transversely, with \(d_v \ge 2\) for every \(v\).

\subsection{An independent estimate in Cartier degrees}

For rational singularities, complete ideals give a direct proof of convergence in degrees \(m\) for which \(mK_V\) is Cartier. The argument also bounds \(\length_R(\overline{I_m}/I_m)\), although the resulting estimate for \(D_m/m^2\) is weaker than the bound \(H_C/(2m-1)\) in the proof of Theorem~\ref{main:comparison}. Let \(f\colon Y \to V\) be the minimal resolution. The sum of the number of exceptional curves and \(Z^2\) in~\eqref{eq:component-rational-milnor} is unchanged by a point blowup over \(o\), since the new discrepancy divisor is the pullback of \(Z\) plus the exceptional curve of the blowup. Write \(N_{\mathrm{exc}}(V)\) for the number of exceptional curves on the minimal resolution and put
\[
 Z = K_Y-f^*K_V,\quad H_C = N_{\mathrm{exc}}(V)-\mu_C,\quad
 \lambda_C = \mu_C-N_{\mathrm{exc}}(V)-Z^2 = -Z^2-H_C .
\]
By~\eqref{eq:component-rational-colength} and~\eqref{eq:component-rational-milnor}, for every \(m \ge 2\) divisible by \(q\) we have
\[
 \ell_m = \delta_m(C) = \binom{m}{2}\lambda_C .
\]

\begin{proposition}\label{prop:estimate}
For a rational surface singularity and every \(m \ge 2\) divisible by \(q\),
\begin{equation}\label{eq:estimate}
 0 \le e(I_m)-m^2\lambda_C \le mH_C .
\end{equation}
In particular \(H_C \ge 0\) and \(e(I_m)/m^2\) tends to \(\lambda_C\) as \(m\) tends to infinity through multiples of \(q\).
\end{proposition}

\begin{proof}
The inclusion \(I_m^j \subseteq I_{jm}\) gives
\[
 \length_R(R/I_m^j) \ge \binom{jm}{2}\lambda_C .
\]
Dividing by \(j^2/2\) and letting \(j\) tend to infinity gives the lower bound by the Hilbert--Samuel formula.

To prove the upper bound put \(\kappa = -Z\). Adjunction gives \(\im\rho_1 = \omega_R\), and rationality gives \(f_*\omega_Y = \omega_V\). Since \(K_Y\cdot E \ge 0\) for every exceptional curve \(E\) on the minimal resolution, \(\omega_Y\) is generated over \(V\) by Lipman~\cite[Theorem~12.1]{Lipman69}. For each such curve, choose a canonical form whose pullback has order zero along \(E\). Its \(m\)-th power belongs to \(I_m e_m\). As a meromorphic \(m\)-canonical form on \(Y\), the generator \(e_m\) has order \(-m\kappa_E\) along \(E\), where \(\kappa_E\) is the coefficient of \(E\) in \(\kappa\). Thus \(\operatorname{ord}_E(I_m) \le m\kappa_E\).

Let \(g\colon Y' \to Y\) be a sequence of point blowups principalizing \(I_m\), and write \(I_m\mathcal{O}_{Y'} = \mathcal{O}_{Y'}(-T_m)\). The effective exceptional cycle \(T_m\) is anti-nef over \(V\) and \(g_*T_m \le m\kappa\). Since \(K_{Y'}-g^*K_Y\) is effective and exceptional, we obtain
\[
 K_{Y'}\cdot T_m \le K_Y\cdot g_*T_m \le mK_Y\cdot\kappa = -mZ^2 .
\]
Here the last equality follows from \(f^*K_V\cdot\kappa = 0\).

For each \(j \ge 1\), the cycle \(jT_m\) represents \(\overline{I_m^j}\) by the valuative criterion. Rationality and relative generation give \(R^1(fg)_*\mathcal{O}_{Y'}(-jT_m) = 0\) by Lipman~\cite[Theorem~12.1]{Lipman69}. Kato's Riemann--Roch formula for complete ideals~\cite[Theorem~2.2]{ORWY} therefore gives
\[
 2\length_R(R/\overline{I_m^j}) = -j^2T_m^2-jK_{Y'}\cdot T_m .
\]
The normalization of the Rees algebra is finite by excellence, so there is a fixed integer \(c\) such that \(I_m^j \subseteq \overline{I_m^j} \subseteq I_m^{j-c}\) for all sufficiently large \(j\). Comparing the quadratic coefficients gives \(e(I_m) = -T_m^2\). These formulas also hold for \(I_m = R\), with \(T_m = 0\).

Taking \(j = 1\) in the length formula gives
\[
\begin{aligned}
 e(I_m)
 &= m(m-1)\lambda_C+K_{Y'}\cdot T_m-2\length_R(\overline{I_m}/I_m)\\
 &\le m(m-1)\lambda_C-mZ^2 = m^2\lambda_C+mH_C .
\end{aligned}
\]
This proves~\eqref{eq:estimate}. Together with Corollary~\ref{prop:count} this proves convergence and the attainment criterion in the rational case along the Cartier degrees.
\end{proof}

Taking the integral closure of \(I_m\) decreases its colength by at most \(mH_C/2\). In the notation of the proof, the lower bound in~\eqref{eq:estimate} and the formula for \(e(I_m)\) give
\[
 2\length_R(\overline{I_m}/I_m)
 = K_{Y'}\cdot T_m-e(I_m)+m(m-1)\lambda_C
 \le -mZ^2-m\lambda_C = mH_C.
\]

\subsection{Poles of pluricanonical forms extending over the smoothing}\label{sec:v8-poles}

A bound on the poles of the extending forms gives a comparison with forms regular on a resolution of the total space (Lemma~\ref{lem:v8-restriction}). We use this comparison to determine the integral closures of the specialization ideals in sufficiently divisible degrees (Proposition~\ref{prop:v8-poles}).

Write \(X\) for the total space of the local smoothing and \(V = (s = 0)\). Let \(f\colon \widetilde{V} \to V\) be a good resolution. For a meromorphic \(m\)-canonical form \(\sigma_0\) on \(V\), let \(\operatorname{ord}_E(\sigma_0)\) denote the order of \(f^*\sigma_0\) as a meromorphic section of \(\omega_{\widetilde{V}}^{\otimes m}\) along an exceptional curve \(E\). Consider the following bound for every \(m \ge 1\), every \(0 \ne \sigma_0 \in \im\rho_m\) and every exceptional curve \(E\).
\begin{equation}\label{eq:v8-pole}
 \operatorname{ord}_E(\sigma_0) \ge -m.
\end{equation}
If~\eqref{eq:v8-pole} holds on one good resolution, it holds along every exceptional divisor over \(o\). Indeed, at most two exceptional curves pass through the center of a point blowup. Since \(\sigma_0\) has no other poles and the \(m\)-th power of the Jacobian determinant of the blowup vanishes to order \(m\) along the new exceptional curve, the pullback of \(\sigma_0\) has order at least \(-2m+m = -m\) there. The assertion follows by passing to a common resolution.

The comparison of integral closures will use a single nonzero element of \(\mathfrak{m}_R\) in all degrees.

Fix a projective resolution \(p\colon Z \to X\) which is an isomorphism off the closed point. We regard \((p_*\mathcal{O}_Z(mK_Z))_o\) as the submodule of \(M_m\) consisting of forms that extend regularly on \(Z\).

\begin{lemma}\label{lem:v8-restriction}
Under~\eqref{eq:v8-pole}, for each \(m \ge 1\) one has
\[
 \mathfrak{m}_R\im\rho_m \subseteq \rho_m\left((p_*\mathcal{O}_Z(mK_Z))_o\right).
\]
\end{lemma}

\begin{proof}
We adapt the adjoint ideal argument of Sato and Takagi~\cite[proofs of Proposition~3.1 and Theorem~3.2(1)]{ST} and the iteration of Kawakita~\cite[Lemmas~1 and~2]{Kaw}. Let \(\eta\) be the reciprocal of a section of \(\omega_X^\vee\) generating at the generic point of \(V\). Write \(\divr_X(\eta) = -P\), where \(P\) is effective and does not contain \(V\), and put \(\eta_0 = \Res_V(\eta/s)\). For \(B_m = \mathcal{O}_X(-mP)_o\) we have \(M_m = B_m\eta^m\) and \(\im\rho_m = (B_m R)\eta_0^m\).

Fix \(m\) and put \(c = 1-1/m\). Let \(\mathfrak{a}_0\) be the inverse image of \(H = \mathfrak{m}_R(B_m R)\) in \(B_m\). Since \(B_m\) is the unit ideal at the generic point of \(V\), we have \(H \ne 0\). By~\eqref{eq:v8-pole}, every nonzero form in \(H\eta_0^m\) has order strictly greater than \(-m\) along each exceptional curve over \(o\), since elements of \(\mathfrak{m}_R\) have positive order there. We construct ideals \(\mathfrak{a}_j \subseteq B_m\) with \(\mathfrak{a}_j R = H\) such that, for \(j\) sufficiently large, every form in \(\mathfrak{a}_j\eta^m\) is regular on \(Z\).

Given \(\mathfrak{a}_j\) with image \(H\), take a projective log resolution \(\mu\colon W \to X\) of \(\mathfrak{a}_j\) and \(V+P\) dominating \(p\). Let \(V'\) be the strict transform of \(V\). Write
\[
 \mathfrak{a}_j\mathcal{O}_W = \mathcal{O}_W(-G),\quad
 K_W = \divr_W(\mu^*\eta),\quad
 T = K_W-\mu^*V+V'-\lfloor cG\rfloor.
\]
Since \(\mathfrak{a}_j R = H \ne 0\), the coefficient of \(V'\) in \(G\) is zero. At the strict transform of a prime divisor on \(X\) of multiplicity \(a \ge 0\) in \(P\), the coefficient of \(G\) is at least \(ma\), so that of \(T\) is at most \(-a-(m-1)a = -ma\). Thus \((\mu_*\mathcal{O}_W(T))_o \subseteq B_m\) by normality.

By adjunction, \(K_{V'} = \divr_{V'}((\mu|_{V'})^*\eta_0) = (K_W-\mu^*V+V')|_{V'}\). Since \(V'+\Supp G\) has simple normal crossings, the components of \(G\) cut reduced divisors without common components on \(V'\). Thus \(T|_{V'} = K_{V'}-\lfloor c(G|_{V'})\rfloor\).

For \(0 \ne g \in H\), let \(L\) be the divisor of its pullback to \(V'\). A lift in \(\mathfrak{a}_j\) gives \(L \ge G|_{V'}\). The order bound for \(g\eta_0^m\) and regularity off the exceptional locus show that every coefficient of \(K_{V'}+L/m\) exceeds \(-1\). Since \(L-\lfloor c(G|_{V'})\rfloor \ge L/m\), the integral divisor \(L+T|_{V'}\) is effective.

The divisor \(N = -\mu^*V-cG\) is \(\mu\)-nef by relative generation of \(\mathcal{O}_W(-G)\) and \(\mu\)-big since \(\mu\) is birational. Since \(T-V' = K_W+\lceil N\rceil\) and the support of the fractional part of \(N\) has simple normal crossings, Nakayama's vanishing theorem~\cite[Theorem~3.4]{Nakayama87}, in the form stated in~\cite[Theorem~5.1]{F}, gives \(R^1\mu_*\mathcal{O}_W(T-V') = 0\). Thus \(g\), viewed as a section of \(\mathcal{O}_{V'}(T|_{V'})\), lifts to \((\mu_*\mathcal{O}_W(T))_o\). The lift belongs to \(B_m\) and restricts to \(g \in H\) by comparison at the generic point of \(V\), hence lies in \(\mathfrak{a}_0\). Consequently
\[
 \mathfrak{a}_{j+1} = (\mu_*\mathcal{O}_W(T))_o \cap \mathfrak{a}_0
\]
has image exactly \(H\).

For each prime exceptional divisor \(D\) of \(p\), put \(k_D = \operatorname{ord}_D(p^*\eta)\), \(e_D = \operatorname{ord}_D(s) \ge 1\) and \(u_j = mk_D+\operatorname{ord}_D(\mathfrak{a}_j)\). We have
\[
 u_{j+1} \ge e_D+\lfloor cu_j\rfloor.
\]
Indeed, the coefficient of \(T\) at the strict transform of \(D\) is \(k_D-e_D-\lfloor c\operatorname{ord}_D(\mathfrak{a}_j)\rfloor\), and \(cm = m-1\). Since \(0 \le c < 1\) and \(e_D \ge 1\), a negative \(u_j\) increases by at least one and a nonnegative \(u_j\) stays nonnegative. There are only finitely many such \(D\). Thus for all sufficiently large \(j\) the forms in \(\mathfrak{a}_j\eta^m\) extend regularly to \(Z\), and their images on \(V\) are precisely \(H\eta_0^m\).
\end{proof}

\begin{proposition}\label{prop:v8-poles}
If~\eqref{eq:v8-pole} holds, there is a multiple \(b \ge 2\) of \(q\) such that for every \(j \ge 1\),
\[
 \overline{I_{jb}} = \overline{I_b^j},\quad
 \frac{e(I_{jb})}{(jb)^2} = \frac{e(I_b)}{b^2} = \lambda_C .
\]
\end{proposition}

\begin{proof}
Put \(J_0 = R\). For each positive multiple \(m\) of \(q\), use \(e_m = e_q^{m/q}\) as in~\eqref{eq:ideal-degrees} and define \(J_m\) by \(\rho_m((p_*\mathcal{O}_Z(mK_Z))_o) = J_m e_m\). Lemma~\ref{lem:v8-restriction} gives
\[
 \mathfrak{m}_R I_m \subseteq J_m \subseteq I_m .
\]

Since \(p\) is projective and \(Z\) is smooth, Fujino's analytic form~\cite[Theorem~1.18]{F} of the finite generation theorem of Birkar, Cascini, Hacon and McKernan~\cite[Corollary~1.1.2]{BCHM} gives finite generation of \(\bigoplus_{m \ge 0}(p_*\mathcal{O}_Z(mK_Z))_o\) over \(A\). This application concerns only forms regular on \(Z\). The image of the \(q\)-th Veronese subalgebra under restriction to \(V\) is a finitely generated graded \(R\)-algebra with graded pieces \(J_{jq}\). Taking a further Veronese subalgebra generated in degree one gives a multiple \(b \ge 2\) of \(q\) with \(J_{jb} = J_b^j\) for all \(j \ge 1\).

Fix \(0 \ne a \in \mathfrak{m}_R\), \(j \ge 1\) and \(0 \ne x \in I_{jb}\). For every \(k \ge 1\), multiplication gives
\[
 ax^k \in aI_{kjb} \subseteq J_{kjb} = J_b^{kj}.
\]
For each divisorial valuation \(\nu\) centered on \(\Spec R\), we obtain \(\nu(a)+k\nu(x) \ge kj\nu(J_b)\). Dividing by \(k\) and letting \(k\) tend to infinity gives \(\nu(x) \ge j\nu(J_b)\). The valuative criterion therefore gives
\[
 J_b^j \subseteq I_b^j \subseteq I_{jb} \subseteq \overline{J_b^j}.
\]
Taking integral closures gives the first assertion, hence \(e(I_{jb})=j^2e(I_b)\) for every \(j\ge1\). Letting \(j\) tend to infinity in \(e(I_{jb})/(jb)^2=e(I_b)/b^2\) gives the second assertion by Proposition~\ref{prop:estimate}.
\end{proof}

\subsection{Orders at the nodes}

\begin{lemma}\label{lem:node-bound}
Let \(\sigma_0\) be a nonzero \(m\)-canonical form regular on \(V\setminus\{o\}\), with \(m \ge 1\). If \(\operatorname{ord}_{E_v}(\sigma_0) \ge -m\) at every node of \(\Gamma\), then the same bound holds along every exceptional divisor over \(o\).
\end{lemma}

\begin{proof}
On the minimal resolution write \(\operatorname{div}(\sigma_0) = \sum_v a_v E_v+H\), with \(H\) effective and containing no exceptional component. Put \(b_v = a_v+m\). Intersection with \(E_v\) and adjunction give
\[
 -d_v b_v+\sum_{u \sim v}b_u = m(t_v-2)-H\cdot E_v.
\]
Let \(M\) be the intersection matrix of the curves corresponding to vertices of valency at most two and \(x\) the corresponding subvector of \((b_v)\). Since \(b_v \ge 0\) at the nodes, \(Mx \le 0\). Thus \(x \ge 0\) by negative definiteness and nonnegativity of the off-diagonal entries. Indeed, writing \(x = x^+-x^-\) with nonnegative parts of disjoint support, \(x^- \ne 0\) would give
\[
 0 \ge (x^-)^{\mathsf{T}}Mx \ge -(x^-)^{\mathsf{T}}Mx^- > 0.
\]
The bound now follows on every higher resolution as observed after~\eqref{eq:v8-pole}.
\end{proof}

\subsection{A deformation of a decorated plane curve inducing the given smoothing}\label{sec:plane}

We construct a deformation of a decorated plane curve inducing the given smoothing. The rooted resolution tree determines the number of blowup centers on each branch and the number common to each pair of branches (see~\eqref{contacts}).

Under the hypotheses of Theorem~\ref{thm:v8-nodes}, the reduced exceptional divisor \(E = \sum_v E_v\) is anti-nef since \(E\cdot E_v = t_v-d_v \le 0\), so it is the fundamental cycle by connectedness. Suppose that \(\Gamma\) has at least one node and fix a node \(r\). To estimate the pole order along \(E_r\), we take \(r\) as the root and present \((V,o)\) by a decorated plane curve so that the first blowup of the plane induces the valuation of \(E_r\). Put \(h(v) = 1+\operatorname{dist}(r,v)\) and denote the last common ancestor of \(v,w\) by \(v\wedge w\).

We use the construction of de Jong and van Straten~\cite[Example~1.5(4)]{dJvS} for rational surface singularities with reduced fundamental cycle. For the number of curves attached at each vertex and the successive contractions, see also M\"ohring~\cite[proof of Theorem~2.5.1, p.~33]{Mohring}. By Artin~\cite[proof of Theorem~4]{Artin66}, the maximal ideal pulls back to the ideal of \(E\). The strict transform of a general hyperplane section therefore meets each \(E_v\) transversely at \(d_v-t_v\) distinct points away from the other exceptional curves. Omit one curvetta at \(E_r\). Enlarge the neighborhood of each remaining curvetta to a neighborhood of a \((-1)\)-curve without changing a neighborhood of \(E\). The number of added curves at \(E_v\) is
\[
 n_v = d_v-t_v-\mathbf{1}_{v = r}.
\]
Contract these curves and then the \(E_v\) in decreasing order of \(h(v)\). Immediately before its contraction, \(E_v\) has self-intersection \(-d_v+n_v+\#\{\text{children of }v\} = -1\). Identify a neighborhood of the resulting smooth point with a neighborhood of the origin in \(\mathbb{C}^2\). In the reverse sequence every center after the first is free, since each contracted curve except the last meets just one remaining exceptional component.

Number the added curves from \(1\) to \(N\). If the \(i\)-th curve meets \(E_v\), set \(v(i) = v\). Choose a curvetta of the \(i\)-th added curve at a point away from \(E\). Its image in the plane is a smooth branch, which we label \(i\) and attach to \(v\). The blowup centers on this branch correspond to the vertices on the path from \(r\) to \(v(i)\) and to the added curve. We give the branch a decoration at the origin of length \(l_i = h(v(i))+1\). For \(i \ne j\) the intersection multiplicity of branches \(i\) and \(j\) at the origin is \(h(v(i) \wedge v(j))\). By the formula for \(n_v\), at least one branch is attached to every terminal vertex, at least two to the root and at least three to every other node.

Before the blowups creating the added curves, the strict transforms of the branches are disjoint and meet the exceptional divisor transversely at smooth points. Thus the sums \(m(i)\) and \(M(i)\) of the multiplicities of branch \(i\) in the minimal and minimal good resolutions of the plane curve~\cite[Definitions~1.2 and 1.3]{dJvS} satisfy \(m(i) \le M(i) \le h(v(i)) < l_i\). After all the blowups, the exceptional curves disjoint from the branches are precisely the \(E_v\). Their contraction recovers \((V,o)\).

By the converse assertion of de Jong and van Straten~\cite[Theorem~4.4]{dJvS}, the given smoothing \(\pi\) is induced by a deformation of this decorated plane curve over the same disc \(\Delta\). The plane curve deformation is \(\delta\)-constant with simultaneous normalization, and the decoration on the normalization is flat and contains the closure of the multiplicity schemes over the punctured disc~\cite[Definitions~4.1 and 4.2]{dJvS}.

Choose plane coordinates \(x,y\) such that \(x\) restricts to a local parameter on each branch of the central fiber. Then \(x,s\) are local coordinates on each branch of the simultaneous normalization, and the deformed branches have equations \(f_i = y-\varphi_i(x,s) = 0\). By flatness of the decoration and Nakayama's lemma, \(x^{l_i}\) lifts to a generator \(\delta_i(x,s)\) of its ideal on the \(i\)-th component of the simultaneous normalization. Thus \(\delta_i\) has Weierstrass degree \(l_i\) in \(x\).

On each fiber let \(S_i\) be the set of proper and infinitely near blowup centers on branch \(i\). A zero of \(\delta_i\) of order \(k\) gives \(k\) successive centers. Each blowup at a common point of two smooth branches decreases their intersection multiplicity by one until they separate. Thus at each intersection point the length of the multiplicity scheme on a branch is the largest of its intersection multiplicities with the other branches there. For each pair \(i \ne j\), all common centers required to separate branches \(i\) and \(j\) belong to \(S_i\cap S_j\) if and only if \(\varphi_i-\varphi_j\) divides both \(\delta_i\) and \(\delta_j\). These divisibilities hold in the family since the Weierstrass remainders vanish on general fibers. Counting zeros with multiplicity on each fiber gives
\begin{equation}\label{contacts}
 |S_i| = h(v(i))+1,\quad
 |S_i \cap S_j| = h(v(i) \wedge v(j)) \quad (i \ne j).
\end{equation}
In particular, branches with distinct tangent lines on the central fiber meet transversely along a section over \(\Delta\). After shrinking \(\Delta\), any two such sections either coincide or are disjoint over the punctured disc.

\subsection{Blowing up the product of the ideals of the decorated branches}

We give a criterion for the blowup of an ideal on the family of planes over \(\Delta\) to commute with restriction to each plane fiber (Lemma~\ref{lem:rees}). For the product of the ideals of the decorated branches, we identify a neighborhood of the origin in a chart of the blowup with a neighborhood of \(o\) in the given smoothing (Proposition~\ref{prop:plane}).

Let \(W\) be the product of a neighborhood of the origin in the \((x,y)\)-plane with \(\Delta\). Put
\[
 J = \prod_i (f_i,\delta_i),\quad f = \prod_i f_i.
\]
On each fiber, \(J_s\) is the product of the ideals of the decorated branches, as in M\"ohring~\cite[Example~1.2.13 and Remark~1.2.16]{Mohring}. The chart of \(\operatorname{Bl}_J W\) corresponding to \(f\) is the closure of the graph over \(f \ne 0\) of the functions
\begin{equation}\label{fractions}
 z_i = \delta_i/f_i.
\end{equation}
Indeed, replacing \(f_i\) by \(\delta_i\) in \(f\) gives a generator of \(J\) whose quotient by \(f\) is \(z_i\). Replacing several factors gives the corresponding product of the \(z_i\). For deformations of decorated plane curves over a reduced base, M\"ohring~\cite[Definition~3.4.2(4) and Theorem~3.4.6(1)]{Mohring} proved that, for each \(k \ge 1\), the sum of the colengths of \(J_s^k\) at the points of \(V(J_s) \subset W_s\) is independent of \(s\). Over a smooth pointed curve he constructed the simultaneous blowup along \(J\)~\cite[Theorem~3.5.1]{Mohring}. The following lemma applies both to \(J\) and to its product with the auxiliary ideal constructed in Section~\ref{sec:small}.

For a complete (integrally closed) ideal of finite colength on a plane fiber, denote by \(a_p\) the order of its weak transform at each proper or infinitely near point \(p\).

\begin{lemma}\label{lem:rees}
Let \(I \subset \mathcal{O}_W\) be a coherent ideal such that the support of \(\mathcal{O}_W/I\) is finite over \(\Delta\). Suppose that on each fiber \(W_s\) the ideal \(I_s = I\mathcal{O}_{W_s}\) is complete and that \(\sum_p a_p\) and \(\sum_p a_p^2\) for \(I_s\) are independent of \(s\). Then \(\operatorname{Bl}_I W\) is normal and flat over \(\Delta\), with fibers \(\operatorname{Bl}_{I_s} W_s\).
\end{lemma}

\begin{proof}
By Zariski's product theorem~\cite[Appendix~5]{ZS}, \(I_s^k\) is complete and its multiplicities are \(ka_p\). The length formula of Hoskin~\cite{Hoskin56} and Deligne~\cite[Expos\'e~X, Theorem~2.13]{Deligne73} gives its total colength as
\[
 \frac{1}{2}\left(k^2\sum_p a_p^2+k\sum_p a_p\right).
\]
The support of \(\mathcal{O}_W/I^k\) is finite over \(\Delta\), so the dimension of the fiber of its direct image at \(s\) is the colength computed above. This dimension is constant, hence the direct image is locally free. Thus \(\mathcal{O}_W/I^k\) is flat over the disc, so \(I^k\) restricts to \(I_s^k\) for every \(k\). The Rees algebra is flat by torsion-freeness, with normal fiber algebras since the powers of \(I_s\) are integrally closed.

The same holds for the blowup charts by homogeneous localization and passage to degree zero. At closed points the local rings of the algebraic and analytic charts have the same completion, also modulo the fiber parameter. Thus flatness and normality of the fibers pass to the analytic charts by faithful flatness and excellence. The total space is normal since the base is smooth.
\end{proof}

On a fiber of \(W \to \Delta\), resolve \(I_s\) by blowing up points, allowing additional centers \(c\) with \(a_c = 0\). Write \(F_c\) and \(G_c\) for the total transform and the strict transform, respectively, of the exceptional curve of the blowup at \(c\), and write \(c' \succ c\) if \(c'\) is proximate to \(c\). The tautological line bundle \(\mathcal{O}(1)\) on \(\operatorname{Bl}_{I_s}W_s\) pulls back to the resolution as \(\mathcal{L} = \mathcal{O}(-\sum_c a_c F_c)\). Since \(F_c\cdot F_{c'} = -\delta_{cc'}\) and \(G_c = F_c-\sum_{c' \succ c}F_{c'}\),
\begin{equation}\label{eq:proximity-degree}
 \deg(\mathcal{L}|_{G_c}) = a_c-\sum_{c' \succ c}a_{c'}.
\end{equation}
By relative ampleness, the map to the blowup of the ideal contracts exactly the exceptional curves of degree zero.

\begin{proposition}\label{prop:plane}
Over \(\Delta\), a neighborhood of \(o\) in \(\mathcal{V}\) is isomorphic to a neighborhood of the origin in the chart~\eqref{fractions}.
\end{proposition}

\begin{proof}
We first specify the equation of the central fiber in the construction of de Jong and van Straten~\cite[proof of Theorem~4.4]{dJvS} used in Section~\ref{sec:plane}. Write \(f_{i,0} = f_i|_{s=0}\) and \(f_0 = \prod_i f_{i,0}\). Take
\[
 g_0 = \sum_i x^{l_i}\prod_{j \ne i} f_{j,0}.
\]
The conductor of the central curve on the \(i\)-th branch consists of the functions on this branch whose extensions by zero to the other branches lie in the local ring of the curve. Since the ideal of the union of the other branches is generated by \(\prod_{j \ne i} f_{j,0}\) and every function on the \(i\)-th branch lifts to a function of \(x\), the restriction of this product generates the conductor on that branch. Thus \(g_0\) has order \(l_i\) plus the conductor order on that branch, as required by~\cite[Theorem~2.4]{dJvS}.

With this choice the given smoothing is the simultaneous normalization of \(zf = g\), where \(g|_{s=0} = g_0\). On \(f_i = 0\) the same conductor calculation gives \(g = \delta_i(f/f_i)\) after multiplying the generator \(\delta_i\) of the decoration ideal by a unit. Our choice of \(g_0\) gives \(\delta_i(x,0) = x^{l_i}\). Hence \(g-\sum_i\delta_i f/f_i = hf\) for a holomorphic function \(h\). Restricting to \(s = 0\) gives \(h(x,y,0)f_0 = 0\), so \(h(x,y,0) = 0\). Replacing \(z\) by \(z-h\) fixes the central fiber and gives \(zf = \sum_i\delta_i f/f_i\).

The chart~\eqref{fractions} maps to this hypersurface by \(z = \sum_i z_i\). On each plane fiber the ideal \((f_i,\delta_i)\) at a proper center has the form \((y,x^k)\) in suitable local coordinates. It is complete and its weak transform has order one at the centers in \(S_i\) and zero elsewhere. Hence \(J_s\) is complete, and the two sums in Lemma~\ref{lem:rees} are \(\sum_i |S_i|\) and \(\sum_{i,j} |S_i \cap S_j|\). Both are constant by~\eqref{contacts}, so the chart is normal.

To prove finiteness, we use \(f_j-f_i = \varphi_i-\varphi_j\) as in~\cite[p.~489, proof of Theorem~4.19]{dJvS}. On the graph closure we have
\begin{equation}\label{products}
 z_i z_j = \frac{\delta_j}{\varphi_i-\varphi_j}z_i -
             \frac{\delta_i}{\varphi_i-\varphi_j}z_j
 \quad (i \ne j),\quad
 z_i^2 = z z_i - \sum_{j \ne i} z_i z_j.
\end{equation}
The coefficients are holomorphic by Section~\ref{sec:plane}. These relations reduce every product of the \(z_i\) to a linear combination of \(1,z_1,\ldots,z_N\) over the coordinate ring of the hypersurface before analytification. The resulting monic equations bound the \(z_i\) over compact sets, so the map of the graph closure is proper with finite fibers. Since no \(f_i\) divides \(g\), the hypersurface is reduced with dense smooth open set \(f \ne 0\). The map is an isomorphism there and hence is the normalization.

Since \(l_i \ge 2\), each \(z_i\) vanishes at a general point of \(E_r\) on the resolution of the central fiber. Thus the contraction of the tree maps to the origin of the chart. This is the only point over \(x = y = s = z = 0\), since the coefficients of the first relation in~\eqref{products} vanish there by~\eqref{contacts} and the second then gives \(z_i^2 = 0\).
\end{proof}

\subsection{Changing the root of the resolution tree}

We identify the exceptional curves of the minimal resolution of \((V,o)\) with the \(E_v\) by Proposition~\ref{prop:plane}. For each node \(w\), we choose coordinates so that the first blowup of the plane induces the valuation of \(E_w\) (Lemma~\ref{lem:root}).

\begin{lemma}\label{lem:root}
For any node \(w\), a change of the ambient coordinates \((x,y,s,z_1,\ldots,z_N)\) fixing \(x,s\) gives a chart of the form~\eqref{fractions} with root \(w\). The decorations and the blowups of the central fiber are as in Section~\ref{sec:plane}, with \(d_v-t_v-\mathbf{1}_{v = w}\) branches attached to \(v\). The equalities~\eqref{contacts} hold on every fiber. The first blowup of the plane in the new coordinates on the central fiber induces \(\operatorname{ord}_{E_w}\) on the original resolution.
\end{lemma}

\begin{proof}
For \(w = r\) this follows from Section~\ref{sec:plane} and Proposition~\ref{prop:plane}. Otherwise choose a branch \(T\) with \(v(T) = w\). Following the change of projection in~\cite[proof of Theorem~4.19]{dJvS}, take \(y^* = z_T\). For the quotients and products in the formulas below, compare de Jong and van Straten~\cite[Algorithm~(2.9), Steps~6--8]{dJvS94}. For each original index \(i \ne T\), put \(e_i = \varphi_i-\varphi_T\). In the next two displays \(i\) ranges over the original indices other than \(T\). Replace branch \(T\) by a branch indexed by \(0\), with \(v(0) = r\), and set
\[
 \varphi_0^* = 0,\quad \delta_0^* = \delta_T,\quad
 \varphi_i^* = \frac{\delta_T}{e_i},\quad
 \delta_i^* = \frac{\delta_i\delta_T}{e_i^2}\quad(i \ne T).
\]
These quotients are holomorphic since \(e_i\) divides both \(\delta_i\) and \(\delta_T\). On a dense open set put \(z_i^* = \delta_i^*/(y^*-\varphi_i^*)\). Substitution gives
\[
 z_0^* = y-\varphi_T,\quad z_i^* = -z_i-\delta_i/e_i\quad(i \ne T).
\]
Together with \(y^* = z_T\) these formulas give an invertible change of coordinates fixing \(x,s\) and the origin, since \(\delta_i(x,0)/e_i(x,0)\) vanishes at zero. It identifies the graphs where all denominators and \(\delta_T\) are nonzero, hence their closures.

For distinct original indices \(i,j \ne T\), we have
\[
 \frac{\delta_i^*}{\varphi_i^*-\varphi_j^*}
 = \frac{\delta_i}{e_i}-\frac{\delta_i}{\varphi_i-\varphi_j}.
\]
Also \(\delta_i^*/\varphi_i^* = \delta_i/e_i\) and \(\delta_0^*/\varphi_i^* = e_i\). Thus the divisibilities of Section~\ref{sec:plane} persist. Write \(h_w,\wedge_w\) for the height and the last common ancestor in the tree rooted at \(w\). Using~\eqref{contacts} and \(\varphi_i^*-\varphi_j^* = \delta_T(e_j-e_i)/(e_i e_j)\) for \(i,j \ne 0\), we obtain at \(s = 0\)
\[
\begin{aligned}
 \operatorname{ord}_x \delta_i^* &= 2+\operatorname{dist}(w,v(i)) = 1+h_w(v(i)),\\
 \operatorname{ord}_x(\varphi_i^*-\varphi_j^*) &= 1+\frac{\operatorname{dist}(w,v(i))+\operatorname{dist}(w,v(j))-\operatorname{dist}(v(i),v(j))}{2}\\
 &= h_w(v(i)\wedge_w v(j)) \quad (i \ne j).
\end{aligned}
\]
For index \(0\) use \(\delta_0^* = \delta_T\) and \(\varphi_0^* = 0\). By the Weierstrass preparation theorem the decorations are finite and flat, and each difference \(\varphi_i^*-\varphi_j^*\) has the same number of zeros on every fiber, counted with multiplicities. Together with the divisibilities above, this gives~\eqref{contacts} on every fiber.

Replacing \(T\) by \(0\) transfers one branch from \(w\) to \(r\). A branch is attached to every terminal vertex, and the intersection multiplicity of two branches counts their common blowup centers. Thus the blowups of the central fiber give precisely the tree of Section~\ref{sec:plane} rooted at \(w\), with one additional curve for each branch. The same count of children and attached branches gives \(E_v^2 = -d_v\). By~\eqref{eq:proximity-degree} each branch ideal contributes degree one on its additional curve and zero elsewhere. Lemma~\ref{lem:rees} applies as in Proposition~\ref{prop:plane}, so the map to the central blowup of the product ideal contracts exactly the \(E_v\). Since every contracted curve has self-intersection \(-d_v \le -2\), this morphism is the minimal resolution of the central blowup.

At a general point of the original \(E_w\), the free blowups give coordinates \(x,u = (y-\varphi_T(x,0))/x^{h(w)}\). Write \(\delta_T(x,0) = x^{h(w)+1}b(x)\), with \(b(0) \ne 0\). Then \(y^*/x = b(x)/u\), so the map to the first blowup of the new plane is locally biholomorphic there and preserves orders of pluricanonical forms.
\end{proof}

\subsection{A small modification of the smoothing}\label{sec:small}

We compare the blowup centers on the deformed branches (Lemma~\ref{lem:branch-comparison}). Under condition~\eqref{eq:small-condition} we construct a small modification \(\mathcal{V}' \to \mathcal{V}\) such that the minimal resolution graph of each singularity of the new central fiber \(V'\) has fewer nodes than \(\Gamma\) and satisfies the same numerical inequalities (Proposition~\ref{prop:small}).

By the direction of a branch we mean its tangent line on the central fiber. By~\eqref{contacts}, the branches attached to \(r\) have distinct directions. The branches in each subtree rooted at a child of \(r\) have a common direction, distinct from those of all branches outside that subtree. Choose branches \(C,C'\) attached to \(r\) with intersection section \(P\). We identify sections with their values on a general fiber.

Suppose that a branch does not pass through \(P\) on a general fiber. It meets \(C,C'\) transversely at the remaining centers \(R,R'\) of \(S_C,S_{C'}\), respectively. These are distinct proper points by~\eqref{contacts}. As in Jeon and Shin~\cite[proof of Theorem~5.3, Case~B, p.~28]{JeonShin23}, all branches avoiding \(P\) contain both \(R,R'\), hence have the same direction. None is attached to \(r\). Otherwise its centers would be \(R,R'\) and all other branches would pass through \(P\). A branch attached to a vertex other than \(r\) would then contain neither \(R\) nor \(R'\), contrary to~\eqref{contacts}.

Number the directions of the children of \(r\) from \(1\) to \(t_r\) so that all branches not passing through \(P\), if any, have direction \(1\). For such a branch \(A\) and a branch \(B\) in direction \(j \ne 1\), write \(Q_{A,B}\) for their intersection and put
\[
 Q_j(A) = (Q_{A,B})_{B \text{ in direction } j}.
\]
For distinct indices \(j,j' \ne 1\), no entry of \(Q_j(A)\) occurs in \(Q_{j'}(A)\), since branches in these two directions already meet at \(P\).

\begin{lemma}\label{lem:branch-comparison}
Let \(L,L'\) be distinct branches.
\begin{enumerate}[label=\textup{(\roman*)}]
\item If \(v(L)\) is an ancestor of \(v(L')\), allowing equality, then \(|S_L\setminus S_{L'}| = 1\).
\item If \(P \notin S_L\cup S_{L'}\) and one of \(v(L)\) and \(v(L')\) is an ancestor of the other, allowing equality, then \(Q_j(L) \ne Q_j(L')\) for at most one index \(j \ne 1\).
\item If \(P \notin S_L\cup S_{L'}\), no branch attached to \(v(L)\wedge v(L')\) passes through \(P\).
\end{enumerate}
\end{lemma}

\begin{proof}
Part \textup{(i)} follows from~\eqref{contacts}. For \textup{(ii)}, assume that \(v(L)\) is an ancestor of \(v(L')\). If \(Q_j(L) \ne Q_j(L')\), there is a branch \(B\) in direction \(j\) with \(Q_{L,B} \ne Q_{L',B}\), hence \(Q_{L,B} \in S_L\setminus S_{L'}\). Distinct directions give distinct points, so \textup{(i)} applies.

For \textup{(iii)}, put \(z = v(L)\wedge v(L')\). If a branch \(T\) at \(z\) passed through \(P\), then \(S_T\setminus\{P\} \subseteq S_L\cap S_{L'}\) by \textup{(i)}. Both sets have cardinality \(h(z)\), yet \(R \in S_L\cap S_{L'}\) and \(R \notin S_T\), since \(z \ne r\) and \(T\) meets \(C\) only at \(P\).
\end{proof}

For the chosen pair \((r,P)\), consider the condition that on a general fiber all branches \(A,A'\) avoiding \(P\) satisfy
\begin{equation}\label{eq:small-condition}
 \#\{j \ne 1 \mid Q_j(A) \ne Q_j(A')\} \le 1.
\end{equation}

\begin{proposition}\label{prop:small}
Suppose condition~\eqref{eq:small-condition} holds for the chosen pair \((r,P)\). Then there is a projective small modification \(\mathcal{V}' \to \mathcal{V}\), an isomorphism off \(o\), such that \(\mathcal{V}' \to \Delta\) is flat with normal central fiber. Every singularity of the central fiber is a rational sandwiched surface singularity. Its minimal resolution graph has fewer nodes than \(\Gamma\) and satisfies the inequalities of Theorem~\ref{thm:v8-nodes}.
\end{proposition}

\begin{proof}
\emph{The auxiliary ideal.} If all branches pass through \(P\), let \(I = \mathcal{I}_P \subset \mathcal{O}_W\) be the ideal of the section \(P \subset W\). Its only base point on each fiber is \(P\), of multiplicity one and common to all branches.

Otherwise fix a branch \(A_0\) avoiding \(P\). By~\eqref{eq:small-condition}, at most one index \(j \ne 1\) has \(Q_j(A)\) varying with \(A\). Indeed, two branches differing from \(A_0\) in different directions would differ from each other in both. Since \(t_r \ge 3\), there is at least one \(j \ne 1\) for which \(Q_j(A)\) is independent of \(A\). For each such \(j\) we construct an ideal \(\mathfrak{a}_j\) and take \(I\) to be the product of these ideals.

Take relative coordinates \(X,Y\) centered at \(P\), with \(X = f_{A_0}-f_{A_0}|_P\). Thus \(A_0\) is given by \(X = b(s)\) with \(b(s) = 0\) only at \(s = 0\). Fix an index \(j\) as above. Each branch \(B\) in direction \(j\) passes through \(P\) and is transverse to \(X = 0\) on the central fiber. Hence its equation has the form \(Y = X\psi_B(X,s)\) with \(\psi_B(0,0) = a_j\). The distinct entries of \(Q_j(A_0)\) on a general fiber are \(q_k = (b,b\lambda_k)\), \(1 \le k \le \ell = \ell(j)\), with \(\lambda_k = \psi_B(b(s),s)\) for suitable \(B\). Put
\[
 \mathfrak{a}_j = \left(\prod_{k = 1}^{\ell}(Y-\lambda_k X)\right)+(X-b)(X,Y)^{\ell}.
\]
On each fiber let \(a^{(j)}\) be the multiplicity vector of \(\mathfrak{a}_j\). For every branch \(L\) we claim that
\[
 \begin{gathered}
 \sum_c a^{(j)}_c = 2\ell,\quad \sum_c (a^{(j)}_c)^2 = \ell^2+\ell,\\
 \sum_{c \in S_L}a^{(j)}_c = \ell+\mathbf{1}_{\{L\text{ has direction }j\}}.
 \end{gathered}
\]
For \(s \ne 0\) the ideal equals \((X,Y)^\ell\) at \(P\) and the maximal ideal at each \(q_k\), with no other base points. Thus it is complete. Each branch avoiding \(P\) contains all \(q_k\) by constancy of \(Q_j(A)\). A branch in direction \(j\) contains exactly one \(q_k\) since it meets \(A_0\) only once. The other branches through \(P\) contain none by~\eqref{contacts}.

On the central fiber put \(Z = Y-a_jX\). The ideal becomes
\[
 (Z^{\ell})+X(X,Z)^{\ell} = (Z^{\ell})+(X,Z)^{\ell+1}.
\]
A monomial \(X^uZ^v\) belongs to this ideal precisely when \(\ell u+(\ell+1)v \ge \ell(\ell+1)\). Thus the ideal is a valuation ideal and is complete. At the origin it has order \(\ell\), with weak transform \((X,w^\ell)\) in direction \(j\), where \(w = Z/X\). Blowing up gives \((X/w,w^{\ell-1})\) along the strict transform of \(E_r\) and the unit ideal in the other chart. Thus there are \(\ell\) further centers of multiplicity one, the point whose blowup gives the \(j\)-th child of \(r\), followed by \(\ell-1\) satellite points at the intersections of the strict transform of \(E_r\) with the successive exceptional curves. Only the branches in direction \(j\) pass through the first of these \(\ell\) further centers, and none passes through the satellite points. This proves the formulas.

All \(\ell\) centers are proximate to the origin. For each of them except the last, the next center is the only proximate successor \(c'\) with \(a^{(j)}_{c'} > 0\). The last center has no such successor. By~\eqref{eq:proximity-degree} the line bundle associated with \(\mathfrak{a}_j\) has degree one on the last curve, adjacent to \(E_r\) in direction \(j\), and degree zero on every other exceptional curve.

For distinct \(j,j'\) the supports of \(a^{(j)}\) and \(a^{(j')}\) intersect only at \(P\), so their scalar product is \(\ell(j)\ell(j')\). In either construction of \(I\), additivity of multiplicity vectors and~\eqref{contacts} show that both sums in Lemma~\ref{lem:rees} for \(J_s I_s\) are independent of \(s\). These ideals are complete by Zariski's product theorem and the base locus is finite over \(\Delta\). Thus Lemma~\ref{lem:rees} applies to \(JI\).

\emph{The small modification.} Since \(JI\) becomes invertible on \(\operatorname{Bl}_{JI} W\) and the local rings are domains, \(J\) also becomes invertible. Thus the universal property of the blowup gives a morphism \(\operatorname{Bl}_{JI} W \to \operatorname{Bl}_J W\), projective by the graph embedding. By Lemma~\ref{lem:rees} it restricts to the natural map on each fiber, and the inverse image \(\mathcal{V}'\) of the neighborhood of the origin in the chart~\eqref{fractions} of \(\operatorname{Bl}_J W\) used in Proposition~\ref{prop:plane} is normal and flat over \(\Delta\) with normal fibers.

Blowing up the base points of \(J_s I_s\) gives a common resolution of \(\operatorname{Bl}_{J_s I_s}W_s\) and \(\operatorname{Bl}_{J_s}W_s\). We compare the degrees of the pullbacks of their tautological line bundles on each exceptional curve using~\eqref{eq:proximity-degree}.

For \(s \ne 0\) every center has positive multiplicity for \(J_s\), since the base points of \(I_s\) are among those of \(J_s\). Thus a curve \(G_c\) of degree zero for \(J_s\) has a proximate successor and \(G_c^2 \le -2\). A nontrivial proper birational morphism of smooth surfaces would contract a \((-1)\)-curve by factorization into point blowups. Hence the common resolution is an isomorphism over \(\mathcal{V}_s\), and so is \(\mathcal{V}'_s \to \mathcal{V}_s\).

On the central fiber each branch contributes degree one for \(J_0\) only at its last center. Thus the curves of degree zero are the \(E_v\) and the satellite curves subdividing edges at \(r\), all mapping to \(o\). If \(I = \mathcal{I}_P\), then \(I_0\) contributes degree one on \(E_r\). Otherwise the factors \(\mathfrak{a}_j\) give positive degree to the neighbors of \(E_r\) except in direction \(1\) and the one other direction, if any, in which \(Q_j(A)\) varies.

In the subgraph of curves contracted by the morphism to the blowup of \(J_0I_0\), the vertex \(r\) is either absent or has valency at most two. Each contracted satellite curve has self-intersection \(-2\) and valency at most two. For each remaining original vertex \(v\), let \(-d'_v\) be the self-intersection of its curve on the common resolution and \(t'_v\) its valency in this subgraph. The additional blowups subdivide edges of the original tree and can only decrease the self-intersections of the original curves. Passing to this subgraph cannot increase their valencies. Hence \(d'_v \ge d_v\) and \(t'_v \le t_v\). Thus every connected component is a minimal resolution graph with fewer nodes than \(\Gamma\), and each of its nodes satisfies the required inequality. The singularities are sandwiched since \(\mathcal{V}'_0\) is open in a normal blowup of the plane, and rational by Lipman~\cite[Proposition~(8.1)]{Lipman69} since \(J_0I_0\) is complete.

Hence \(\mathcal{V}' \to \mathcal{V}\) is quasi-finite off \(o\) with fiber of dimension at most one over \(o\). Properness, birationality and normality of \(\mathcal{V}\) give an isomorphism off \(o\), proving smallness.
\end{proof}

\subsection{A pencil of plane curves}\label{sec:pencil}

Suppose that~\eqref{eq:small-condition} fails for the chosen pair \((r,P)\). We construct a pencil of plane curves. To extend the functions in~\eqref{fractions} to the total space of the pencil, we show that on each branch \(L\) the restriction of the equation of a general member divides \(\delta_L\). Lemma~\ref{sets} gives the required orders of vanishing and their sum. On the central plane one of the two tangent lines at the origin varies with the pencil parameter. We use its slope to bound the pole order along \(E_r\) (Proposition~\ref{pencil}).

Choose two branches \(A,A'\) avoiding \(P\) such that \(Q_j(A) \ne Q_j(A')\) for at least two indices \(j \ne 1\). By Lemma~\ref{lem:branch-comparison}\textup{(ii)}, \(v(A),v(A')\) are incomparable. Both lie in direction \(1\), so \(w = v(A)\wedge v(A')\) is a node distinct from \(r\). Put \(k = h(w)\) and let \(L_1,\ldots,L_n\) be the branches attached to \(w\), with \(n \ge 3\). On a general fiber put \(U = \bigcup_i S_{L_i}\).

\begin{lemma}\label{sets}
There are branches \(B,B'\) in distinct directions \(j,j' \ne 1\) such that on each general fiber \(|U| = k+2\), \(P \notin U\), and the following hold.
\begin{enumerate}
\item Both \(S_A \cup S_B\) and \(S_{A'} \cup S_{B'}\) contain \(U \cup \{P\}\).
\item For every branch \(L\),
\[
 |S_L \cap (U \cup \{P\})| = h(v(L) \wedge w)+1.
\]
\end{enumerate}
\end{lemma}

\begin{proof}
\textup{(1)} Consider branches \(T\) avoiding \(P\) with \(v(T)\) on the path from \(r\) to \(w\). These include all \(L_i\) by Lemma~\ref{lem:branch-comparison}\textup{(iii)}. By part \textup{(ii)} of that lemma the tuples of \(T\) differ in at most one direction from those of each of \(A,A'\). Thus \(A,A'\) differ in exactly two directions \(j,j'\), and \(T\) agrees with \(A\) in one and \(A'\) in the other. The choice is the same for all \(T\) by part \textup{(ii)}, since the vertices \(v(T)\) lie on a single path from the root. After interchanging \(j,j'\) if necessary,
\[
 Q_j(T) = Q_j(A'),\quad Q_{j'}(T) = Q_{j'}(A).
\]
Choose \(B,B'\) in directions \(j,j'\) so that \(q = Q_{L_1,B} \ne Q_{A,B}\) and \(q' = Q_{L_1,B'} \ne Q_{A',B'}\). The inequalities persist over the punctured disc since any two intersection sections there either coincide or are disjoint. The distinct points \(q,q'\) belong to every \(S_T\). Since \(S_A\cap S_B = \{Q_{A,B}\}\), we have \(q \notin S_A\), and similarly \(q' \notin S_{A'}\). Lemma~\ref{lem:branch-comparison}\textup{(i)} gives
\[
 S_T\setminus S_A = \{q\},\quad S_T\setminus S_{A'} = \{q'\}.
\]
Thus \(U \subseteq (S_A\cap S_{A'})\cup\{q,q'\}\). Both \(S_{L_1}\cup S_{L_2}\) and the right-hand side have \(k+2\) elements by~\eqref{contacts}. Hence equality holds and \(S_T \subseteq U\) for all such \(T\). Since \(P,q \in S_B\) and \(P,q' \in S_{B'}\), this gives the two inclusions.

\textup{(2)} Write \(S_{L_i} = U\setminus\{u_i\}\). The \(u_i\) are distinct by~\eqref{contacts}. Put \(H = \{u_1,\ldots,u_n\}\), so \(|H| \ge 3\).

The formula holds for the \(L_i\) by construction. For any other branch \(L\), put \(a = h(v(L) \wedge w)\). Then
\[
 |S_L \cap U| - \mathbf{1}_{u_i \in S_L} = |S_L \cap S_{L_i}| = a
\]
for every \(i\). Thus \(S_L\) either contains \(H\) or is disjoint from it, and \(|S_L\cap U|\) is \(a+1\) or \(a\), respectively. We must show that \(H \subseteq S_L\) exactly when \(P \notin S_L\).

If \(a = 1\), then \(L\) has direction different from \(1\), so it passes through \(P\). In this case \(|S_L\cap U| \le 2 < |H|\). If \(a > 1\) and \(L\) passes through \(P\), it lies in direction \(1\) and meets \(B,B'\) only at \(P\). Thus \(S_L\cap U \subseteq S_A\cap S_{A'}\). Since the paths to \(v(A)\) and \(v(A')\) diverge at \(w\), at least one of \(|S_L\cap S_A|,|S_L\cap S_{A'}|\) equals \(a\). Hence \(|S_L\cap U| = a\).

Suppose \(P \notin S_L\). If \(a = k\), then \(|U\setminus H| \le k-1\) forces \(S_L\) to meet \(H\). If \(1 < a < k\), put \(z = v(L)\wedge w\). Take \(T = L\) if \(v(L) = z\). Otherwise \(z\) is a node, so choose a branch \(T\) attached to \(z\). By Lemma~\ref{lem:branch-comparison}\textup{(iii)} applied to \(L,L_1\), \(P \notin S_T\). Thus \(S_T \subseteq U\) by \textup{(1)}. Since \(|S_T| = a+1\), the count above gives \(H \subseteq S_T\). If \(T \ne L\), then \(|S_T\setminus S_L| = 1\) by Lemma~\ref{lem:branch-comparison}\textup{(i)}. Since \(|H| \ge 3\), in all cases \(S_L\) meets \(H\) and hence contains it.
\end{proof}

\begin{proposition}\label{pencil}
If condition~\eqref{eq:small-condition} fails for the chosen pair \((r,P)\), every nonzero restriction to \(V\) of a reflexive \(m\)-canonical form on \(\mathcal{V}\) has order at least \(-m\) along \(E_r\).
\end{proposition}

\begin{proof}
\emph{The map to \(\mathcal{V}\).} In the coordinates of~\eqref{fractions} take the pencil
\[
 F = f_A f_B - p f_{A'} f_{B'}.
\]
Let \(p\) vary in a small disc about a general value. Put \(\mathcal{T} = (F = 0)\) in the space with coordinates \((x,y,s,p)\) and \(Z = \{x = y = s = 0\}\).

For a branch \(L\) write \(F_L = F(x,\varphi_L(x,s),s,p)\). We have
\[
 \operatorname{ord}_x F_L(x,0,p) = h(v(L) \wedge w)+1
\]
for general \(p\). Indeed, for such \(p\) the order of \(F_L\) is the smaller of the orders of the two products restricted to \(L\). For this calculation we assign infinite intersection multiplicity to a branch with itself. If \(L\) has direction \(1\), it meets \(B\) and \(B'\) transversely, and the smaller of its intersection multiplicities with \(A\) and \(A'\) is \(h(v(L) \wedge w)\). In any other direction \(L\) meets both \(A\) and \(A'\) transversely and is transverse to at least one of \(B\) and \(B'\), since their directions are distinct. We choose the parameter disc to avoid \(0,1\) and the finitely many values at which leading terms cancel.

On a general plane fiber \(W_s\), let \(k_c\) count the centers in \(S_L \cap (U \cup \{P\})\) at or above a proper point \(c\) on \(L\). Both products in \(F\) restrict to functions of order at least \(k_c\) there by Lemma~\ref{sets}\textup{(1)}. Indeed, unless the restriction vanishes identically, its order is the sum of the two local intersection multiplicities, counting each shared center at least once. Thus \(F_L\) and \(\delta_L\) both vanish to order at least \(k_c\). By Lemma~\ref{sets}\textup{(2)}, \(\sum_c k_c\) equals the Weierstrass degree of \(F_L\), so the remainder on dividing \(\delta_L\) by \(F_L\) vanishes for general \((s,p)\), hence identically.

Writing \(F = F_L+f_L R_L\) gives \(z_L = -(\delta_L/F_L)R_L\) on \(\mathcal{T}\cap\{f_L \ne 0\}\). This expression is holomorphic on \(\mathcal{T}\) and vanishes on \(Z\), where \(R_L = F_y = 0\).

Let \(a_1\) be the common slope of \(A,A'\) on the central fiber and \(a_B,a_{B'}\) the slopes of \(B,B'\). In the first blowup chart \(y = xt\), write \(F(x,xt,0,p) = x^2G(x,t,p)\). Then
\[
 G(0,t,p) = (1-p)(t-a_1)(t-\zeta(p)), \quad
 \zeta(p) = \frac{a_B-pa_{B'}}{1-p}.
\]
Since \(\zeta'(p) \ne 0\), we may take the parameter disc so that \(\zeta(p)\) differs from the slope of every branch on the central fiber.

Since \(F/(1-p)\) is a monic quadratic polynomial in \(y\), the projection \(\rho\) to the polydisc with coordinates \((x,s,p)\) is finite and \(\rho_*\mathcal{O}_{\mathcal{T}}\) is free with basis \(1,y\). The two simple roots of \(G(0,t,p)\) give distinct roots in \(y\) for \(s = 0\) and small \(x \ne 0\), so \(\mathcal{T}\) is generically reduced and hence reduced by freeness. No component lies in \(f_L = 0\) since \(F_L \ne 0\). By density the extended \(z_L\) satisfy the chart equations. Proposition~\ref{prop:plane} thus gives a morphism \(\Phi\colon \mathcal{T} \to \mathcal{V}\) over \(\Delta\). As the \(z_L\) vanish on \(Z\) and \(F(0,y,0,p) = (1-p)y^2\), we have \(\Phi^{-1}(o) = Z = \rho^{-1}(\{x = s = 0\})\) set-theoretically.

\emph{The order along \(E_r\).} Let \(\sigma \in \omega_{\mathcal{V},o}^{[m]}\) have nonzero restriction \(\sigma_0\) to \(V\). Using \(ds\) and pulling back relative K\"ahler differentials, we obtain a section \(\Phi^*\sigma\) of \((\Omega^2_{\mathcal{T}/\Delta})^{\otimes m}\) off \(Z\).

Define \(\lambda \colon \Omega^2_{\mathcal{T}/\Delta} \to \mathcal{O}_{\mathcal{T}}\) by lifting a local section \(\theta\) to a relative two-form \(\widetilde{\theta}\) in the ambient space and setting
\[
 \widetilde{\theta} \wedge d_{\mathrm{rel}}F
 = \lambda(\theta) dp \wedge dx \wedge dy \pmod{F}.
\]
Here \(s\) is fixed. Two lifts differ modulo \(F\) by \(d_{\mathrm{rel}}F \wedge \gamma\) for a relative one-form \(\gamma\), so \(\lambda\) is well defined. In particular, \(\lambda(dp \wedge dx) = F_y\).

Off \(Z\) write \(\lambda^{\otimes m}(\Phi^*\sigma) = b_0(x,s,p)+y b_1(x,s,p)\) in the basis above. By Hartogs' extension theorem, both coefficients extend across \(x = s = 0\), giving a holomorphic function \(b\) on \(\mathcal{T}\).

The simple root \(\zeta(p)\) gives a solution \(t = \tau(x,p)\) of \(G = 0\) with \(\tau(0,p) = \zeta(p)\). Since \(\zeta'(p) \ne 0\) and no subsequent blowup has center in a direction \(\zeta(p)\), \((x,p) \mapsto (x,\tau(x,p))\) is a local isomorphism onto the resolution near a general point of \(E_r\), with \(x = 0\) mapping to \(E_r\). Its composite with the resolution map is \(\Phi(x,x\tau(x,p),0,p)\) by agreement off \(x = 0\).

On the branch \(s = 0\), \(y = x\tau(x,p)\), we have \(F_y = xG_t(x,\tau(x,p),p)\) with \(G_t\) a unit. Away from \(x = 0\), \(p,x\) are therefore relative coordinates near the branch and \(\Phi^*\sigma = (b/F_y^m)(dp \wedge dx)^{\otimes m}\). Since \(b\) is holomorphic and \(x = 0\) defines \(E_r\) locally, restriction gives \(\operatorname{ord}_{E_r}(\sigma_0) \ge -m\).
\end{proof}

\subsection{The bound on all exceptional curves}

We deduce finite generation from the pole bound~\eqref{eq:v8-pole} by applying Proposition~\ref{prop:v8-poles}.

\begin{proof}[Proof of Theorem~\ref{thm:v8-nodes} and Theorem~\ref{main:node-fg}\textup{(i)}]
We prove~\eqref{eq:v8-pole} by induction on the number of nodes. By Lemma~\ref{lem:node-bound} it suffices to check the bound at the nodes. This settles the case of a graph without nodes.

For each node \(r\), choose a chart rooted at \(r\) by Lemma~\ref{lem:root}. Let \(P\) be the intersection section of two of the \(d_r-t_r-1 \ge 2\) branches attached to \(r\). If~\eqref{eq:small-condition} fails for every chosen pair \((r,P)\), Proposition~\ref{pencil} gives the bound at every node.

Otherwise, choose a pair satisfying~\eqref{eq:small-condition} and let \(\mathcal{V}' \to \mathcal{V}\) be the small modification of Proposition~\ref{prop:small}, with central fiber \(V'\). By smallness and reflexivity, every \(\sigma \in \omega_{\mathcal{V},o}^{[m]}\) with nonzero restriction \(\sigma_0\) extends to \(\mathcal{V}'\). Its restriction to \(V'\) agrees with the pullback of \(\sigma_0\) off the exceptional locus and hence as a rational form.

Since \(V' \to V\) is proper, every divisorial valuation of \(\operatorname{Frac}(\mathcal{O}_{V,o})\) centered at \(o\) has a center on \(V'\). If the center lies in the smooth locus of \(V'\), the family is smooth there by flatness. The pullback of \(\sigma_0\) is therefore regular there and remains regular under point blowups. At each singular point of \(V'\), Proposition~\ref{prop:small} gives a rational surface singularity with fewer nodes satisfying the same inequalities. The induction hypothesis gives the required bound at such a point.

By Proposition~\ref{prop:v8-poles} there is a multiple \(b \ge 2\) of \(q\) such that \(e(I_{jb}(\pi))/(jb)^2 = \lambda_C\) for every \(j \ge 1\). Since \(jbK_V\) is Cartier,~\eqref{eq:finite} gives both~\eqref{eq:node-attainment} and \(D_{jb}(\pi) = 0\). Finite generation follows from Theorem~\ref{thm:fg}. Since \(\omega_{\mathcal{V}}\) is invertible away from \(o\) after shrinking, this proves Theorem~\ref{main:node-fg}\textup{(i)}.
\end{proof}

\section{A counterexample with \texorpdfstring{\(d=t+2\)}{d = t + 2}}
\label{sec:counterexamples}

We construct a homogeneous smoothing of a rational weighted homogeneous surface singularity with a single node satisfying \(d = t+2\). We compute the normalized colength and show that the normalized multiplicity is strictly greater in every degree in which the two terms of~\eqref{eq:single} are defined. This proves the sharpness of the bound in Theorem~\ref{main:node-fg}\textup{(i)}.

\subsection{Valuations of the specialization ideals}\label{sec:valuation}

Suppose that \(m \ge 2\) and \(mK_V\) is Cartier. If a valuation on the central fiber distinguishes the integral closures of \(I_m^j\) and \(I_{jm}\) for some \(j \ge 2\), the normalized multiplicity drops strictly from degree \(m\) to degree \(jm\) (Lemma~\ref{lem:val}). In both examples we compute the valuation from homogeneous sections and use the case \(j = 2\) to rule out finite generation.

In the constructions of Sections~\ref{sec:grid} and~\ref{sec:family} the total space is \(\Spec A\) for a finitely generated positively graded normal \(\mathbb{C}\)-domain \(A\) with \(A_0 = \mathbb{C}\). The smoothing parameter \(\tau\) has degree one, so the smoothing has negative weight in Pinkham's convention~\cite[(1.12), p.~10]{Pinkham74}. We write \(\tau = u\) in the first construction and \(\tau = s\) in the second. In each case, choose a smoothing arc inducing the analytic smoothing defined by \(\tau\) at the vertex, as in Section~\ref{sec:component-invariants}.

Put \(B = A_{A_+}\), \(R_0 = B/(\tau)\) and \(M_m = \omega_B^{[m]}\). Write \(\rho_m\) also for specialization over \(B\). Passage to the analytic local ring at the vertex is faithfully flat and preserves the residue field. The description by \(\Ext\) gives compatibility of canonical modules with this base change. Formation of duals and images commutes with flat base change for these finite modules. Thus reflexive powers, their products and specialization images pass to the corresponding analytic modules. In particular the blowups of the respective reflexive powers have isomorphic closed fibers.

Let \(\nu\) be an integer-valued valuation of \(\operatorname{Frac} R_0\) centered at the vertex. Fix a rational two-form \(\eta\) generating the canonical module of the central fiber at its generic point. For \(m \ge 1\) put
\[
 a_m(\nu) = \min\{\nu(f) \mid 0 \ne f\eta^{\otimes m} \in \im\rho_m\}.
\]
The minimum is attained by a nonzero image of one of the members of any finite homogeneous generating set of \(\omega_A^{[m]}\), since the denominators inverted at the vertex have value zero. If \(q\) is the Cartier index of the central fiber, \(\omega_{R_0}^{[q]}\) is free of rank one by faithful flatness. Choose a generator \(e_q\). For \(q \mid m\) denote the ideal obtained using \(e_m = e_q^{m/q}\) by \(I_m^{\mathrm{alg}}\). Its analytic extension is \(I_m\). We have
\begin{equation}\label{eq:frame-shift}
 \nu(I_m^{\mathrm{alg}}) = a_m(\nu)-\frac{m}{q}\nu(e_q/\eta^{\otimes q}).
\end{equation}

\begin{lemma}\label{lem:val}
Let \(\mathcal{C}\) be any smoothing component containing the image of the chosen arc.
\begin{enumerate}[label=\textup{(\roman*)}]
\item If \(m \ge 2\), \(q \mid m\) and \(a_{jm}(\nu) < ja_m(\nu)\) for some \(j \ge 2\), then
\[
 \lambda_{\mathcal{C}} \le \frac{e(I_{jm})}{(jm)^2} < \frac{e(I_m)}{m^2}.
\]
\item Suppose \(a_m(\nu) = m\theta+1\) for all sufficiently large multiples of a fixed positive integer. Then \textup{(i)} applies with \(j = 2\) in all sufficiently large common multiples of this integer and \(q\). In particular \(e(I_m)/m^2 > \lambda_{\mathcal{C}}\) for every \(m \ge 2\) divisible by \(q\).
\end{enumerate}
\end{lemma}

\begin{proof}
By~\eqref{eq:frame-shift} the hypothesis in \textup{(i)} gives an element of \(I_{jm}^{\mathrm{alg}}\) of value less than \(\nu((I_m^{\mathrm{alg}})^j)\). It is not integral over \((I_m^{\mathrm{alg}})^j\). This remains true after analytification. Indeed an integral equation for an element \(x\) over an ideal \(J\) amounts to \(x^n \in \sum_{i = 1}^n J^ix^{n-i}\) for some \(n\), and this membership descends by faithful flatness. Hence \(\overline{I_m^j} \subsetneq \overline{I_{jm}}\). On a common principalization put \(U=jT_m-T_{jm}\). The inclusion gives \(U\ge0\), and strictness gives \(U\ne0\) by the valuative criterion. By Proposition~\ref{prop:graph},
\[
 j^2 e(I_m)-e(I_{jm})=-2T_{jm}\cdot U-U^2>0,
\]
since \(-T_{jm}\) is relatively nef and the exceptional intersection form is negative definite. The lower bound follows from~\eqref{eq:finite} in degree \(jm\), since \(D_{jm} \ge 0\).

In \textup{(ii)} we have \(a_{2m}(\nu) = 2m\theta+1 < 2a_m(\nu)\) in the indicated degrees. If the normalized multiplicity attained its limit in any degree divisible by \(q\) and at least two, it would have the same value in all multiples by Theorem~\ref{thm:fg} and~\eqref{eq:finite}. Taking a sufficiently large common multiple contradicts \textup{(i)}.
\end{proof}

\subsubsection*{Restriction of homogeneous forms}

Put \(T = \operatorname{Proj} A\). In each construction \(\Spec A\) is smooth away from the vertex, \((\tau = 0)\) is a reduced irreducible divisor on \(\Spec A\), and some \(w \in A_1\) is nonzero at its generic point. Let \(H\) be the prime divisor cut out by \(\tau\) on \(T\). Choose a rational two-form \(\xi\) on \(T\) with divisor \(K_T\) and put \(\Omega = (d\tau/\tau)\wedge\xi\). Every rational \(m\)-canonical form of weight \(k\) on \(\Spec A\) can be written as \(\tau^k b\Omega^{\otimes m}\) with \(b \in \mathbb{C}(T)\). For \(m \ge 0\) and \(b \ne 0\), it belongs to \(\omega_A^{[m]}\) if and only if
\begin{equation}\label{eq:fg-section}
 \divr_T(b)+mK_T+kH \ge 0.
\end{equation}
For \(m = 1\) this is Watanabe's formula~\cite[(1.3)--(1.5) and Theorem~2.8]{Watanabe81} with integral divisor \(H\).

Indeed, over \(T\setminus H\) the coordinate \(\tau\) identifies \(\Spec A_\tau\) with \((T\setminus H)\times\mathbb{G}_m\). At the generic point of \(H\) we use \(A_w = (A_w)_0[w,w^{-1}]\) and the local equation \(z = \tau/w\). Since \((dz/z)\wedge\xi = 0\), we have \(\Omega = (dw/w)\wedge\xi\), giving~\eqref{eq:fg-section} there as well. These checks suffice by reflexivity and the invariance of the divisor of a homogeneous form. The identification respects products.

The only singularities of \(T\) are quotient surface singularities. Indeed, for \(0 \ne f \in A_n\), \(n > 0\), the chart \(D_+(f)\) is the quotient of \(f = 1\) by the \(n\)-th roots of unity. The hypersurface \(f = 1\) is smooth since the Euler vector field takes \(f\) to \(nf\), and its invariant ring is \((A_f)_0\). In particular \(K_T\) and \(H\) are \(\mathbb{Q}\)-Cartier.

Let \(\psi\colon Y \to T\) be a birational morphism from a smooth projective surface. Write \(H'\) for the strict transform of \(H\). At a smooth point \(p\) of \(H'\) choose local parameters \(x_1,x_2\) on \(Y\) such that \(H' = (x_2 = 0)\). Write \(\xi = \varphi dx_1\wedge dx_2\) and \(u_0 = \tau/x_2\). At the generic point of the central fiber \(u_0\) is a unit, since \(u_0/w = z/x_2\) is a unit at the generic point of \(H'\). Its residue \(\zeta\) has weight one and \(\operatorname{Frac} R_0 = \mathbb{C}(H')(\zeta)\) by the chart \(A_w\) above. Take \(\eta = (d\zeta/\zeta)\wedge d(x_1|_{H'})\).

For a form \(\tau^k b\Omega^{\otimes m}\) satisfying~\eqref{eq:fg-section}, the coefficient of its specialization in the frame \(\eta^{\otimes m}\) is
\begin{equation}\label{eq:boundary-restriction}
 \zeta^{k-m}(x_2^k b\varphi^m)|_{H'} .
\end{equation}
Indeed \(\Omega = d\tau\wedge u_0^{-1}\varphi(du_0/u_0)\wedge dx_1\). Adjunction at the generic point gives~\eqref{eq:boundary-restriction}. The coefficient is nonzero precisely when the effective divisor
\[
 E = \divr_Y(b)+\psi^*(mK_T+kH)
\]
does not contain \(H'\). Here and below \(K_Y = \divr_Y(\xi)\) whenever a representative is needed.

For a positive integer \(r\) take the Gauss valuation
\begin{equation}\label{eq:gauss}
 \nu_{p,r}\left(\sum_i \zeta^i f_i\right) = \min_{f_i \ne 0}\{i+r\operatorname{ord}_p f_i\},\quad f_i \in \mathbb{C}(H').
\end{equation}
This defines a valuation of the fraction field by multiplicativity on Laurent polynomials. To see multiplicativity, take in each factor the least exponent attaining the minimum. We check the center in each application. For a nonzero specialization, put
\begin{equation}\label{eq:gauss-bound}
 v_m(k,b) = k-m+r\operatorname{ord}_p((x_2^k b\varphi^m)|_{H'}).
\end{equation}
Then \(a_m(\nu_{p,r})\) is the minimum of these numbers. The order in~\eqref{eq:gauss-bound} is the coefficient at \(p\) of the restriction to \(H'\) of
\[
 E-\left(\psi^*(mK_T+kH)-mK_Y-kH'\right).
\]
This follows by taking the divisor of \(x_2^k b\varphi^m\) near \(p\). It also applies to homogeneous functions when \(m = 0\). We will use the following comparison to estimate the coefficients of \(E\).

\begin{lemma}\label{lem:nef-approx}
On a smooth projective surface let \(\Sigma\) be a set of irreducible curves with negative definite intersection matrix. Suppose \(E\) is an effective \(\mathbb{Q}\)-divisor numerically equivalent to \(P+N\), where \(P\) is orthogonal to the curves of \(\Sigma\) and \(N\) is supported on them. Then \(E \ge N\).
\end{lemma}

\begin{proof}
Write \(E-N = E_+-E_-\), where \(E_+\) and \(E_-\) are effective and have no common component. If \(E_- \ne 0\), then \(E_-\) is supported on \(\Sigma\), so \(0 = P\cdot E_- = E_+\cdot E_- - E_-^2 > 0\), a contradiction.
\end{proof}

\subsubsection*{The Milnor number of a homogeneous smoothing}

In both examples the affine fiber \((\tau = 1)\) has the homotopy type of the local Milnor fiber. To see this, choose homogeneous affine coordinates \(x_i\) of positive weights \(w_i\) including \(\tau\). For a common multiple \(l\) of the weights put \(\Phi = \sum_i |x_i|^{2l/w_i}\). The weighted radial vector field on the punctured central fiber has positive derivative on both \(\Phi\) and the squared Euclidean norm. The same holds for their convex combinations. The boundaries at a fixed small positive level form a compact family away from the vertex and remain transverse to all sufficiently small nearby fibers. Thus they give diffeomorphic local fibers by the isotopy theorem.

Weighted scaling identifies the local fiber over \(\tau = s\) cut out by \(\Phi \le \epsilon\) with the sublevel \(\Phi \le \epsilon |s|^{-2l}\) on \((\tau = 1)\). The same transversality therefore excludes critical points on every sufficiently large level of the latter fiber. Properness of \(\Phi\) gives the homotopy equivalence. Consequently, by the Betti number calculation in the proof of Theorem~\ref{thm:component-lengths}, the Milnor number is the Euler characteristic of the affine fiber minus one.

\subsection{A construction of homogeneous smoothings}

Let \(Y\) be a smooth projective rational surface and \(C\) a smooth rational curve on \(Y\) with \(C^2 = e > 0\). We construct a homogeneous smoothing from the \(\mathbb{Q}\)-divisor \(D\) in~\eqref{eq:grid-polar}. Restriction of sections of \(\mathcal{O}_Y(\lfloor nD\rfloor)\) to \(C\) gives the graded coordinate ring of the central fiber (Lemma~\ref{lem:grid-lift}). The self-intersection \(e\) and the coefficients \(h_U\) determine the minimal resolution graph of the singularity at the vertex of the central fiber (Proposition~\ref{prop:grid-smoothing}).

Assume that \(|C|\) is base point free and defines a birational morphism onto its image. Let \(Z\) consist of \(t \ge 3\) disjoint chains \(U+E_U\) of smooth rational curves, with \(U^2 = -b_U \le -2\) and \(E_U\) absent or a \((-2)\)-curve. Suppose that \(C\) meets each chain transversely in one point \(p_U\) on \(U\) away from \(E_U\) and that every irreducible curve \(E\) not contained in \(Z\) with \(C\cdot E = 0\) meets \(Z\). Index the chains by their first components \(U \in \mathcal{L}\), set \(E_U = 0\) for an absent component and \(\epsilon_U = 0\) or \(1\) according as \(E_U\) is absent or present. Put
\begin{equation}\label{eq:grid-polar}
 h_U = \frac{1}{b_U-\epsilon_U/2},\quad
 D = C+\sum_{U \in \mathcal{L}}h_U(U+E_U/2).
\end{equation}
Choose a divisor \(C_0\) of degree \(e\) on \(C\) and an isomorphism \(\mathcal{O}_C(C) \simeq \mathcal{O}_C(C_0)\). Set
\[
 \Delta = C_0+\sum_{U \in \mathcal{L}}h_U p_U,\quad R(\Delta) = \bigoplus_{n \ge 0}H^0(C,\mathcal{O}_C(\lfloor n\Delta\rfloor)).
\]
We apply Pinkham's construction of negative-weight smoothings~\cite[Theorem~6.7]{Pinkham78} to \(D\).

Let \(B_n = \lfloor nD\rfloor\), \(A = \bigoplus_{n \ge 0}H^0(Y,B_n)\tau^n\), with sections viewed as rational functions. The element \(\tau \in A_1\) corresponds to the section defining \(C\).

\begin{lemma}\label{lem:grid-lift}
For \(n \ge 0\) we have \(H^1(Y,B_n) = 0\), and restriction induces \(A/(\tau) \simeq R(\Delta)\) as graded rings.
\end{lemma}

\begin{proof}
The chosen isomorphism identifies \(\mathcal{O}_C(B_n)\) with \(\mathcal{O}_C(\lfloor n\Delta\rfloor)\) compatibly with products.

For \(n \ge 1\) we compare \(B_{n-1}\) and \(B_n-C\) on each chain using Pinkham's restriction argument~\cite[Lemmas~6.8--6.9 and the proof of Proposition~6.10]{Pinkham78}. For a chain consisting of a single curve \(U\) with \(U^2 = -b\), the coefficient of \(U\) increases by one if \(b\) divides \(n\) and is unchanged otherwise. In the former case \((B_n-C)\cdot U = n-1-b(n/b) = -1\).

On a chain of length two put \(b = b_U\), \(q = 2b-1\). The coefficients in \(B_n\) are \(\lfloor 2n/q\rfloor\) and \(\lfloor n/q\rfloor\). Let \(l = \lfloor n/q\rfloor\). If \(n = lq+b\), add \(U\) alone. Then \((B_n-C)\cdot U = n-1-b(2l+1)+l = -1\). If \(n = lq\), add \(E_U\) first and then \(U\). We have \((B_{n-1}+E_U)\cdot E_U = (2l-1)-2l = -1\) and \((B_n-C)\cdot U = n-1-2bl+l = -1\). In all other cases both coefficients are unchanged. At each step the quotient sheaf is \(\mathcal{O}_{\mathbb{P}^1}(-1)\) on the added curve. Thus \(\mathcal{O}_Y(B_{n-1}) \subseteq \mathcal{O}_Y(B_n-C)\) induces isomorphisms on \(H^0\) and \(H^1\).

Since \(Y\) is rational, \(H^1(Y,\mathcal{O}_Y) = 0\). The restriction sequence for \(C\) and the inequality \(\deg\lfloor n\Delta\rfloor \ge en\) give both assertions by induction.
\end{proof}

\begin{proposition}\label{prop:grid-smoothing}\leavevmode
\begin{enumerate}[label=\textup{(\roman*)}]
\item The divisor \(D\) defines a birational morphism \(\psi\colon Y \to T = \operatorname{Proj} A\) with exceptional locus \(Z\). We have \(D = \psi^*H\) for the ample \(\mathbb{Q}\)-Cartier divisor \(H = \psi(C)\).
\item The map \(\tau\colon \Spec A \to \mathbb{A}^1\) is a homogeneous smoothing of negative weight with central fiber \(\Spec R(\Delta)\) and nonzero fibers isomorphic to \(T\setminus H\). The vertex of \(\Spec R(\Delta)\) is a rational surface singularity whose minimal resolution graph has central weight \(-e-t\) and arms given by the negative continued fractions of \(1/(1-h_U)\).
\end{enumerate}
\end{proposition}

\begin{proof}
\textup{(i)} By~\eqref{eq:grid-polar}, \(D\) has degree zero on each component of \(Z\) and positive degree on every other curve. Indeed \(C\) is nef and every other curve orthogonal to \(C\) meets \(Z\). Take \(n > 0\) clearing the denominators of \(D\). By Lemma~\ref{lem:grid-lift}, restriction to \(C\) is surjective and \(\mathcal{O}_C(nD)\) is generated by its sections. A section of \(\mathcal{O}_Y(nD)\) nonzero at \(p_U\) vanishes nowhere on \(U+E_U\) since \(nD\) has degree zero on each component. The section \(\tau^n\) is nonzero outside \(C\cup Z\). Hence \(|nD|\) is base point free. The subsystem \(n(D-C)+|nC|\) gives a birational map.

The Stein factorization of the morphism defined by \(|nD|\) gives a birational morphism \(\psi\colon Y \to T\) to a normal projective surface contracting precisely \(Z\). Since \(nD\) is linearly equivalent to the pullback of an ample Cartier divisor, its pushforward \(nH\) is ample Cartier. Orthogonality to the chains gives \(D = \psi^*H\).

Pulling back effective divisors \(\divr(f)+jH\) and rounding down gives \(H^0(T,jH) \subseteq H^0(Y,B_j)\). Pushing forward gives the reverse inclusion. Thus \(A\) is the section ring of \(H\). It is the intersection of \(\mathbb{C}(T)[\tau]\) with the valuation rings of the Gauss valuations extending \(\operatorname{ord}_G\) with \(\tau\) of value \(\operatorname{ord}_G H\), for all prime divisors \(G\) on \(T\). Hence \(A\) is normal.

Take \(r > 0\) sufficiently divisible so that \(rH\) is very ample. By Serre's finiteness theorem~\cite[Chapter~III, number~65, Propositions~6 and~7]{SerreFAC} applied to \(\mathcal{O}_T(aH)\), the module \(\bigoplus_{j \ge 0} A_{jr+a}\) is finite over the algebra generated by \(A_r\) for \(0 \le a < r\). Thus \(A\) is finitely generated and \(\operatorname{Proj} A = \operatorname{Proj} A^{(r)} = T\).

\textup{(ii)} The ring \(A\) is flat over \(\mathbb{C}[\tau]\) since it is torsion free as a \(\mathbb{C}[\tau]\)-module. Since \(\deg \tau = 1\), inverting \(\tau\) gives the coordinate ring of \((T\setminus H)\times\mathbb{G}_m\). The complement \(T\setminus H\) is smooth since all contracted chains meet \(C\). By Lemma~\ref{lem:grid-lift}, \(A/(\tau) = R(\Delta)\). The valuation argument on \(C\) gives normality of \(R(\Delta)\), and \(R(\Delta)_1 \ne 0\) since \(\deg\lfloor\Delta\rfloor = e\).

The degree-one rational functions used here and in Pinkham's presentation~\cite{Pinkham77} differ by a factor in \(\mathbb{C}(C)^*\). By the uniqueness in Demazure's theorem~\cite{Demazure} (see also~\cite[p.~203]{Watanabe81}), the two divisors therefore differ by an integral principal divisor. Since \(\Delta = (C_0+\sum_U p_U)-\sum_U(1-h_U)p_U\), the central weight is \(-\deg\lceil\Delta\rceil = -e-t\). By Orlik and Wagreich~\cite[(2.5.2) and (2.6.1)]{OrlikWagreich}, the negatives of the arm weights starting at the central curve give the negative continued fraction of \(1/(1-h_U)\). All weights are at most \(-2\). Finally, \(\deg\lfloor n\Delta\rfloor \ge en\) for every \(n \ge 0\), so \(p_g = 0\) by Pinkham's formula~\cite{Pinkham77} (see also~\cite[Theorem~2.3]{Okuma21}).
\end{proof}

In particular, \(\Spec A\) is smooth off the vertex by flatness and smoothness of the fibers there. Since \(R(\Delta)_1 \ne 0\), the hypotheses of~\eqref{eq:fg-section} hold.

\subsection{A counterexample with \texorpdfstring{\((d,t) = (12,10)\)}{(d,t) = (12,10)}}\label{sec:grid}

We use five fibers of each ruling of \(\mathbb{P}^1\times\mathbb{P}^1\). To apply Lemma~\ref{lem:val}\textup{(ii)}, we show that \(a_m(\nu) = -121m/59+1\) for a valuation \(\nu\) centered at the vertex and all sufficiently large multiples \(m\) of a fixed positive integer (Proposition~\ref{prop:grid-order}). For a form of canonical degree \(m\) and weight \(k\) with nonzero specialization, intersection numbers give a valuation strictly greater than \(-121m/59\) unless \(k/m = -76/177\). At this ratio the period on a cycle of four rational curves forces the residual divisor to contain a component of the cycle. This gives the same strict inequality at the point where that component meets the diagonal. To attain the resulting integral bound, we construct a divisor whose restriction to the diagonal has a simple zero there.

\begin{theorem}\label{thm:grid}
There is a homogeneous smoothing \(\pi\) of negative weight of a rational weighted homogeneous surface singularity with \((d,t) = (12,10)\) for which
\[
 \frac{e(I_m(\pi))}{m^2} > \frac{878}{5047} = \frac{\delta_m(\mathcal{C})}{\binom{m}{2}}
 \quad (m \ge 2,\quad mK_V \text{ Cartier}),
\]
where \(\mathcal{C}\) is any smoothing component containing the image of an arc inducing \(\pi\). Thus \(D_m > 0\) for every \(m \ge 1\), and the local canonical algebra of the total space is not finitely generated.
\end{theorem}

\subsubsection*{The surface and the boundary divisor}

We blow up intersections of the ten fibers so that their strict transforms belong to disjoint chains of rational curves. These chains and the strict transform of the diagonal satisfy the hypotheses of Proposition~\ref{prop:grid-smoothing}.

Let \(Q = \mathbb{P}^1_x \times \mathbb{P}^1_y\), with diagonal \(C\). Take the ten fibers \(L_i = (x = a_i)\) and \(M_j = (y = b_j)\), where
\[
 (a_1,\dotsc,a_5) = (1,2,3/2,3,4),\quad
 (b_1,\dotsc,b_5) = (5,6,7,8,9).
\]

Write \(\mathcal{L}\) for the set of these fibers. Their twenty-five intersections lie off \(C\). We use the same notation for each curve and its strict transforms. Distinguish five of the intersections by the arrows
\begin{equation}\label{eq:grid-arrows}
 L_1 \to M_1 \to L_2 \to M_2 \to L_1,\quad L_3 \to M_1.
\end{equation}
Let \(\vec{G}\) have vertex set \(\mathcal{L}\) and the five arrows in~\eqref{eq:grid-arrows}. Write \(\mathcal{G}\) for the underlying undirected graph and \(U \sim_{\mathcal{G}} V\) for adjacency in \(\mathcal{G}\). Blow up the twenty intersections \(L_i\cap M_j\) with \(L_i \not\sim_{\mathcal{G}} M_j\) to obtain \(X\). The first four arrows give a cycle \(\Gamma\) on \(X\) with components \(L_1,M_1,L_2,M_2\). The intersection of \(L_3\) with \(M_1\) accounts for the distinct coefficients of \(M_1\) and \(M_2\) in the nef divisor \(P\) defined below.

Blow up the five remaining intersections to obtain \(Y_0\). Then
\[
 2K_{Y_0}-C+\sum_{U \in \mathcal{L}} U \sim 0.
\]
Indeed, on \(Q\) the three terms have bidegrees \((-4,-4)\), \((-1,-1)\) and \((5,5)\), and each blowup separates two fibers.

For each arrow \(U \to V\), blow up once more at the point where the exceptional curve over \(U\cap V\) meets the strict transform of \(V\). Denote the composite \(Y \to Y_0 \to X\) by \(\rho\).

On \(Y\) the curves over \(U\cap V\) occur in the order \(U,E_U,F_{UV},V\), with \(E_U\) and \(F_{UV}\) the strict transforms of the first and second exceptional curves. Each vertex is the source of at most one arrow. Write \(\operatorname{indeg}_{\vec{G}}(U)\) for the number of arrows ending at \(U\). Put \(E_U = 0\) if there is no outgoing arrow. The chains \(U+E_U\) are disjoint, \(U^2 = -b_U\) with \(b_U = 5+\operatorname{indeg}_{\vec{G}}(U)\), and \(E_U^2 = -2\) when \(E_U \ne 0\).

Put \(Z = \sum_U(U+E_U)\) and \(\tau = u\). Since \(C\) is the pullback of the diagonal, \(C^2 = 2\) and the curves orthogonal to \(C\) are precisely the exceptional curves of \(Y \to Q\). Each such curve not contained in \(Z\) meets \(Z\). Proposition~\ref{prop:grid-smoothing} therefore gives a smoothing with \((d,t) = (12,10)\). Let \(\psi\colon Y \to T\) be the contraction of \(Z\) in that proposition and put \(H = \psi(C)\). The fractions \(1/(1-h_U)\) defining the arms of the resolution graph are \(11/9\) three times, \(9/7\) once, \(13/11\) once and \(5/4\) five times.

\subsubsection*{The normalized colength}

The nonzero fiber is \(Y\setminus(C\cup Z)\). The surface \(Y\) is obtained by thirty blowups of \(Q\), and \(C+Z\) is a tree of sixteen smooth rational curves. Thus the Euler characteristic of the fiber is \(4+30-17 = 17\), and \(\mu_{\mathcal{C}} = 16\) by Section~\ref{sec:valuation}.

On the minimal resolution \(f\colon\widetilde{V} \to V\) of the central singularity put \(\kappa = f^*K_V-K_{\widetilde{V}}\). The arms corresponding to \(11/9,9/7,13/11\) have lengths \(5,4,6\), respectively. Each ends in a \((-3)\)-curve preceded by \((-2)\)-curves. The five other arms each consist of four \((-2)\)-curves. Thus \(N_{\mathrm{exc}}(V) = 46\). Let \(x\) denote the coefficient of \(\kappa\) at the center. On an arm of length \(l\) ending in a \((-3)\)-curve the coefficient at distance \(i\) is \(x+i(1-2x)/(2l+1)\), by adjunction. On each remaining arm it is \(x(1-i/5)\). The equation at the center becomes
\[
 12x-3\frac{9x+1}{11}-\frac{7x+1}{9}-\frac{11x+1}{13}-5\frac{4x}{5} = 10.
\]
Hence \(x = 13463/5047\). Intersecting with \(K_{\widetilde{V}}\) gives
\[
 -\kappa^2 = 10x+3\frac{x+5}{11}+\frac{x+4}{9}+\frac{x+6}{13} = \frac{152288}{5047}.
\]
By~\eqref{eq:component-rational-milnor},
\begin{equation}\label{eq:grid-colength}
 \lambda_{\mathcal{C}} = 16-46+\frac{152288}{5047} = \frac{878}{5047}.
\end{equation}

\subsubsection*{The Zariski decomposition}

Put \(F = F_{L_1M_1}\). We determine the value \(\lambda_*\) at which the coefficient of \(F\) vanishes in the decomposition of \(\psi^*(K_T+\lambda H)\) below. We will use the decomposition for \(k/m \ne \lambda_*\) and the period on \(\Gamma\) for \(k/m = \lambda_*\).

To determine the positive part, choose \(P = C+\sum_{U \in \mathcal{L}}z_U U\) on \(X\) so that \(P\cdot U = 0\) for all \(U \in \mathcal{L}\). Since \(U^2 = -(5-\deg_{\mathcal{G}} U)\) on \(X\), these conditions are
\begin{equation}\label{eq:grid-null}
 (5-\deg_{\mathcal{G}} U)z_U-\sum_{V \sim_{\mathcal{G}} U}z_V = 1.
\end{equation}
Writing \(r_i = z_{L_i}\) and \(c_j = z_{M_j}\), we obtain
\begin{align*}
 25(r_1,r_2,r_3,r_4,r_5) &= (43,43,23,5,5),\\
 25(c_1,c_2,c_3,c_4,c_5) &= (67,37,5,5,5).
\end{align*}
The intersection matrix of the ten curves is negative definite. Indeed, as in Mumford's proof~\cite[Part~I, p.~6]{Mumford61}, multiply it on both sides by the diagonal matrix with entries \(z_U > 0\). The resulting matrix has nonnegative off-diagonal entries and row sums \(-z_U < 0\), so its negative is strictly diagonally dominant with positive diagonal. Since \(C\) is nef, \(z_U > 0\) and \(P\cdot U = 0\) for every \(U\), the divisor \(P\) is nef. It is big since
\[
 P^2 = P\cdot C = 2+\sum_U z_U = 288/25.
\]
\begin{proposition}\label{prop:grid-zariski}
For rational \(\lambda\) put \(\varepsilon = \lambda+1/2\). There is a \(\mathbb{Q}\)-divisor \(N(\lambda)\) supported on the strict transforms of the ten fibers and the exceptional curves of \(\rho\) such that
\begin{equation}\label{eq:grid-decomp}
 \psi^*(K_T+\lambda H) \sim_{\mathbb{Q}} \varepsilon\rho^*P+N(\lambda).
\end{equation}
The coefficient of \(F\) in \(N(\lambda)\) is \(1/2-(177/25)\varepsilon\). It vanishes at \(\lambda_* = -76/177\). At this value \(N(\lambda_*)\) is effective and~\eqref{eq:grid-decomp} is the Zariski decomposition up to \(\mathbb{Q}\)-linear equivalence.
\end{proposition}

\begin{proof}
By adjunction and orthogonality to the contracted chains,
\[
 \psi^*(K_T+\lambda H) = K_Y+\lambda C+\sum_U w_U(U+E_U/2),\quad
 w_U = \frac{b_U-2+\lambda}{b_U-\epsilon_U/2},
\]
where the canonical divisors are chosen compatibly. Over each \(U\cap V\) with \(U \to V\), only \(V\) among the ten fibers passes through the center of the last blowup. Pulling back the relation on \(Y_0\) gives
\[
 K_Y-\tfrac12 C+\tfrac12\sum_U U
 \sim_{\mathbb{Q}} \tfrac12\sum_{U \to V}F_{UV}.
\]
For each arrow \(U \to V\), the coefficients of \(E_U,F_{UV}\) in \(\rho^*P\) are \(z_U+z_V,z_U+2z_V\), respectively. Thus~\eqref{eq:grid-decomp} holds with the coefficients of \(U,E_U,F_{UV}\) in \(N(\lambda)\) given respectively by
\[
 w_U-1/2-\varepsilon z_U,\quad
 w_U/2-\varepsilon(z_U+z_V),\quad
 1/2-\varepsilon(z_U+2z_V).
\]
For the five isolated vertices \(w_U = (3+\lambda)/5\) and \(z_U = 1/5\), so their coefficients vanish. Since \(z_{L_1}+2z_{M_1} = (43+2\cdot67)/25 = 177/25\), the coefficient of \(F\) vanishes at
\[
 \lambda_* = -76/177,\quad \varepsilon_* = 25/354.
\]
The table gives the coefficients of \(N(\lambda_*)\) on the curves \(U,E_U,F_{UV}\) for the five arrows.
\[
\begin{array}{c|ccc}
 U \to V&U&E_U&F_{UV}\\
\hline
 L_1 \to M_1&18/649&9/649&0\\
 M_1 \to L_2&32/2301&94/2301&4/59\\
 L_2 \to M_2&18/649&64/649&10/59\\
 M_2 \to L_1&29/649&64/649&9/59\\
 L_3 \to M_1&10/1593&50/1593&10/177
\end{array}
\]
Thus \(N(\lambda_*)\) is effective.

The intersection matrix of the ten strict transforms and the exceptional curves of \(\rho\) is negative definite. Indeed, replacing the strict transforms by total transforms gives the orthogonal sum of the negative definite form on \(X\) computed above and the intersection form on the lattice generated by the exceptional curves of \(\rho\). Since \(\rho^*P\) is nef and orthogonal to all twenty curves, the asserted decomposition follows.
\end{proof}

\subsubsection*{The period on the cycle}

We compute the class of \(\mathcal{O}_\Gamma(25P)\) in \(\operatorname{Pic}^0(\Gamma)\) and show that every divisor in \(|25lP|\) contains \(\Gamma\) for \(l \ge 1\) (Proposition~\ref{prop:grid-period}).

Fix an orientation of \(\Gamma \subset X\). A line bundle of multidegree zero is trivial on each component. The product of its gluing constants at the nodes in the chosen orientation is independent of the trivializations. This \emph{period} identifies \(\operatorname{Pic}^0(\Gamma)\) with \(\mathbb{C}^*\) as in Gross--Hacking--Keel~\cite[proof of Lemma~2.1(1)]{GHKCycle}. Reversing the orientation inverts the period.

\begin{proposition}\label{prop:grid-period}
For one orientation of \(\Gamma\), the period of \(\mathcal{O}_\Gamma(25P)\) is \(3^{30}\). For every positive integer \(l\), each divisor in \(|25lP|\) contains \(\Gamma\). In particular, \(P\) is not semiample.
\end{proposition}

\begin{proof}
Let \(\sigma\colon X \to Q\) be the blowup, with exceptional curves \(B_{ij}\). Since \(25\sum_i r_i = 25\sum_j c_j = 119\), one has
\[
 \mathcal{O}_X(25P) \simeq
 \sigma^*\mathcal{O}_Q(144,144) \otimes
 \mathcal{O}_X\left(-\sum_{L_i \not\sim_{\mathcal{G}} M_j}25(r_i+c_j)B_{ij}\right).
\]
The blowup is an isomorphism near the four nodes of \(\Gamma \subset X\). In the standard trivialization of \(\mathcal{O}_Q(144,144)\) on the affine chart with coordinates \(x,y\), consider the following sections on \(M_j\) and \(L_i\), respectively, for \(i,j \in \{1,2\}\).
\[
 f_j(x) = \prod_{i \colon L_i \not\sim_{\mathcal{G}} M_j}(x-a_i)^{25(r_i+c_j)},\quad
 g_i(y) = \prod_{j \colon L_i \not\sim_{\mathcal{G}} M_j}(y-b_j)^{25(r_i+c_j)}.
\]
By~\eqref{eq:grid-null} these polynomials have degree \(144\), and their zeros give exactly the divisors subtracted on the respective fibers. They therefore trivialize \(\mathcal{O}_X(25P)\) on the four components. Since \(r_1 = r_2\) and the index sets for \(g_1\) and \(g_2\) agree, \(g_1 = g_2\). Thus the contributions from \(L_1\) and \(L_2\) cancel. For one orientation the period is
\begin{align*}
 \frac{f_1(a_1)f_2(a_2)}{f_1(a_2)f_2(a_1)}
 &= \prod_{i = 4}^5\left(\frac{a_1-a_i}{a_2-a_i}\right)^{30}
 \left(\frac{a_1-a_3}{a_2-a_3}\right)^{-60}\\
 &= \left(2\cdot\frac32\right)^{30}(-1)^{-60} = 3^{30}.
\end{align*}
Here \(30 = 25(c_1-c_2)\), \(60 = 25(r_3+c_2)\) and \(a_3 = (a_1+a_2)/2\). The factor with exponent \(-60\) occurs since \(L_3\) meets \(M_1\) but is disjoint from \(M_2\) on \(X\).

A nonzero section of a line bundle of multidegree zero on \(\Gamma\) is nowhere zero on one component and hence, by agreement at the nodes, on all four. It therefore trivializes the bundle. Since \(3^{30}\) has infinite order, every section of every positive multiple of \(25P\) vanishes along \(\Gamma\).
\end{proof}

\subsubsection*{Orders on the central fiber}

Let \(U = L_1\), \(p = C\cap U\) and \(\nu = \nu_{p,1}\) in~\eqref{eq:gauss}, with \(H' = C\). In the coordinates on \(Q\) we take \(x_1 = x-a_1\) and \(x_2 = y-x\). The only curve contracted by \(\psi\) through \(p\) is \(U\), and \(C\cdot U = 1\). In \(\psi^*H-C\) the coefficient of \(U\) is \(2/11\). Thus by~\eqref{eq:boundary-restriction}, a nonzero homogeneous function of weight \(k > 0\) on the central fiber has value at least \(k-2k/11 > 0\). Here one lifts the function to \(A_k\) and applies the calculation with \(m = 0\). Hence \(\nu\) is centered at the vertex.

\begin{proposition}\label{prop:grid-order}
For all sufficiently large multiples \(m\) of a fixed positive integer,
\[
 a_m(\nu) = -\frac{121}{59}m+1 .
\]
\end{proposition}

\begin{proof}
Consider a homogeneous form of weight \(k\) and canonical degree \(m\) with nonzero specialization. Put \(\lambda = k/m\), \(j = k-m\lambda_*\) and
\[
 E = \divr_Y(b)+m\psi^*(K_T+\lambda H),\quad R = E-mN(\lambda).
\]
By Proposition~\ref{prop:grid-zariski} and Lemma~\ref{lem:nef-approx}, \(R\) is effective for every such \(k\), even when \(N(\lambda)\) has negative coefficients. It is orthogonal to the ten strict transforms and the exceptional curves of \(\rho\), since \(R \sim_{\mathbb{Q}} m\varepsilon\rho^*P\).

Write \(a\) for the coefficient of \(U\) in \(R\). Near \(p\), the divisor of \(x_2^k b\varphi^m\) in~\eqref{eq:boundary-restriction} is \(E-mw_U U\) in the notation of Proposition~\ref{prop:grid-zariski}. Its coefficient along \(U\) is \(a-m/2-m\varepsilon z_U\), and all other coefficients there are nonnegative. Restriction to \(C\) therefore gives
\begin{equation}\label{eq:grid-order}
 v_m(k,b) \ge k-m+a-m/2-m\varepsilon z_U
 = -\frac{121}{59}m+(1-z_U)j+a .
\end{equation}
For \(j < 0\) the last two terms have positive sum since \(z_U = 43/25\).

Suppose \(j > 0\). Let \(e,f,f'\) be the coefficients of \(E_U,F,F_{M_2L_1}\) in \(R\), respectively. The coefficient of \(F\) in \(mN(\lambda)\) is \(-177j/25\), so \(f \ge 177j/25\). Intersecting \(R\) with \(U,E_U,F_{M_2L_1}\), in that order, gives
\[
 6a \ge e+f',\quad 2e \ge a+f,\quad f' \ge a .
\]
Indeed these three curves have self-intersections \(-6,-2,-1\), and all intersections with the remaining components of \(R\) are nonnegative. Hence \(9a \ge f\), and
\[
 (1-z_U)j+a \ge -\frac{18}{25}j+\frac{177}{225}j = \frac{j}{15} > 0 .
\]

For \(j = 0\) the divisor \(R\) is effective and \(\mathbb{Q}\)-linearly equivalent to \(m\varepsilon_*\rho^*P\). A positive integral multiple of \(R\) belongs to \(|\rho^*(25lP)|\) for some positive integer \(l\). Every member is pulled back from \(X\), since \(\rho_*\mathcal{O}_Y = \mathcal{O}_X\). Proposition~\ref{prop:grid-period} shows that it contains the strict transform of \(U\). Thus \(a > 0\). In all three cases the order is strictly greater than \(-121m/59\). If \(59 \mid m\), both the order and \(-121m/59\) are integers, so the order is at least \(-121m/59+1\).

We show that this last bound is attained for sufficiently large and divisible \(m\). We first construct a divisor in \(|25lP|\) on \(X\) whose restriction to \(C\) has a simple zero at \(p\). On \(X\) put
\[
 B_X = \sum_{V \in \mathcal{L}} V,\quad Z_X = \Gamma+L_3+M_1,\quad D = 25lP-Z_X.
\]
The curve \(M_1\) has coefficient two in \(Z_X\). The relation on \(Y_0\) gives \(2K_X \sim C-B_X\) by pushforward. The degrees on the components of \(B_X\) are
\[
\begin{array}{c|rrrrrr}
 & L_1 & M_1 & L_2 & M_2 & L_3 & \text{each isolated fiber}\\
\hline
 D & 0 & 1 & 0 & 1 & 2 & 0\\
 D-B_X-K_X & 0 & 0 & 0 & 1 & 3 & 2
\end{array}
\]
by~\eqref{eq:grid-null}. For large \(l\), the class
\[
 D-B_X-K_X \sim_{\mathbb{Q}} 25lP-Z_X-(B_X+C)/2
\]
has positive square and a representative with positive coefficients on \(C\) and all components of \(B_X\) and no other components. Since \(C\) is nef, the table shows that this class is big and nef. Kawamata--Viehweg vanishing~\cite{Kawamata82} gives \(H^1(X,\mathcal{O}_X(D-B_X)) = 0\).

A section of \(\mathcal{O}_{B_X}(D)\) nonzero at \(p\) can be chosen as follows. Take nowhere vanishing sections on \(L_1,L_2\) and interpolate their values on \(M_1,M_2\), each of degree one. Extend the resulting value at \(M_1\cap L_3\) to \(L_3\) and choose sections on the isolated components. Lift to \(X\) by the vanishing just proved. Adding \(Z_X\) to the divisor of the lift gives the required member of \(|25lP|\), since \(p\) lies on \(L_1\) alone in \(B_X\).

Now take \(k = m\lambda_*\) and \(l = m/354\), so \(25l = m\varepsilon_*\). Take \(m\) sufficiently divisible to clear the denominators and the \(\mathbb{Q}\)-linear equivalence in~\eqref{eq:grid-decomp} at \(\lambda_*\). Pull back the member just constructed by \(\rho\) and add \(mN(\lambda_*)\). The resulting effective divisor is linearly equivalent to \(m\psi^*(K_T+\lambda_*H)\), so it gives a section by~\eqref{eq:fg-section}. Near \(p\) the map \(\rho\) is an isomorphism and the residual divisor meets \(C\) with multiplicity one at \(p\). Thus the specialization is nonzero and~\eqref{eq:grid-order} is an equality with \(j = 0\) and \(a = 1\).
\end{proof}

\begin{proof}[Proof of Theorem~\ref{thm:grid} and Theorem~\ref{main:node-fg}\textup{(ii)}]
By Proposition~\ref{prop:grid-order}, the hypothesis of Lemma~\ref{lem:val}\textup{(ii)} holds with \(\theta = -121/59\). Hence for every \(m \ge 2\) divisible by the Cartier index \(q\) of \(K_V\),
\[
 \frac{e(I_m)}{m^2} > \lambda_{\mathcal{C}} = \frac{878}{5047} = \frac{\delta_m(\mathcal{C})}{\binom{m}{2}},
\]
where the equalities follow from~\eqref{eq:grid-colength} and~\eqref{eq:finite}. Thus \(D_m > 0\) in every such degree. If \(D_r = 0\) for some \(r \ge 1\), then \(D_{2qr} = 0\) by Theorem~\ref{thm:fg}, a contradiction. The same theorem rules out finite generation.
\end{proof}

\section{Variation of finite generation on a smoothing component}\label{sec:family}

Moving one of twenty lines in the plane gives a family of homogeneous smoothings \(\pi_z\) of a fixed singularity with \(d = t+1\) (Lemma~\ref{lem:ncfam}). The normalized multiplicities have the same limit for every \(z\). They attain this limit in finite degree if and only if the class of a line bundle on a cycle of two rational curves is torsion. After restricting the parameter to a disc, we realize the family by arcs on a single smoothing component (Proposition~\ref{prop:ncarcs}).

\begin{theorem}\label{thm:period}
There is an algebraic family of homogeneous smoothings \(\pi_z\) of a fixed rational weighted homogeneous surface singularity \((V,0)\) whose minimal resolution graph has a single node with \((d,t) = (21,20)\). The parameter space is a nonempty Zariski open subset \(\Lambda \subset \mathbb{P}^1\). For every \(z \in \Lambda\) and every \(m \ge 2\) such that \(mK_V\) is Cartier, we have \(\delta_m(\pi_z)/\binom{m}{2} = 13521/5473\). There is a nonconstant regular function \(g\colon\Lambda \to \mathbb{C}^*\) such that the following conditions are equivalent.
\begin{enumerate}[label=\textup{(\roman*)}]
\item \(g(z)\) is a root of unity.
\item \(e(I_m(\pi_z))/m^2 = 13521/5473\) for some \(m \ge 2\) with \(mK_V\) Cartier.
\item The local canonical algebra \(\mathcal{R}(\pi_z)\) is finitely generated.
\end{enumerate}
\end{theorem}

\subsection{Homogeneous smoothings from arrangements of lines in the plane}\label{sec:plane-arrangements}

De Jong and van Straten~\cite[Section~6.1]{dJvS} give examples of smoothings of sandwiched surface singularities arising from configurations of lines. We apply Proposition~\ref{prop:grid-smoothing} to the blowup of the plane at the intersection points of the lines. We determine generators of the coordinate ring of the total space (Proposition~\ref{prop:plane-arrangements}) and describe the homogeneous pluricanonical forms as sections on the blowup (Proposition~\ref{prop:weight}).

Let \(L_1,\ldots,L_t\) be distinct lines in \(\mathbb{P}^2\), with \(t \ge 3\), and choose a line at infinity \(H\) containing none of their intersections. Blow up each intersection point of the lines once. Write \(W\) for the resulting surface, \(B_i\) for the strict transform of \(L_i\), and \(B = \sum_i B_i\). We also use \(H\) for its pullback. Suppose that \(L_i\) contains \(r_i+1\) distinct centers of these blowups, with \(r_i \ge 2\) for all \(i\). Then the \(B_i\) are disjoint rational curves with \(B_i^2 = -r_i\) and \(H\cdot B_i = 1\).

Put \(b_i = H\cap B_i\), choose a divisor \(H_0\) of degree one on \(H\), and fix an isomorphism \(\mathcal{O}_H(H) \simeq \mathcal{O}_H(H_0)\). Define
\begin{equation}\label{eq:A}
 \begin{aligned}
 B(n) &= \sum_i\lfloor n/r_i\rfloor B_i, & A &= \bigoplus_{n \ge 0}H^0(W,nH+B(n))s^n,\\
 D_0 &= H_0+\sum_i b_i/r_i, & R(D_0) &= \bigoplus_{n \ge 0}H^0(H,\lfloor nD_0\rfloor).
 \end{aligned}
\end{equation}
We regard sections as rational functions with the indicated pole bounds. Choose affine coordinates \(x,y\) on \(\mathbb{P}^2\setminus H\) so that \(x\) is nonconstant on every \(L_i\). Put \(u = xs\) and \(v = ys\), and let \(\ell_i(u,v,s)\) be a homogeneous equation of \(L_i\). If \(x_Q\) denotes the \(x\)-coordinate of a center \(Q\), put
\[
 v_i = \frac{\prod_{Q \in L_i}(u-x_Qs)}{\ell_i(u,v,s)},
\]
where the product runs over the centers on \(L_i\). Since \(x\) is nonconstant on \(L_i\), the coefficient \(c_i\) of \(v\) in \(\ell_i\) is nonzero. In the plane coordinates \(u,v\), take \(f_i = \ell_i/c_i\) and choose the displayed numerator as the generator \(\delta_i\) of the decoration ideal on the \(i\)-th branch. Then~\eqref{fractions} gives \(z_i = c_i v_i\). Write \(X = \Spec A\) and \(T = \operatorname{Proj} A\).

\begin{proposition}\label{prop:plane-arrangements}\leavevmode
\begin{enumerate}[label=\textup{(\roman*)}]
\item The ring \(A\) is normal and generated as a \(\mathbb{C}\)-algebra by \(u,v,s,v_1,\ldots,v_t\). The divisor \(H+\sum_i B_i/r_i\) is big and semiample and induces a birational morphism \(\psi\colon W \to T\) contracting precisely the \(B_i\).
\item The map \(s\colon X \to \mathbb{A}^1\) is flat with fibers over \(s \ne 0\) isomorphic to \(W\setminus(H\cup B)\). Restriction to \(H\) gives a graded isomorphism \(A/sA \simeq R(D_0)\).
\item The vertex of \(\Spec R(D_0)\) is a rational weighted homogeneous surface singularity. The singularity is sandwiched and \(s\) defines a homogeneous smoothing of negative weight. The minimal resolution graph has a central curve of self-intersection \(-1-t\) and an arm of \(r_i-1\) curves of self-intersection \(-2\) at each \(b_i\).
\end{enumerate}
\end{proposition}

\begin{proof}
\textup{(i)} At each center on \(L_i\), the numerator of \(s^{-r_i}v_i\) vanishes to at least the order of the denominator. Thus \(s^{-r_i}v_i\) is a section of \(\mathcal{O}_W(r_iH+B_i)\) with nonzero restriction to \(B_i\). Since \((r_iH+B_i)\cdot B_i = 0\), this restriction is nowhere zero.

Add the components of \(B(n)\) to \(nH\) one at a time. Since the \(B_i\) are disjoint, the quotient sheaf obtained by adding the \(l\)-th copy of \(B_i\) is \(\mathcal{O}_{B_i}(n-lr_i)\). The restrictions of \(u,s\) form a basis of the linear forms on \(L_i\). Thus the monomials of degree \(n\) in \(u,v,s\) together with
\[
 v_i^l u^j s^{n-lr_i-j},\quad 1 \le l \le \lfloor n/r_i\rfloor,\quad 0 \le j \le n-lr_i
\]
for all \(i\) form a basis of \(A_n\).

Apply Proposition~\ref{prop:grid-smoothing} with \(Y = W\), \(C = H\), \(U = B_i\), \(E_U = 0\) and \(b_U = r_i\). The curves orthogonal to \(H\) are precisely the exceptional curves of the blowup, each of which meets \(B\). This proves the remaining assertions of \textup{(i)} and \textup{(ii)}, since the contraction identifies \(W\setminus(H\cup B)\) with the complement of \(\psi(H)\).

\textup{(iii)} We have \(e = 1\) and \(r_i/(r_i-1) = [2,\ldots,2]\) with \(r_i-1\) entries. The fundamental cycle of the minimal resolution is reduced. Hence the vertex is a sandwiched surface singularity by de Jong and van Straten~\cite[Example~1.5(4)]{dJvS}.
\end{proof}

For \(m \ge 1\) put \(M_m = \Gamma(X,\omega_X^{[m]})\) and set \(M_0 = A\). Write \((M_m)_k\) for the subspace of weight \(k\). We take
\begin{equation}\label{eq:volume}
 \Omega = dx\wedge dy\wedge\frac{ds}{s} = s^{-3}du\wedge dv\wedge ds,\quad K_W = \divr(dx\wedge dy).
\end{equation}
We use~\eqref{eq:fg-section} with \(\tau = s\), \(\xi = dx\wedge dy\) and \(K_T = \psi_*K_W\).

For a \(\mathbb{Q}\)-divisor \(G\) on \(W\) and integers \(m,k\), put
\[
 \overline{G} = G+\sum_i\frac{G\cdot B_i}{r_i}B_i,\quad \Delta_{m,k} = \overline{mK_W+kH}.
\]
Then \(\overline{G}\) is Mumford's numerical pullback of \(\psi_*G\)~\cite[Part~II(b), p.~17]{Mumford61}. It agrees with \(G\) on \(W\setminus B\) and satisfies \(\overline{G}\cdot B_i = 0\) for every \(i\). The map \(G \mapsto \overline{G}\) sends each \(B_i\) to zero and fixes principal divisors.

\begin{proposition}\label{prop:weight}
For \(m \ge 0\) and \(k \in \mathbb{Z}\) we have
\begin{equation}\label{eq:weight}
 (M_m)_k = H^0(W,\lfloor\Delta_{m,k}\rfloor)s^k\Omega^{\otimes m}.
\end{equation}
Products correspond to multiplication of rational coefficients.
\end{proposition}

\begin{proof}
By adjunction, \((mK_W+kH)\cdot B_i = (r_i-2)m+k\). Thus
\[
 \Delta_{m,k} = mK_W+kH+\sum_i\frac{(r_i-2)m+k}{r_i}B_i.
\]
Since \(T\) has only quotient surface singularities, the numerical pullback \(\Delta_{m,k}\) equals \(\psi^*(mK_T+k\psi_*H)\). Effectivity in~\eqref{eq:fg-section} is equivalent to effectivity after pullback. This gives~\eqref{eq:weight}, compatibly with products.
\end{proof}

\subsection{An arrangement of twenty lines}

The directions of the lines and the number of distinct intersection points on each line determine the central fiber (Proposition~\ref{prop:plane-arrangements}). We construct a family of arrangements for which these data are fixed and the central fibers form a trivial family (Lemma~\ref{lem:ncfam}).

Partition twelve general points \(p_1,\ldots,p_{12}\) on a smooth conic \(C_0 \subset \mathbb{P}^2\) into three groups of four, with \(p_1,p_2\) in the first group. Within each group join the six pairs of points by chords. Replace the chord \(p_1p_2\) by \(p_1q_1\) and \(p_2q_2\), where \(q_1,q_2 \in C_0\) are two further general points. Exactly three of the nineteen lines pass through each \(p_i\). There are no other triple points, since three chords with six distinct general endpoints are not concurrent and two chords with a common endpoint meet only there.

Choose a line \(H\) transverse to \(C_0\) and avoiding the fourteen points \(p_i,q_j\) and all intersections of the nineteen lines. Choose \(U \in H\setminus C_0\) lying on none of the secants through pairs of the fourteen points or the tangents at these points. The involution \(\iota\) of \(C_0\) induced by projection from \(U\) sends the fourteen points to a disjoint set. Add the line \(Uz\) for \(z \in C_0\). Exclude the finitely many \(z\) for which \(Uz\) equals \(H\), is tangent to \(C_0\), passes through an intersection of two fixed lines, or contains \(q_1\) or \(q_2\). This gives an affine open curve \(\Lambda \subset C_0 \simeq \mathbb{P}^1\). The moving line \(Uz\) meets \(H\) at \(U\). Since \(U\) lies on none of the nineteen fixed lines, the twenty points \(b_i\) at infinity are fixed and distinct.

For each \(z \in \Lambda\), blow up the twelve triple points and the \(\binom{20}{2}-36 = 154\) double points. All double points lie outside \(C_0\). On the resulting surface \(W = W_z\), let \(E,F\) be the sums of the exceptional curves over the triple and double points, and let \(C,B_i\) be the strict transforms of the conic and the lines, respectively. Let \(B_*\) be the strict transform of \(Uz\), and let \(B^{(j)}\) be the sum of the strict transforms of the fixed chords passing through exactly \(j\) triple points. A line through \(j_i\) triple points meets the other nineteen lines in \(19-j_i\) distinct points. With \(r_i = 18-j_i\) we obtain
\begin{equation}\label{eq:ncclasses}
\begin{aligned}
 B &= B^{(2)}+B^{(1)}+B_* \sim 20H-3E-2F, & C & \sim 2H-E,\\
 B_i^2 &= -r_i, & C\cdot B_i &= 2-j_i.
\end{aligned}
\end{equation}
Since \(K_W = \divr(dx\wedge dy) = -3H+E+F\), we obtain
\[
 2K_W-12H+B \sim C.
\]
The line \(Uz\) has fixed direction. The two points \(z\) and \(\iota z\) of \(C\cap B_*\) vary with \(z\) and are the nodes of the cycle \(C+B_*\).

We have \(r_i = 16\) for seventeen chords, \(r_i = 17\) for the other two and \(r_* = 18\). Choose \(H_0\) and the isomorphism \(\mathcal{O}_H(H) \simeq \mathcal{O}_H(H_0)\) of Section~\ref{sec:plane-arrangements} independently of \(z\). For each \(z\) form \(A(z)\) on \(W_z\) by~\eqref{eq:A} with smoothing parameter \(s\). Since the \(b_i\) and \(r_i\) are fixed, \(D_0\) and \(R = R(D_0)\) are independent of \(z\).

\begin{lemma}\label{lem:ncfam}
The smoothings \(\pi_z\colon \Spec A(z) \to \mathbb{A}^1_s\) form a flat family over \(\Lambda \times \mathbb{A}^1_s\) whose restriction to \(s = 0\) is \(\Lambda \times \Spec R\). The vertex of \(\Spec R\) is a rational weighted homogeneous surface singularity whose minimal resolution graph has a single node with \((d,t) = (21,20)\).
\end{lemma}

\begin{proof}
Proposition~\ref{prop:plane-arrangements} identifies \(A(z)/sA(z)\) with \(R\) and gives the resolution graph and the smoothness of the fibers over \(s \ne 0\).

Put \(D = \Gamma(\Lambda,\mathcal{O}_\Lambda)\). Since the directions are fixed, choose affine coordinates \(x = u/s\), \(y = v/s\) independent of \(z\) with \(x\) nonconstant on every line. Normalize each \(\ell_i\) so that its restriction to \(H\) is independent of \(z\). The intersections of \(Uz\) with the fixed chords depend regularly on \(z\), since their directions differ from that of \(Uz\). Thus the generators \(v_i\) of Proposition~\ref{prop:plane-arrangements} are defined over \(D\). Put \(\mathcal{A} = D[u,v,s,v_1,\ldots,v_{20}] \subset \mathbb{C}(\Lambda)(u,v,s)\). In degree \(n\) clear denominators by \(\prod_i\ell_i^{\lfloor n/r_i\rfloor}\). The monomials of degree \(n\) listed in the proof of Proposition~\ref{prop:plane-arrangements} form a \(\mathbb{C}\)-basis of \(A(z)_n\) for every \(z \in \Lambda\). Inverting nonzero maximal minors of their coefficient matrix locally on the reduced curve \(\Lambda\) shows that they form a \(D\)-basis of \(\mathcal{A}_n\).

These bases consist precisely of the multiples by powers of \(s\) of the indicated monomials not involving \(s\). The latter therefore form a \(D[s]\)-basis of \(\mathcal{A}\). On \(H\) the fractions \(v_i\) restrict to \(u^{r_i+1}/\ell_i(u,v,0)\), independent of \(z\). Thus restriction identifies \(\mathcal{A}/s\mathcal{A}\) with \(D\otimes_{\mathbb{C}}R\) as graded algebras.
\end{proof}

\subsubsection*{The normalized colength}

Write \(\mathcal{C}_z\) for any smoothing component containing the image of an arc inducing \(\pi_z\). By Proposition~\ref{prop:plane-arrangements} the affine fiber is \(W\setminus(H\cup B)\). We have blown up \(166\) points, and \(H+B\) is a tree of \(21\) smooth rational curves. By Section~\ref{sec:valuation}, \(\mu_{\mathcal{C}_z} = (3+166)-22-1 = 146\). The minimal resolution has \(N_{\mathrm{exc}}(V) = 1+17\cdot 15+2\cdot 16+17 = 305\) exceptional curves.

For the minimal resolution \(f\colon\widetilde{V} \to V\), let \(x\) be the central coefficient of \(\kappa = f^*K_V-K_{\widetilde{V}}\). The coefficient at distance \(j\) on the \(i\)-th arm is \(x(1-j/r_i)\). Thus the central equation and the intersection with \(K_{\widetilde{V}}\) give
\[
 \left(1+\frac{17}{16}+\frac{2}{17}+\frac{1}{18}\right)x = 19,\quad
 -\kappa^2 = 19x = \frac{883728}{5473}.
\]
It follows from~\eqref{eq:component-rational-milnor} that
\begin{equation}\label{eq:plane-colength}
 \lambda_{\mathcal{C}_z} = 146-305+\frac{883728}{5473} = \frac{13521}{5473}.
\end{equation}
In particular this computation does not require a choice of a common smoothing component for the family.

\subsection{Pluricanonical sections and a cycle of rational curves}

We construct a big and nef divisor \(L\) orthogonal to \(C\) and the \(B_i\) from the divisors representing pluricanonical forms of a given weight (Proposition~\ref{prop:weight} and~\eqref{eq:ncL}). We determine when \(L\) is semiample by restricting an integral multiple to \(C+B_*\) (Lemma~\ref{lem:ncperiod}).

Fix \(z \in \Lambda\). By~\eqref{eq:ncclasses} we may choose a rational function \(b_0\) on \(W\) with
\[
 \divr_W(b_0) = 2K_W-12H-C+B.
\]
The map \(G \mapsto \overline{G}\) fixes principal divisors and sends \(B\) to zero. Applying it to this equality gives \(2\overline{K_W} = 12\overline{H}+\overline{C}+\divr_W(b_0)\). Substituting into \(\Delta_{m,k} = m\overline{K_W}+k\overline{H}\), we obtain
\begin{equation}\label{lem:ncweights}
 2\Delta_{m,k} = (2k+12m)\overline{H}+m\overline{C}+m\divr_W(b_0).
\end{equation}

The divisor \(\overline{H}\) is big and semiample by Proposition~\ref{prop:plane-arrangements}. From~\eqref{eq:ncclasses},
\[
 \overline{C}^2 = -8+\frac{4}{18}+\frac{2}{17},\quad \overline{H}\cdot\overline{C} = 2+\frac{2}{18}+\frac{2}{17}.
\]
We choose \(\alpha\) so that \(L = \overline{C}+\alpha\overline{H}\) is orthogonal to \(C\). Then \(\alpha = -\overline{C}^2/(\overline{H}\cdot\overline{C}) = 1172/341\) and
\begin{equation}\label{eq:ncL}
\begin{aligned}
 L &= \overline{C}+\alpha\overline{H} = C+\alpha H+\beta B_*+\gamma B^{(1)}+\delta B^{(2)},\\
 (\beta,\gamma,\delta) &= (103/341,89/341,293/1364).
\end{aligned}
\end{equation}
Thus \(L\cdot C = L\cdot B_i = 0\). Each exceptional curve of the blowup meets \(B\). The strict transform of each irreducible plane curve other than \(C_0\) and the twenty lines has positive intersection with \(H\) and nonnegative intersection with \(C\) and each \(B_i\). Thus \(L\) is nef, and the only irreducible curves orthogonal to \(L\) are \(C\) and the \(B_i\). Since \(L^2 = \alpha L\cdot\overline{H} > 0\), it is big.

Put \(a = 1364\), \(L_0 = aL\), \(Z = C+B\) and \(Z' = C+B_*\). The divisor \(L_0\) is integral. The two rational curves in \(Z'\) meet transversely at \(z\) and \(\iota z\), forming a cycle. Identifying \(C\) with \(C_0\), put \(P = p_1+\cdots+p_{12}\) and \(Q = q_1+q_2\). Since \(C_0\) is rational there is a rational function \(f\) with \(\divr(f) = 6Q-P\). Put
\begin{equation}\label{eq:ncfunction}
 g(z) = \frac{f(z)}{f(\iota z)}.
\end{equation}
The supports of \(\divr(f)\) and \(\iota^*\divr(f)\) are disjoint by the choice of \(U\). Hence \(g\) is nonconstant. It is regular and nowhere zero on \(\Lambda\).

\begin{lemma}\label{lem:ncperiod}
Up to inversion, the class of \(\mathcal{O}_{Z'}(L_0)\) in \(\operatorname{Pic}^0(Z') \simeq \mathbb{C}^*\) is \(g(z)^{128}\). The divisor \(L\) is semiample if and only if \(g(z)\) is a root of unity.
\end{lemma}

\begin{proof}
As in Section~\ref{sec:grid}, the period is the ratio of the gluing constants at \(z\) and \(\iota z\) for trivializations on the two components of \(Z'\), up to inversion.

Let \(F_*\) be the sum of the nineteen exceptional curves meeting \(B_*\). Since \(B^{(2)}\) is disjoint from \(Z'\), we obtain from~\eqref{eq:ncL}, \(B_* \sim H-F_*\) and \(C \sim 2H-E\) that
\[
 \mathcal{O}_{Z'}(L_0) \simeq
 \mathcal{O}_{Z'}(bH-aE-a\beta F_*+a\gamma B^{(1)}),
 \quad b = a(2+\alpha+\beta) = 19a\beta.
\]
Choose a rational section \(N\) of \(\mathcal{O}_{C_0}(b)\) with divisor \(aP-a\gamma Q\), which is possible since \(12a-2a\gamma = 2b\). Let \(M\) be the product of the \(a\beta\)-th powers of the equations of the nineteen fixed lines. Its restriction to \(B_*\) has divisor \(a\beta F_*|_{B_*}\). The two curves in \(B^{(1)}\) meet \(C\) at \(q_1,q_2\) and are disjoint from \(B_*\). Thus \(N\) and \(M|_{B_*}\) trivialize the displayed bundle on the respective components. At the nodes \(z,\iota z\) the gluing constants are the values of \(M|_{C_0}/N\), since both nodes lie outside the supports of \(E,F_*,B^{(1)}\). Now
\[
 \divr(M|_{C_0}/N) = a(3\beta-1)P+a(\beta+\gamma)Q = 128(6Q-P).
\]
Hence \(M|_{C_0}/N\) is a constant times \(f^{128}\), giving the stated period.

If \(L\) is semiample, choose a base point free multiple of \(L_0\) and a section nonzero at a node of \(Z'\). Its restriction to each component of \(Z'\) is nowhere zero since the degree is zero. Thus \(g(z)^{128}\) has finite order, so \(g(z)\) is a root of unity.

For the converse, we adapt the argument of Schröer~\cite[proof of Theorem~3.4]{Schroer00}. Suppose that \(g(z)\) is a root of unity. For \(\ell\) sufficiently divisible, \(\mathcal{O}_{Z'}(\ell L_0)\) is trivial. Then \(\mathcal{O}_Z(\ell L_0)\) is also trivial, since each remaining component is a rational curve of degree zero with respect to \(L_0\), either isolated or attached to \(C\) at one point. By~\eqref{eq:ncclasses},
\[
 -Z\cdot C = 4,\quad -Z\cdot B_i = 16\quad\text{for all }i.
\]
For large \(\ell\), the divisor \(\ell L_0-Z\) has positive square and, by~\eqref{eq:ncL}, strictly positive coefficients on \(H,C\) and all \(B_i\). Every irreducible curve not contained in \(Z\) has positive intersection with \(H\) or some \(B_i\) and nonnegative intersection with the other summands. Thus \(\ell L_0-Z\) is ample by the Nakai--Moishezon criterion.

Fix a sufficiently large and divisible \(\ell\) and a trivialization of \(\mathcal{O}_Z(\ell L_0)\). For \(n \ge 1\), we lift the induced section \(1\) of \(\mathcal{O}_Z(n\ell L_0)\) to \(nZ\). For \(1 \le r < n\) the kernel of restriction of \(\mathcal{O}_W(n\ell L_0)\) from \((r+1)Z\) to \(rZ\) is
\[
 \mathcal{O}_Z(n\ell L_0-rZ) \simeq \mathcal{O}_Z(-rZ).
\]
Its first cohomology vanishes by the normalization sequence. Indeed, all component degrees are positive and we can prescribe the values at the nodes independently on each \(B_i\), since it meets \(C\) in at most two points. Thus \(1\) lifts successively to \(nZ\). Since \(\ell L_0-Z\) is ample, Serre's vanishing theorem gives \(H^1(W,\mathcal{O}_W(n(\ell L_0-Z))) = 0\) for \(n \gg 0\). Hence the section on \(nZ\) lifts to \(W\). For \(n\) sufficiently large, \(|n(\ell L_0-Z)|\) is base point free. Thus the subsystem \(|n(\ell L_0-Z)|+nZ\) has no base points outside \(Z\), and the lifted section has no zeros on \(Z\). Hence \(L\) is semiample.
\end{proof}

\subsection{Torsion and finite generation}

Fix \(p \in H\cap C\) on \(W\). This is a transverse intersection, and \(p\) lies on none of the \(B_i\). Apply~\eqref{eq:gauss} with \(H' = H\) and \(r = 4\), and write \(\nu = \nu_{p,4}\). Since \(\psi\) is an isomorphism near \(p\), the order at \(p\) in~\eqref{eq:gauss-bound} is the intersection multiplicity with \(H\) at \(p\) of the effective divisor
\[
 E_{m,k}(b) = \divr_W(b)+\Delta_{m,k}
\]
for a homogeneous form with nonzero specialization. In particular \(\nu\) is centered at the vertex. Indeed the value of any nonzero homogeneous function of positive weight on the central fiber is at least its weight, by the case \(m = 0\).

Put \(\lambda_* = \alpha/2-6 = -1460/341\). By~\eqref{lem:ncweights}, for \(k = m\lambda_*\),
\begin{equation}\label{eq:ncray}
 2\Delta_{m,k}-mL = m\divr_W(b_0).
\end{equation}

\begin{lemma}\label{lem:ncnecessary}
For every \(m \ge 1\) we have \(a_m(\nu) \ge m(\lambda_*-1)\). Equality implies \(341 \mid m\) and \(g(z)^{128m} = 1\). For all sufficiently large multiples \(m\) of a fixed positive integer depending on \(z\),
\[
 a_m(\nu) =
 \begin{cases}
 m(\lambda_*-1) & \text{if } g(z) \text{ is a root of unity},\\
 m(\lambda_*-1)+1 & \text{otherwise}.
 \end{cases}
\]
\end{lemma}

\begin{proof}
The intersection matrix of the components of \(Z = C+B\) is negative definite, since replacing \(C\) by \(\overline{C}\) diagonalizes it with negative entries. Put \(j = k-m\lambda_*\). By~\eqref{lem:ncweights},
\[
 \Delta_{m,k} \sim_{\mathbb{Q}} \frac{k+6m}{\alpha}L-\frac{j}{\alpha}\overline{C}.
\]
The first term is orthogonal to every irreducible component of \(Z\), and the coefficient of \(C\) in \(\overline{C}\) is one. By Lemma~\ref{lem:nef-approx} the coefficient of \(C\) in \(E_{m,k}(b)\) is at least \(\max\{0,-j/\alpha\}\). Hence
\begin{equation}\label{eq:plane-order}
 v_m(k,b) \ge m(\lambda_*-1)+j+4\max\{0,-j/\alpha\}.
\end{equation}
Since \(4 > \alpha\), equality with \(m(\lambda_*-1)\) requires \(j = 0\) and \(p \notin \Supp E_{m,k}(b)\). In particular \(k = -1460m/341\) is integral, so \(341 \mid m\). By~\eqref{eq:ncray},
\[
 2aE_{m,k}(b) = mL_0+\divr_W(b^{2a}b_0^{am}).
\]
The corresponding section of \(mL_0\) is nonzero at \(p\). Since \(mL_0\) has degree zero on both components of \(Z'\), the section is nowhere zero on \(C\) and then also on \(B_*\). Thus \(\mathcal{O}_{Z'}(mL_0)\) is trivial and \(g(z)^{128m} = 1\) by Lemma~\ref{lem:ncperiod}.

Take \(m\) divisible by \(2a\) and put \(k_* = m\lambda_*\). Then \(k_*\) is integral and \(\Delta_{m,k_*} \sim mL/2\) by~\eqref{eq:ncray}. If \(g(z)\) is a root of unity, Lemma~\ref{lem:ncperiod} gives a section of \(mL/2\) nonzero at \(p\) for all sufficiently divisible \(m\). By Proposition~\ref{prop:weight} this gives equality in the lower bound for \(a_m(\nu)\).

Suppose \(g(z)\) has infinite order. By integrality the lower bound increases by at least one. At weight \(k_*+1\) we have
\[
 \lfloor\Delta_{m,k_*+1}\rfloor = \Delta_{m,k_*}+H \sim mL/2+H,
\]
since \(\overline{H}-H = \sum_i B_i/r_i\). We claim that \(|mL/2+H|\) has no base point at \(p\) for all large multiples of \(2a\). Put \(D = mL/2+H\). By~\eqref{eq:ncclasses},
\[
 D-Z-K_W \sim_{\mathbb{Q}} mL/2-5H-3C/2-B/2.
\]
For large \(m\) the right side has positive square and positive coefficients on \(H,C\) and every \(B_i\). Its degrees on \(C,B_*\), the components of \(B^{(1)}\) and those of \(B^{(2)}\) are \(0,1,2,3\), respectively. Thus it is big and nef. Kawamata--Viehweg vanishing~\cite{Kawamata82} gives the surjection
\[
 H^0(W,\mathcal{O}_W(D)) \to H^0(Z,\mathcal{O}_Z(D)).
\]
Choose a section on \(C\) nonzero at \(p\), using \(D\cdot C = 2\). It extends to \(Z\), since \(D\cdot B_i = 1\) and \(B_i\) meets \(C\) in at most two points. Lift it to \(W\). The fractional part of \(\Delta_{m,k_*+1}\) misses \(p\), so this lift gives \(v_m(k_*+1,b) = m(\lambda_*-1)+1\). This proves the formula.
\end{proof}

Let \(q\) be the Cartier index of \(K_V\). Put \(X_z = \Spec A(z)\) and write \(\mathcal{R}\) for its canonical algebra. By Proposition~\ref{prop:weight} we may regard \(\mathcal{R}\) as a bigraded subalgebra of \(\mathbb{C}(W)(s,w)\) by sending \(s^k b\Omega^{\otimes m}\) to \(bs^kw^m\), where \(w\) has bidegree \((1,0)\). Write \(\mathcal{R}_{m,k}\) for the homogeneous component of bidegree \((m,k)\).

\begin{lemma}\label{lem:ncsufficient}
If \(g(z)\) is a root of unity, there is a multiple \(b = b(z) \ge 2\) of \(q\) such that for all \(j \ge 1\),
\[
 \overline{I_{jb}(\pi_z)} = \overline{I_b(\pi_z)^j},\quad
 \frac{e(I_{jb}(\pi_z))}{(jb)^2} = \frac{13521}{5473}.
\]
\end{lemma}

\begin{proof}
We construct a finitely generated \(A(z)\)-subalgebra \(\mathcal{B} \subseteq \mathcal{R}\) containing a positive power of each bihomogeneous element of \(\mathcal{R}\). After specialization, this will give the required inclusion \(I_{jb}(\pi_z) \subseteq \overline{I_b(\pi_z)^j}\).

By Lemma~\ref{lem:ncperiod}, \(L\) is semiample. Put \(\xi = k+6m\) and \(\eta = m/2\). By~\eqref{lem:ncweights}, \(\Delta_{m,k} \sim_{\mathbb{Q}} \xi\overline{H}+\eta\overline{C}\). If \(\mathcal{R}_{m,k} \ne 0\), then \(\Delta_{m,k}\cdot L \ge 0\) by Proposition~\ref{prop:weight}. Since \(L\cdot\overline{C} = 0\) and \(L\cdot\overline{H} > 0\), we have \(\xi \ge 0\).

Following Hu and Keel~\cite[proof of Proposition~2.9]{HuKeel}, we consider the two cones in the quadrant \(\xi,\eta \ge 0\) given by
\[
 \xi\overline{H}+\eta\overline{C} =
 \begin{cases}
 (\xi/\alpha)L+(\eta-\xi/\alpha)\overline{C} & \text{if } \xi \le \alpha\eta,\\
 \eta L+(\xi-\alpha\eta)\overline{H} & \text{if } \xi \ge \alpha\eta.
 \end{cases}
\]
On the rays \(\xi = 0\), \(\xi = \alpha\eta\) and \(\eta = 0\), respectively, choose nonzero integral bidegrees \(u_1,u_2,u_3\) sufficiently divisible to obtain linear equivalences \(\Delta_{u_i} \sim P_i+N_i\) of integral divisors. Here \(P_1 = N_2 = N_3 = 0\), and \(N_1,P_2,P_3\) are positive multiples of \(\overline{C},L,\overline{H}\), respectively. Fix rational functions giving these equivalences.

The components of \(N_1\) have negative definite intersection matrix by the proof of Lemma~\ref{lem:ncnecessary}, and \(P_2\) is orthogonal to each of them. Hence for nonnegative integers \(r,t\), every member of \(|rN_1+tP_2|\) contains \(rN_1\) by Lemma~\ref{lem:nef-approx}. For the second cone \(N_2 = N_3 = 0\). Thus for \((i,j) = (1,2)\) or \((2,3)\), the chosen rational functions and division by the canonical sections of \(rN_i+tN_j\) give an isomorphism of bigraded algebras
\[
 \bigoplus_{r,t \ge 0}\mathcal{R}_{ru_i+tu_j}
 \simeq \bigoplus_{r,t \ge 0}H^0(W,\mathcal{O}_W(rP_i+tP_j)).
\]
Since \(P_i\) and \(P_j\) are semiample, the algebra on the right is finitely generated over \(\mathbb{C}\) by Zariski's lemma in the form given by Hu and Keel~\cite[Lemma~2.8]{HuKeel}.

Let \(\mathcal{B}\) be the \(A(z)\)-subalgebra generated by the two algebras on the left. If \(0 \ne x \in \mathcal{R}_{m,k}\), then \((m,k)\) is a nonnegative rational combination of two adjacent \(u_i\). Clearing denominators gives \(N\cdot(m,k) = ru_i+tu_j\) with \(N > 0\) and \(r,t \ge 0\) integers. Thus \(x^N \in \mathcal{B}\).

In the canonical grading, \(\mathcal{B}\) is finitely generated over \(\mathcal{B}_0 = A(z)\). Choose a multiple \(b \ge 2\) of \(q\) such that \(\mathcal{B}_{jb} = \mathcal{B}_b^j\) for every \(j \ge 1\). For \(x \in \mathcal{R}_{jb,k}\) we then have
\[
 x^N \in \mathcal{B}_{jbN} = \mathcal{B}_b^{jN} \subseteq \mathcal{R}_b^{jN}
\]
for some \(N > 0\). Specializing at the vertex and using the compatible generators in~\eqref{eq:ideal-degrees}, we obtain \(y^N \in I_b(\pi_z)^{jN}\) for \(y = \rho_{jb}(x)/e_{jb}\). Thus \(y\) is integral over \(I_b(\pi_z)^j\). By Section~\ref{sec:valuation}, these coefficients generate \(I_{jb}(\pi_z)\) after localization and analytification. Hence
\[
 I_b(\pi_z)^j \subseteq I_{jb}(\pi_z) \subseteq \overline{I_b(\pi_z)^j}.
\]
Taking integral closures proves the first equality, so \(e(I_{jb}(\pi_z))=j^2e(I_b(\pi_z))\) for all \(j\ge1\). Dividing by \((jb)^2\) and letting \(j\) tend to infinity gives the result by Proposition~\ref{prop:estimate} and~\eqref{eq:plane-colength}.
\end{proof}

\begin{proof}[Proof of Theorem~\ref{thm:period}]
Lemma~\ref{lem:ncfam} gives the family. By~\eqref{eq:plane-colength} and~\eqref{eq:finite}, for each \(z \in \Lambda\) and every \(m \ge 2\) divisible by \(q\),
\[
 \frac{\delta_m(\pi_z)}{\binom{m}{2}} = \lambda_{\mathcal{C}_z} = \frac{13521}{5473}.
\]

If \(g(z)\) has infinite order, Lemma~\ref{lem:ncnecessary} gives \(a_m(\nu) = m(\lambda_*-1)+1\) for all sufficiently large multiples of a fixed positive integer. By Lemma~\ref{lem:val}\textup{(ii)}, \(e(I_m(\pi_z))/m^2 > \lambda_{\mathcal{C}_z}\) for every \(m \ge 2\) divisible by \(q\). If \(g(z)\) has finite order, Lemma~\ref{lem:ncsufficient} gives equality in some such degree. This proves the equivalence of \textup{(i)} and \textup{(ii)}. The equivalence of \textup{(ii)} and \textup{(iii)} follows from~\eqref{eq:finite} and Theorem~\ref{main:fg}.
\end{proof}

\subsection{Smoothing arcs on a single component}\label{sec:variation}

Let \((V,0)\) be the rational weighted homogeneous surface singularity with \((d,t) = (21,20)\) of Lemma~\ref{lem:ncfam}. Let \(T\) be the base of the semi-universal deformation of \((V,0)\) constructed in Theorem~\ref{main:pair}.

\begin{proposition}\label{prop:ncarcs}
There are a disc \(U \subset \Lambda\) with center \(z_0\), a smoothing component \(C\) of \(T\) and a holomorphic family of smoothing arcs \(a_z\colon(\Delta,0) \to (C,0)\), \(z \in U\), inducing the smoothings \(\pi_z\) up to isomorphism over \(\Delta\). On \(U\), \(g\) is a local coordinate and \(g(z_0)\) has order \(2^n\) for some \(n \ge 8\).
\end{proposition}

\begin{proof}
The rational function \(g\) defines a finite morphism \(\bar{g}\colon C_0 \to \mathbb{P}^1\). Its branch values and the points of \(\bar{g}(C_0\setminus\Lambda)\) form a finite set. We may therefore choose \(z_0 \in \Lambda\) with \(dg(z_0) \ne 0\) such that \(g(z_0)\) has order \(2^n\) for some \(n \ge 8\). By analytic versality the family is induced near \((z_0,0)\) by a holomorphic map
\[
 \Phi\colon(\Lambda \times \Delta,(z_0,0)) \to (T,0).
\]
The family over \(s = 0\) is trivial by Lemma~\ref{lem:ncfam}. Hence \(\Phi(z,0) = 0\) near \(z_0\) by Greuel and Karras~\cite[Lemma~1.4]{GreuelKarras89}.

Restrict \(\Phi\) to a bidisc \(U \times \Delta\) on which \(g|_U\) is injective. Since the bidisc is reduced and irreducible, \(\Phi\) factors through an irreducible component \(C\) of \(T_{\mathrm{red}}\). After shrinking the bidisc, the isomorphism given by versality is defined near the vertex section over \(U \times \{0\}\) and identifies the unique singular points of the corresponding central fibers. Thus each arc \(a_z(s) = \Phi(z,s)\) induces \(\pi_z\) up to isomorphism over \(\Delta\), so \(C\) is a smoothing component. By functoriality of adjunction, the induced automorphism of \((V,0)\) carries one specialization image to the other. Hence in Cartier degrees the corresponding ideals have the same colength and multiplicity. The isomorphism also preserves \(D_m\) by Theorem~\ref{thm:count}.
\end{proof}

\subsection{Colengths and multiplicities on a single smoothing component}

We use two smoothing arcs on \(C\) to obtain specialization ideals of equal colength and different Hilbert--Samuel multiplicities in the same degree (Theorem~\ref{main:nodes}).

\begin{proof}[Proof of Theorems~\ref{main:nodes} and~\ref{main:node-fg}\textup{(iii)}]
Put \(z_+ = z_0\), so that \(g(z_+)\) is a root of unity. Since \(g\) is a local coordinate at \(z_0\), we may choose \(z_- \in U\) such that \(g(z_-)\) has infinite order. Write \(\pi_+ = \pi_{z_+}\) and \(\pi_- = \pi_{z_-}\). By the equivalence of \textup{(i)} and \textup{(ii)} in Theorem~\ref{thm:period}, the normalized multiplicity of \(\pi_+\) attains \(13521/5473\) in some degree \(m \ge 2\) divisible by \(q\). For \(\pi_-\) it never attains this value in any such degree.

Both arcs lie on \(C\), so the two ideals in degree \(m\) have colength \(\binom{m}{2}(13521/5473)\) by~\eqref{eq:finite} and~\eqref{eq:plane-colength}. Since \(D_m\) is nonnegative, formula~\eqref{eq:finite} gives
\[
 \frac{e(I_m(\pi_+))}{m^2} = \frac{13521}{5473} < \frac{e(I_m(\pi_-))}{m^2}.
\]
In particular,
\[
 D_m(\pi_+) = 0,\quad D_m(\pi_-) = e(I_m(\pi_-))-e(I_m(\pi_+)) > 0.
\]
By Theorem~\ref{main:fg}, \(\mathcal{R}(\pi_+)\) is finitely generated and \(\mathcal{R}(\pi_-)\) is not.
\end{proof}

\section{Singularities of the relative Proj of the canonical algebra}
\label{sec:twoquestions}

We show that the relative Proj of the canonical algebra of the total space of a one-parameter smoothing can have nonrational singularities along an exceptional curve and fail to be Gorenstein at the generic point of that curve (Theorem~\ref{thm:twoquestions}). This answers both questions of Kollár~\cite[Section~6.2.2]{Kollar}.

We first pass from the analytic local algebra to the algebraic canonical algebra of \(X_z=\Spec A(z)\).

\begin{corollary}\label{cor:global-canonical}
If \(g(z)\) is a root of unity, the canonical algebra \(\mathcal{R}\) of \(X_z\) is finitely generated over \(A(z)\).
\end{corollary}

\begin{proof}
By Theorem~\ref{thm:period}, the analytic local canonical algebra at the vertex is generated in degrees at most \(d\) for some \(d \ge 1\). Let \(\mathcal{S}\) be the \(A(z)\)-subalgebra of \(\mathcal{R}\) generated by the finite modules \(\mathcal{R}_1,\ldots,\mathcal{R}_d\). For each \(m\) the quotient \(\mathcal{R}_m/\mathcal{S}_m\) vanishes off the vertex since the canonical sheaf is invertible there. At the vertex the quotient vanishes after passage to the analytic local ring by Section~\ref{sec:valuation}. Faithful flatness gives \(\mathcal{S}_m = \mathcal{R}_m\) for every \(m\).
\end{proof}

In the family of Theorem~\ref{thm:period}, fix \(z \in \Lambda\) such that \(g(z)\) is a root of unity. We retain the notation of Section~\ref{sec:family} for \(W = W_z\) and its divisors. Let \(X = \Spec A(z)\) with vertex \(o\). The canonical algebra \(\mathcal{R}\) of \(X\) is finitely generated by Corollary~\ref{cor:global-canonical}. Let \(f\colon Y = \operatorname{Proj}_X\mathcal{R} \to X\) be the relative Proj with respect to the canonical degree \(m\). The grading by the weight \(k\) induces a \(\mathbb{C}^*\)-action on \(Y\).

\begin{theorem}\label{thm:twoquestions}
For each \(z \in \Lambda\) such that \(g(z)\) is a root of unity, there is an irreducible curve \(\Gamma \subset f^{-1}(o)\) along which \(Y\) has nonrational singularities. If the order of \(g(z)^{128}\) is even, the Cartier index of \(K_Y\) at the generic point of \(\Gamma\) is two. Infinitely many parameters satisfy this parity condition.
\end{theorem}

We construct a morphism \(q\) from an open subset of \(Y\) to a normal surface \(T_L\) with a nonrational singularity at \(p\). We obtain \(\Gamma\) by taking the closure in \(Y\) of the \(\mathbb{C}^*\)-orbit \(q^{-1}(p)_{\mathrm{red}}\).

Choose \(b > 0\) such that the \(b\)-th Veronese subalgebra of \(\mathcal{R}\) is generated in degree one. By Section~\ref{sec:valuation}, analytification near \(o\) preserves the reflexive powers of the canonical sheaf and their products. Thus \(Y^{\mathrm{an}}\) is normal near \(f^{-1}(o)\) and \(f^{\mathrm{an}}\) is small over a neighborhood of \(o\) in \(X^{\mathrm{an}}\) by Theorem~\ref{thm:fg}. Normality descends by faithful flatness, and analytification preserves fiber dimension. Since \(f\) is an isomorphism off \(o\), \(Y\) is normal and \(f\) is small. Reflexivity gives \(\mathcal{O}_Y(b) \simeq \omega_Y^{[b]}\).

\subsection{An affine open subset of the modification}

We contract the curves on \(W\) on which \(L_0\) has degree zero. The section ring of the pushforward of \(H\) to the contracted surface is the coordinate ring of an affine open subset of \(Y\) (Lemma~\ref{lem:twochart}).

By Lemma~\ref{lem:ncperiod}, \(L_0\) is semiample. Let \(\tau\colon W \to T_L\) be the contraction obtained by Stein factorization of the morphism defined by a sufficiently divisible multiple of \(L_0\). The surface \(T_L\) is normal and \(\tau\) is birational since \(L_0\) is big. A positive multiple of \(L_0\) is the pullback of an ample Cartier divisor. By~\eqref{eq:ncL}, \(\tau\) contracts precisely \(C\) and the curves \(B_i\). Put \(p = \tau(C)\). Then \(\tau^{-1}(p)_{\mathrm{red}} = C+B_*+B^{(1)}\).

Put \(H_{T_L} = \tau_*H\) and \(K_{T_L} = \tau_*K_W\). Pushing forward~\eqref{eq:ncL} gives \(\tau_*L = \alpha H_{T_L}\). Thus \(H_{T_L}\) is an ample \(\mathbb{Q}\)-Cartier Weil divisor and
\begin{equation}\label{eq:pullHT}
 \tau^*H_{T_L} = L/\alpha = \overline{H}+\overline{C}/\alpha.
\end{equation}
Indeed, both sides have the same pushforward and are orthogonal to the exceptional curves. Pushing forward the divisor of \(b_0\) defined before~\eqref{lem:ncweights}, we obtain
\begin{equation}\label{eq:Kperiod}
 \divr_{T_L}(b_0) = 2K_{T_L}-12H_{T_L}.
\end{equation}
In the embedding \(\mathcal{R} \subset \mathbb{C}(W)(s,w)\) preceding Lemma~\ref{lem:ncsufficient}, put \(e = b_0^{-1}s^{-12}w^2\). Its bidegree \((m,k) = (2,-12)\) lies on the ray \(k+6m = 0\).

\begin{lemma}\label{lem:twochart}
The element \(e\) belongs to \(\mathcal{R}\). The standard affine open subset \(D_+(e) \subset Y\) is the spectrum of
\[
 S_L = \bigoplus_{j \ge 0} H^0(T_L,\mathcal{O}_{T_L}(jH_{T_L}))s^j.
\]
The morphism to \(X\) is induced by the inclusion \(A(z) \subset S_L\) in \(\mathbb{C}(W)(s)\).
\end{lemma}

\begin{proof}
By~\eqref{lem:ncweights}, \(\Delta_{2,-12}-\divr_W(b_0) = \overline{C} \ge 0\), so \(e \in \mathcal{R}\) by Proposition~\ref{prop:weight}. The coordinate ring of \(D_+(e)\) consists of the elements of \(\mathcal{R}[e^{-1}]\) of canonical degree zero. For \(c \in \mathbb{C}(W)^*\) and \(j \in \mathbb{Z}\), the element \(cs^j\) belongs to this ring if and only if \(cs^je^n \in \mathcal{R}\) for some \(n \ge 0\), or equivalently if
\[
 \divr_W(c)+j\overline{H}+n\overline{C} \ge 0.
\]
Pushforward gives \(\divr_{T_L}(c)+jH_{T_L} \ge 0\), which implies \(j \ge 0\) by ampleness. Conversely, if \(\divr_{T_L}(c)+jH_{T_L}\) is effective, its pullback is effective since \(H_{T_L}\) is \(\mathbb{Q}\)-Cartier. By~\eqref{eq:pullHT},
\[
 \divr_W(c)+j\overline{H}+n\overline{C}
 = \tau^*(\divr_{T_L}(c)+jH_{T_L})+(n-j/\alpha)\overline{C}.
\]
Thus the required inequality holds for every integer \(n \ge j/\alpha\). The coordinate ring of \(D_+(e)\) is therefore \(S_L\), and the restriction of \(f\) is induced by \(A(z) \subset S_L\).
\end{proof}

Let \(P\) be the complement of the vertex in \(\Spec S_L\). By Watanabe's description of the punctured cone~\cite[p.~204]{Watanabe81}, there is an affine morphism \(q\colon P \to T_L\) with
\begin{equation}\label{eq:allweights}
 q_*\mathcal{O}_P = \bigoplus_{j \in \mathbb{Z}} \mathcal{O}_{T_L}(jH_{T_L})s^j.
\end{equation}
Choose \(d > 0\) such that \(dH_{T_L}\) is Cartier. By Kollár~\cite[Theorem~7(2)]{KollarSeifert}, \(q\) is a Seifert \(\mathbb{G}_m\)-bundle. Thus each reduced fiber over a closed point is a single one-dimensional \(\mathbb{C}^*\)-orbit. On an affine open set trivializing \(dH_{T_L}\), the algebra in~\eqref{eq:allweights} has a homogeneous unit of weight \(d\).

Put \(O = q^{-1}(p)_{\mathrm{red}}\). For a nonzero element \(cs^j \in A(z)\) of weight \(j > 0\), the divisor \(\divr_W(c)+j\overline{H}\) is effective by~\eqref{eq:weight}. By~\eqref{eq:pullHT}, the pullback of \(\divr_{T_L}(c)+jH_{T_L}\) adds \((j/\alpha)\overline{C}\), so it has positive coefficient along \(C\). Thus \(c^d\), viewed as a section of \(\mathcal{O}_{T_L}(djH_{T_L})\), vanishes at \(p\). Dividing \((cs^j)^d\) by the \(j\)-th power of a local unit of weight \(d\) shows that \(cs^j\) vanishes on \(O\). Hence \(f(O) = \{o\}\) and \(\Gamma = \overline{O}\) in \(Y\) is an irreducible exceptional curve.

\subsection{Nonrational singularities along the exceptional curve}

We use the cycle \(Z' = C+B_*\) to prove that \((T_L,p)\) is a nonrational surface singularity. Boutot's theorem then implies that \(Y\) has nonrational singularities along \(\Gamma\) (Theorem~\ref{thm:twoquestions}).

The normalization sequence gives \(H^1(Z',\mathcal{O}_{Z'}) \simeq \mathbb{C}\). As in Lipman's proof~\cite[Lemma~(12.2)]{Lipman69}, restriction induces a surjection
\[
 (R^1\tau_*\mathcal{O}_W)_p \to H^1(Z',\mathcal{O}_{Z'}),
\]
since the fibers of \(\tau\) have dimension at most one and hence \(R^2\tau_*\mathcal{O}_W(-Z') = 0\). Thus \((R^1\tau_*\mathcal{O}_W)_p \ne 0\).

For an affine neighborhood \(U\) of \(p\), the quotient of \(q^{-1}(U)\) by \(\mathbb{C}^*\) is \(U\) by~\eqref{eq:allweights}. Let \(Z_1 \subset q^{-1}(U)\) be an invariant closed subset disjoint from \(O\). After shrinking \(U\) about \(p\), we have \(q^{-1}(U)\cap Z_1 = \varnothing\). Indeed, choose a function vanishing on \(Z_1\) and equal to one on \(O\). Its homogeneous component of weight zero has the same restrictions and descends to a function on \(U\) whose nonvanishing locus is the required neighborhood.

If \(Y\) had rational singularities at one closed point of \(O\), it would have rational singularities along \(O\) by transitivity. The locus of nonrational singularities is invariant and closed, since it is the union of the supports of the higher direct images of the structure sheaf under a resolution. Shrinking \(U\) as above, we could assume that \(q^{-1}(U)\) had rational singularities. By Boutot's theorem~\cite{Boutot} applied to the quotient \(q^{-1}(U) \to U\), \((T_L,p)\) would then be a rational surface singularity, a contradiction. Hence the locus of nonrational singularities contains \(O\) and its closure \(\Gamma\).

\subsection{The Cartier index of the canonical divisor along the exceptional curve}

We compute the weight spaces of \(q_*\omega_P^{[m]}\) to show that \(2K_Y\) is Cartier on \(P\). If \(K_Y\) is Cartier at the generic point of \(\Gamma\), then \(g(z)^{128}\) has odd order (Lemmas~\ref{lem:ncperiod} and~\ref{lem:oddperiod}). Thus the Cartier index of \(K_Y\) at the generic point of \(\Gamma\) is two whenever \(g(z)^{128}\) has even order (Theorem~\ref{thm:twoquestions}).

For \(m \ge 1\) and \(j \in \mathbb{Z}\), the weight-\(j\) part of \(q_*\omega_P^{[m]}\) is
\begin{equation}\label{eq:canweightsP}
 (q_*\omega_P^{[m]})_j =
 \mathcal{O}_{T_L}(mK_{T_L}+jH_{T_L})s^j\Omega^{\otimes m}.
\end{equation}
Locally on the smooth locus of \(T_L\), let \(t\) be an equation of \(H_{T_L}\). By~\eqref{eq:allweights}, \(\zeta = s/t\) is an invertible fiber coordinate of weight one. Since \(dx\wedge dy\wedge dt = 0\), we have \(\Omega = dx\wedge dy\wedge d\zeta/\zeta\) by~\eqref{eq:volume}. Now \(s^j = t^j\zeta^j\), so the calculation in~\eqref{eq:fg-section} gives~\eqref{eq:canweightsP} there. The singular locus of \(T_L\) and its inverse image in \(P\) have codimension two, since \(T_L\) is normal and the fibers of \(q\) have dimension one. Sections of \(\omega_P^{[m]}\) extend uniquely across the omitted subset of \(P\) by reflexivity, and sections of \(\mathcal{O}_{T_L}(mK_{T_L}+jH_{T_L})\) do the same on \(T_L\). Thus~\eqref{eq:canweightsP} holds on all of \(T_L\).

By~\eqref{eq:Kperiod} the section \(b_0^{-1}s^{-12}\Omega^{\otimes 2}\) trivializes \(\omega_P^{[2]}\) over the inverse image of the smooth locus of \(T_L\) and hence on \(P\) by reflexivity. Thus the Cartier index at the generic point of \(\Gamma\) divides two.

\begin{lemma}\label{lem:oddperiod}
If \(K_Y\) is Cartier at the generic point of \(\Gamma\), then \(\mathcal{O}_{Z'}(L_0)\) has odd order.
\end{lemma}

\begin{proof}
The locus where \(\omega_P\) is invertible is open, invariant and contains the generic point of \(\Gamma\). It therefore contains the entire orbit \(O\). Let \(U\) be an affine neighborhood of \(p\) and take a section of \(\omega_P\) on \(q^{-1}(U)\) generating the stalk at a closed point \(x \in O\). Since \(\omega_P\otimes\kappa(x)\) is one-dimensional, some homogeneous summand generates at \(x\), hence along \(O\) by equivariance. The locus where it fails to generate is closed, invariant and disjoint from \(O\). After shrinking \(U\) as above, we obtain a generator of weight \(j\) on \(q^{-1}(U)\). Multiplication by this generator identifies the weight-zero functions with the sections of \(\omega_P\) of weight \(j\). By~\eqref{eq:canweightsP}, \(K_{T_L}+jH_{T_L}\) is principal on \(U\).

By~\eqref{eq:Kperiod}, \(2K_{T_L}-12H_{T_L}\) is principal. Since \(H_{T_L}\) is \(\mathbb{Q}\)-Cartier, so is \(K_{T_L}+jH_{T_L}\). Put \(D = \tau^*(K_{T_L}+jH_{T_L})\). By~\eqref{eq:pullHT} and~\eqref{eq:Kperiod},
\[
 D = \tfrac12\divr_W(b_0)+\frac{j+6}{\alpha}L.
\]
Since \(\divr_W(b_0) = 2K_W-12H-C+B\) and \(K_W = -3H+E+F\), the coefficient of \(C\) in \(\divr_W(b_0)\) is \(-1\). The coefficient of \(C\) in \(L\) is one by~\eqref{eq:ncL}. Since \(D\) is principal near \(\tau^{-1}(p)\), the number \((j+6)/\alpha-1/2\) is an integer. Hence \(u = 2(j+6)/\alpha\) is an odd integer. Since \(L_0 = aL\), we have \(uL_0 = 2aD-a\divr_W(b_0)\). Both divisors on the right are principal near \(Z'\). Hence the order of \(\mathcal{O}_{Z'}(L_0)\) divides the odd integer \(|u|\).
\end{proof}

\begin{proof}[Proof of Theorems~\ref{thm:twoquestions} and~\ref{main:proj}]
We have shown that \(Y\) has nonrational singularities along \(\Gamma\). By Lemma~\ref{lem:ncperiod}, the order of \(\mathcal{O}_{Z'}(L_0)\) equals that of \(g(z)^{128}\). If this order is even, \(K_Y\) is not Cartier at the generic point of \(\Gamma\) by Lemma~\ref{lem:oddperiod}, whereas \(2K_Y\) is Cartier on \(P\). Thus the Cartier index is two at the generic point of \(\Gamma\) and, by transitivity, at every closed point of \(O\).

Since \(g(\Lambda)\) omits only finitely many values, there are parameters \(z\) for which \(g(z)\) has order \(2^n\) for arbitrarily large \(n \ge 8\). Then \(g(z)^{128}\) has order \(2^{n-7}\). In particular, the parameter \(z_+=z_0\) selected in Proposition~\ref{prop:ncarcs} has this property, so the finitely generated member of the pair in Theorem~\ref{main:nodes} gives the required example.

For a resolution \(\nu\colon\widetilde{Y} \to Y\), Grothendieck's proper comparison theorem~\cite[Théorème~5]{GrothProper} identifies \((R^i\nu_*\mathcal{O}_{\widetilde{Y}})^{\mathrm{an}}\) with \(R^i\nu^{\mathrm{an}}_*\mathcal{O}_{\widetilde{Y}^{\mathrm{an}}}\) for \(i > 0\). Hence \(Y^{\mathrm{an}}\) has nonrational singularities along \(\Gamma^{\mathrm{an}}\) over a neighborhood of \(o\). Invertibility at closed points is detected by the faithfully flat analytic local rings, so under the parity hypothesis the Cartier index remains two along \(O^{\mathrm{an}}\).
\end{proof}

\end{document}